\documentclass[11pt,reqno]{amsart}
\usepackage[a4paper,margin=28mm]{geometry}
\usepackage[T1]{fontenc}
\usepackage{lmodern}
\usepackage{amsmath,amssymb,amsthm,mathtools}
\usepackage{microtype}
\usepackage{needspace}
\usepackage{tikz}
\usetikzlibrary{arrows.meta}
\definecolor{figureblue}{RGB}{31,91,143}
\definecolor{figureorange}{RGB}{199,120,33}
\usepackage[colorlinks=true,urlcolor=blue,linkcolor=blue,citecolor=blue]{hyperref}
\hypersetup{pdftitle={Disjoint minimal graphs with zero boundary values},
	pdfauthor={Yuxiang Li and Yunqing Wu},
	pdfsubject={Minimal surfaces and the connected graph conjecture}}
\newtheorem{theorem}{Theorem}[section]
\newtheorem{lemma}[theorem]{Lemma}
\newtheorem{proposition}[theorem]{Proposition}
\newtheorem{corollary}[theorem]{Corollary}
\theoremstyle{remark}
\newtheorem{remark}[theorem]{Remark}
\newcommand{\R}{\mathbb R}

\newcommand{\Div}{\operatorname{div}}

\numberwithin{equation}{section}
\title[Disjoint minimal graphs]{Disjoint minimal graphs with zero boundary values}
\author[Y. Li]{Yuxiang Li}
\address{Department of Mathematical Sciences, Tsinghua University,
	Beijing, People's Republic of China}
\email{liyuxiang@tsinghua.edu.cn}
\author[Y. Wu]{Yunqing Wu}
\address{Institute of Geometry and Physics,
	University of Science and Technology of China,
	Hefei, Anhui, People's Republic of China}
\email{yqwu19@ustc.edu.cn}
\date{8 November 2026}
\begin{document}
	\begin{abstract}
		We prove that at most two pairwise disjoint connected planar domains
		can support positive minimal graphs with continuous zero boundary values.
		If each graph has sublinear height growth, there is at most one such domain.
		By reduction to nodal domains, these statements imply both assertions of
		the connected graph conjecture of Meeks. 
	\end{abstract}
	
	\maketitle
	
	\tableofcontents
	
	\section{Introduction}
	
	Let $D\subset\R^2$ be open. A minimal graph over $D$ is the graph of a
	function $u\in C^2(D)$ satisfying
	\begin{equation}\label{eq:minimal-equation}
		\Div\left(\frac{Du}{\sqrt{1+|Du|^2}}\right)=0.
	\end{equation}
	Throughout the paper, zero boundary values mean that $u$ extends
	continuously to every finite point of $\partial D$ and has value zero
	there. Interior
	elliptic regularity then makes $u$ smooth in $D$.
	A \emph{positive phase} is a pair $(D,u)$ in which $D$ is a nonempty
	connected open subset of $\R^2$, $u\in C^2(D)\cap C(\overline D)$
	solves \eqref{eq:minimal-equation}, $u>0$ in $D$, and
	$u=0$ on $\partial D$.
	
	The connected graph conjecture of Meeks, discussed in the survey of
	Meeks and P\'erez~\cite{meeks}, asserts that a minimal graph with
	zero boundary values has at most two nonplanar connected components,
	and that a sublinear such graph is connected if it has no planar
	components. We prove the following positive-phase formulation.
	
	\begin{theorem}\label{thm:main}
		Let $\{D_i\}_{i\in\mathcal I}$ be a family of nonempty, pairwise disjoint
		connected open subsets of $\R^2$. For each $i\in\mathcal I$, let
		$u_i\in C^2(D_i)\cap C(\overline D_i)$ satisfy
		\eqref{eq:minimal-equation} in $D_i$, $u_i>0$ in $D_i$, and
		$u_i=0$ on $\partial D_i$. Then $|\mathcal I|\le2$.
		If, in addition, for every $i\in\mathcal I$,
		\begin{equation}\label{eq:sublinear-growth}
			\lim_{r\to\infty}\frac1r\sup_{x\in D_i\cap B_r}u_i(x)=0,
		\end{equation}
		then $|\mathcal I|\le1$.
	\end{theorem}
	
	Positive linear solutions on complementary half-planes show that the
	bound two is sharp for positive phases.
	Here and below $B_r$ denotes the Euclidean ball of radius $r$ centered
	at the chosen origin; its ambient dimension is specified by context.
	Condition~\eqref{eq:sublinear-growth} is unchanged by translating the
	horizontal origin. It is a height condition alone and includes no
	assumption on $Du_i$ or on the rate of convergence in
	\eqref{eq:sublinear-growth}.
	
	\Needspace{11\baselineskip}
	\begin{corollary}\label{cor:connected-graph}
		Let $D\subset\R^2$ be open, let $\{D_i\}_{i\in\mathcal I}$ be its
		connected components, and let $u\in C^2(D)\cap C(\overline D)$ solve
		\eqref{eq:minimal-equation} in $D$, with $u=0$ on $\partial D$.
		Then
		\[
		\#\{i\in\mathcal I:u|_{D_i}\not\equiv0\}\le2.
		\]
		If
		\[
		\lim_{r\to\infty}\frac1r\sup_{x\in D\cap B_r}|u(x)|=0,
		\]
		the same cardinality is at most one.
	\end{corollary}
	In particular, the corollary implies both assertions of the connected
	graph conjecture stated above.
	\begin{proof}[Reduction to Theorem~\ref{thm:main}]
		From each nonzero connected component choose a connected component of
		$\{u>0\}$ or of $\{u<0\}$, and reflect vertically in the latter case.
		The equation is unchanged under $u\mapsto-u$, so each selected
		function is again a positive solution. The resulting nodal domains
		are pairwise disjoint. Their finite
		boundary values are zero: at an interior boundary point this follows
		from continuity, and at an original boundary point it follows from the
		assumed boundary condition. Each nodal domain is unbounded: otherwise
		continuity on its compact closure would give a positive interior maximum,
		contrary to the strong maximum principle. This argument requires no
		regularity of the nodal boundary. Sublinear growth in absolute
		value passes to the selected domains. Theorem~\ref{thm:main} therefore
		gives the stated bounds, which also bound the number of nonplanar
		components.
	\end{proof}
	
	The problem of bounding the number of disjointly supported minimal
	graphs has a long history. Nitsche~\cite[p.~256]{nitsche} excluded
	positive phases whose domains are contained in a sector of opening
	less than $\pi$. Mikljukov~\cite[Section~3, Theorem~2]{mikljukov}
	obtained nonexistence criteria in terms of logarithmic area for
	unbounded simply connected domains with finitely many boundary
	components. 
	Collin~\cite{collin,meeks} proved that at most one nonzero component can
	be supported in a given half-plane.
	
	Li and Wang~\cite{li-wang} established
	a dimension-dependent finite bound without growth assumptions.
	In dimension two, Tkachev~\cite{tkachev}
	obtained the bound three by comparing angular density with logarithmic
	area. Spruck~\cite[Definition 1.1 and Theorem 1.5]{spruck} proved
	the bound two for admissible solution pairs. His admissibility conditions
	include $|Du(x)|\to0$, the estimate $|K(x,u(x))|\le C/(1+|x|^2)$,
	and intersection of the domain boundary with every sufficiently large
	base circle. Within that class, a solution whose growth order is strictly
	less than one excludes every other disjoint admissible pair. The growth-order
	condition is stronger than ordinary sublinear growth: the profile
	$r/\log r$ is sublinear but has growth order one.
	Weitsman~\cite[Theorem~1.1]{weitsman-growth} obtained a lower bound
	for the growth order in terms of the asymptotic angle, without gradient
	or curvature assumptions, when the boundary is a single piecewise
	differentiable arc and the asymptotic angle is at least $\pi$.
	His half-plane result~\cite[Theorem~1.1]{weitsman-halfplane} gives a
	linear lower growth bound when the domain is contained in a half-plane
	and its boundary is a Jordan arc; in particular, it excludes ordinary
	sublinear growth under these domain assumptions.
	
	Zhou~\cite[Theorem~1.1 and Corollary~1.2]{zhou} gives the bound two
	for graphs whose Gauss curvature tends to zero at infinity and for
	graphs with sublinear height growth.
	
	Two further preprints treat related growth conditions.
	For base dimension $2\le n\le6$, Benedetti and
	Nelli~\cite[Theorems 2.1 and 2.4]{benedetti-nelli} obtain the bound two
	when every graph has sufficiently large height relative to a common
	base radius. In particular, their result applies when every phase satisfies
	$\liminf_{R\to\infty}\max_{D_i\cap\partial B_R}u_i/R\ge K(n)$,
	for a suitable dimensional constant $K(n)>0$.
	In dimension two, their Theorem 3.1 gives the bound two if every phase has
	sufficiently small limiting upper height-to-radius ratio, or if one phase
	has a smaller such ratio. This includes ordinary sublinear growth, but
	does not exclude a pair of sublinear phases.
	Weitsman~\cite[Theorem 1]{weitsman} considers a hypothetical triple
	supported on simply connected domains and obtains two-sided linear
	bounds for the maximum height on large base circles.
	Theorem~\ref{thm:main} imposes no topological, gradient, or
	curvature-decay condition. Its first conclusion removes the growth
	restrictions in the planar case, and its second excludes two phases
	under ordinary sublinear growth. The higher-dimensional and quasigraph
	results of~\cite{benedetti-nelli} are outside the scope of this paper.
	
	Our proof uses the stable curvature estimate and the
	complete-manifold maximum principle specified in
	Section~\ref{sec:curvature}. The estimates for spherical links and the
	two counting arguments are proved below.
	
	\medskip
	\noindent\textbf{Proof strategy.}
	The proof begins with a sharp estimate relating the height of a
	positive minimal graph to its Gaussian curvature and the vertical
	component of its unit normal. This estimate makes the potential
	$(|x-b|^2+U^2)/2$ convex, where $U$ is the zero extension of the
	height function. Spherical sections can therefore be parametrized
	by planar angle. Their angular supports agree with the intersections
	of the domains with the corresponding base circle, so disjointness
	bounds the sum of their angular widths by $2\pi$.
	
	For three phases, the divergence theorem gives a differential
	inequality for the logarithm of each normalized Dirichlet energy.
	The lower bound is twice the square root of the spherical height
	Rayleigh quotient minus $2$. We bound this square root from below
	by an affine function of the angular width whose value at $2\pi/3$
	is strictly larger than $1$. Summing over three phases gives a
	strictly positive lower bound for the logarithmic derivative of
	their product. This contradicts the uniform upper bounds for the
	individual energies. We present this argument first, then prove the
	spherical estimate by separating small and large maximum heights
	and comparing with explicit spherical arcs.
	
	For two phases, the critical configuration consists of two
	half-planes, each with angular width $\pi$. A fixed positive
	gap in the preceding Rayleigh estimate is no longer available.
	We instead compare each spherical section with a tilted great
	semicircle and construct a corrected logarithmic energy satisfying
	$d\mathcal L_i/ds\ge2(1-\alpha_i/\pi)$ for almost every sufficiently
	large $s$, where $s=\log R$ and
	$\alpha_i$ is the angular width of the $i$th phase.
	The sum of these corrected energies is nondecreasing by the
	angular-width constraint. Sublinear growth, however, makes the
	rescaled heights and energies tend to zero and forces this sum
	to tend to $-\infty$. The comparison estimates retain nonnegative
	terms that absorb the geometric errors at each radius; they require
	no prescribed rate of sublinear decay.
	
	Section~\ref{sec:curvature} proves the curvature estimate, establishes
	the convexity properties, and fixes the notation for spherical
	sections. Section~\ref{sec:global-component-bound} proves the
	three-phase contradiction using the spherical estimates stated
	there, and Section~\ref{sec:affine-rayleigh} supplies their proofs.
	Section~\ref{sec:clean-sublinear} treats the sublinear case.
	The boundary arguments use positive-height truncations and finite
	energy and length estimates, without assuming boundary regularity
	or boundary gradient traces.

	\medskip
	\noindent\textbf{A common center.}
	Whenever at least two phases are under consideration, each domain is
	proper and unbounded. Indeed, a bounded positive phase would attain
	a positive interior maximum, contrary to the maximum principle.
	Choose $b\in\partial D_1$. Disjointness and openness imply
	that no other $D_i$ contains $b$, so every zero extension vanishes there.
	After translation we take $b=0$. The continuous image $|x|(D_i)$ is an
	unbounded interval. Thus, for any fixed pair or triple of phases,
	every sufficiently large base circle meets each domain in a nonempty
	open set. The disjointness of these sets also
	ensures that no phase occupies the whole circle. We use this same center
	throughout both component-count arguments.
	
	\section{Curvature, convexity, and spherical sections}
	\label{sec:curvature}
	The purpose of this section is to turn the minimal-surface equation
	into a statement about convex subsets of the base plane. The curvature
	bound below makes the Hessian of $(|x|^2+u^2)/2$ nonnegative.
	After extension across the zero boundary, this will allow us to
	parametrize every spherical section by planar angle.
	
	\subsection{Curvature estimate and planar convexity}
	
	For a positive phase, we write
	$M=\{(x,u(x)):x\in D\}$, and let $g$, $N$, and $K_g$ denote its
	induced metric, upward unit normal, and Gaussian curvature. Set
	\[
	\nu=N\cdot e_3=(1+|Du|^2)^{-1/2}>0,
	\qquad \kappa=\sqrt{-K_g}.
	\]
	The principal curvatures are $\kappa$ and $-\kappa$, so
	$|A|^2=2\kappa^2$. Let $S=-dN$ be the shape operator
	and $\Delta_g=\operatorname{div}_g\nabla_g$ be the Laplacian operator.
	
	\begin{lemma}\label{lem:sharp-curvature}
		Let $D\subset\R^2$ be a nonempty connected open set and let
		$u\in C^2(D)\cap C(\overline D)$ solve
		\eqref{eq:minimal-equation}, with $u>0$ in $D$ and $u=0$ on
		$\partial D$. On $M=\{(x,u(x)):x\in D\}$, let
		$\nu=(1+|Du|^2)^{-1/2}$ and $\kappa=\sqrt{-K_g}$. Then
		\begin{equation}\label{eq:sharp-height-curvature}
			u(p)\kappa(p)\le\nu(p)\qquad\text{for every }p\in M.
		\end{equation}
	\end{lemma}
	\begin{proof}
		We apply the maximum principle to $u^2\kappa^2/\nu^2$ in the
		complete metric $u^{-2}g$. A preliminary curvature estimate gives
		the lower Ricci bound needed for this argument; it does not determine
		the final constant.
		
		\emph{Step 1: completeness and a preliminary estimate.}
		We consider the conformal metric $g_H=u^{-2}g$. By minimality,
		the vertical component of $\Delta_gN+|A|^2N=0$, and the identities
		$\nabla_g\nu=-S(e_3^\top)$, $S^2=\kappa^2\operatorname{Id}$,
		and $e_3^\top=\nabla_gu$, whose squared norm is $1-\nu^2$, we have
		\begin{equation}\label{eq:height-normal-identities}
			\Delta_g u=0,\qquad
			|\nabla_g u|^2=1-\nu^2,\qquad
			\Delta_g\nu=-2\kappa^2\nu,\qquad
			|\nabla_g\nu|^2=\kappa^2(1-\nu^2).
		\end{equation}
		In particular,
		$|\nabla_{g_H}\log u|\le1$. A curve of finite $g_H$-length therefore
		has height bounded above and bounded away from zero. Its $g$-length
		is finite, so its ambient position has a finite limit. A limit above a
		finite point of $\partial D$ would have height zero, by the boundary
		condition. Thus the limit lies in $M$. The finite-length curve criterion
		for completeness proves that $(M,g_H)$ is complete.
		
		The positive Jacobi function $\nu$ implies two-sided stability. More
		explicitly, for every $\varphi\in C_c^\infty(M)$, integration by parts
		in its Jacobi equation gives
		\[
		\int_M\bigl(|\nabla_g\varphi|^2-2\kappa^2\varphi^2\bigr)\,d\mu_g
		=\int_M\nu^2\left|\nabla_g\left(\frac\varphi\nu\right)\right|^2
		\,d\mu_g\ge0.
		\]
		Fix $p\in M$ and a regular radius $r\in(u(p)/4,u(p)/2)$. The closure
		of the component of $M\cap B_r(p)$ containing $p$ is compact, since
		its height is at least $u(p)/2$ and continuous zero boundary values
		exclude a base-boundary limit. Its intrinsic boundary distance from
		$p$ is at least $r$. The Euclidean case of the stable curvature
		estimate of Rosenberg--Souam--Toubiana~\cite[Main Theorem]{rst}
		therefore bounds $r|A(p)|$ by a universal constant. Since
		$r>u(p)/4$ and $\kappa=|A|/\sqrt2$, this gives
		\begin{equation}\label{eq:preliminary-height-curvature}
			u\kappa\le C_0
		\end{equation}
		for a universal constant $C_0$.
		The conformal curvature formula now yields
		\begin{equation}\label{eq:hyperbolic-lower}
			K_{g_H}=u^2(K_g+\Delta_g\log u)
			=-u^2\kappa^2-1+\nu^2\ge-(1+C_0^2).
		\end{equation}
		Thus the complete metric $g_H$ has a lower Ricci bound, as required
		for the Omori--Yau maximum principle~\cite[Theorem~1]{yau}.
		
		\emph{Step 2: differential identities and boundedness of the quotient.}
		Define the globally smooth nonnegative curvature quotient
		\[
		\tau=\frac{u^2\kappa^2}{\nu^2}.
		\]
		Away from umbilics, the Ricci identity is
		$\Delta_g\log\kappa=-2\kappa^2$. For completeness, in a conformal
		coordinate $g=e^{2\omega}|d\zeta|^2$, holomorphicity of the Hopf
		differential implies that $\log\kappa+2\omega$ is harmonic away
		from umbilics. Hence $\Delta_g\log\kappa=-2\Delta_g\omega=2K_g$
		there. Using \eqref{eq:height-normal-identities} and
		$\Delta_{g_H}=u^2\Delta_g$, we compute first
		\[
		\Delta_g\log u=-\frac{1-\nu^2}{u^2},\qquad
		\Delta_g\log\nu=-2\kappa^2-\frac{\kappa^2(1-\nu^2)}{\nu^2}.
		\]
		Adding the first identity and the Ricci identity, and subtracting
		the second, gives the equation for
		$\log\sqrt\tau=\log u+\log\kappa-\log\nu$ below.
		The equation for $\tau$ follows by the chain rule, and the equation for $\nu^2$ follows from
		\[
		u^2\Delta_g(\nu^2)
		=u^2\bigl(2\nu\Delta_g\nu+2|\nabla_g\nu|^2\bigr)
		=2u^2\kappa^2(1-3\nu^2).
		\]
		Thus
		\begin{align}
			\Delta_{g_H}\log\sqrt\tau&=(1-\nu^2)(\tau-1),\notag\\
			\Delta_{g_H}\tau&=2\tau(1-\nu^2)(\tau-1)
			+\frac{|\nabla_{g_H}\tau|^2}{\tau},\notag\\
			\Delta_{g_H}(\nu^2)&=2\tau\nu^2(1-3\nu^2).
			\label{eq:tau-system}
		\end{align}
		The first two identities are used only on $\{\tau>0\}$; the third
		holds everywhere. Since $\tau\nu^2=u^2\kappa^2\le C_0^2$,
		\[
		(1-\nu^2)(\tau-1)=\tau-1-\tau\nu^2+\nu^2\ge\tau-1-C_0^2.
		\]
		By the preceding inequality and \eqref{eq:tau-system}, using
		smoothness and nonnegativity at zeros of $\tau$, we obtain
		\begin{equation}\label{eq:tau-coercive}
			\Delta_{g_H}\tau\ge2\tau(\tau-1-C_0^2)
		\end{equation}
		everywhere.
		Set
		$G=(1+\tau)^{-1/2}$. Differentiation of this globally smooth function
		and \eqref{eq:tau-coercive} give
		\begin{align*}
			G\Delta_{g_H}G
			=-\frac{\Delta_{g_H}\tau}{2(1+\tau)^2}
			+\frac{3|\nabla_{g_H}\tau|^2}{4(1+\tau)^3}\le-\frac{\tau(\tau-1-C_0^2)}{(1+\tau)^2}
			+3|\nabla_{g_H}G|^2.
		\end{align*}
		If $\sup\tau=\infty$, then $\inf G=0$. The minimum form of
		Omori--Yau supplies points $p_j$ with
		$G(p_j)<1/j$, $|\nabla_{g_H}G|(p_j)<1/j$, and
		$\Delta_{g_H}G(p_j)>-1/j$. At these points the last inequality implies
		\[
		-\frac{G(p_j)}j
		< -\frac{\tau(p_j)(\tau(p_j)-1-C_0^2)}{(1+\tau(p_j))^2}
		+\frac3{j^2}.
		\]
		The left side tends to zero and the right side tends to $-1$, a
		contradiction. Hence $\sup_M\tau<\infty$.
		
		\emph{Step 3: the sharp constant.}
		Fix $\epsilon>0$. On $\{\tau-\epsilon\nu^2>1+\epsilon\}$,
		we have $\tau-1>\epsilon$. Hence
		\eqref{eq:tau-system} gives
		\[
		\begin{aligned}
			\Delta_{g_H}(\tau-\epsilon\nu^2)
			&\ge2\tau\epsilon\bigl[(1-\nu^2)-\nu^2(1-3\nu^2)\bigr]\\
			&=2\tau\epsilon\bigl[(1-\nu^2)^2+2\nu^4\bigr]
			\ge\frac43\tau\epsilon>\frac43\epsilon,
		\end{aligned}
		\]
		where we use
		$(1-\nu^2)^2+2\nu^4=3(\nu^2-1/3)^2+2/3$.
		If $\sup_M(\tau-\epsilon\nu^2)>1+\epsilon$, the Omori--Yau
		sequence for the bounded function $\tau-\epsilon\nu^2$ eventually
		lies in this set and satisfies
		$\Delta_{g_H}(\tau-\epsilon\nu^2)\le o(1)$, a contradiction. Thus,
		since $\nu^2\le1$,
		\[
		\tau\le\sup_M(\tau-\epsilon\nu^2)+\epsilon\le1+2\epsilon.
		\]
		Letting $\epsilon\searrow0$ proves $\tau\le1$.
		The preliminary constant $C_0$ was used only to establish a lower
		Ricci bound and boundedness of $\tau$; it does not enter the sharp
		constant in \eqref{eq:sharp-height-curvature}.
	\end{proof}
	
	\begin{remark}
		The boundedness step also has a Schwarz-lemma interpretation. The upper
		hemisphere with metric $g_{S^2}/N_3^2$ is a hyperbolic plane of curvature
		$-1$, and the minimal Gauss map, with the target complex orientation
		chosen appropriately, satisfies
		\[
		N^*(g_{S^2}/N_3^2)=\frac{\kappa^2}{\nu^2}g=\tau g_H.
		\]
		Yau's complete-source Schwarz lemma~\cite[Theorem~2]{yau}, together
		with \eqref{eq:hyperbolic-lower}, therefore also bounds $\tau$.
		The direct argument above avoids this additional input.
	\end{remark}
	
	The estimate is non-strict and sharp: the upper half of a horizontal
	catenoid is the graph
	\[
	u(x,y)=\sqrt{\cosh^2x-y^2},\qquad |y|<\cosh x,
	\]
	for which $\nu=u/\cosh^2x$, $\kappa=1/\cosh^2x$, and
	$u\kappa/\nu=1$. No strict convexity or equality classification is
	needed below.
	
	\begin{lemma}\label{lem:convex-forward}
		Let $(D,u)$ satisfy the hypotheses of Lemma~\ref{lem:sharp-curvature},
		and define $U:\R^2\to[0,\infty)$ by $U=u$ on $D$ and $U=0$ on
		$\R^2\setminus D$. For every $b\in\R^2$, the function
		\[
		\Psi(x)=\bigl(|x-b|^2+U(x)^2\bigr)/2
		\]
		is convex on $\R^2$.
		
		Assume in addition that $U(b)=0$, equivalently $b\notin D$.
		For every $R>0$, the following statements hold.
		\begin{enumerate}
			\item There is a unique continuous function
			$r_R:S^1\to(0,R]$ satisfying
			\[
			r_R(\omega)^2+U\bigl(b+r_R(\omega)\omega\bigr)^2=R^2
			\qquad(\omega\in S^1).
			\]
			For every $\omega\in S^1$,
			\[
			b+r_R(\omega)\omega\in D\quad\Longleftrightarrow\quad
			r_R(\omega)<R\quad\Longleftrightarrow\quad b+R\omega\in D.
			\]
			The function $r_R$ is smooth on $\{\omega\in S^1:b+R\omega\in D\}$, and
			\[
			M\cap\partial B_R((b,0))
			=\left\{\left(b+r_R(\omega)\omega,\sqrt{R^2-r_R(\omega)^2}\right):
			\omega\in S^1,\ b+R\omega\in D\right\}.
			\]
			\item The horizontal projection of this section is
			\[
			\{x\in D:|x-b|^2+u(x)^2=R^2\}
			=D\cap\partial\{\Psi\le R^2/2\}.
			\]
			The set $\{\Psi\le R^2/2\}$ is a compact convex set containing $b$
			in its interior. Set $\omega(\theta)=(\cos\theta,\sin\theta)$ and
			\[
			z(\theta)=R^{-1}U\bigl(b+r_R(\omega(\theta))\omega(\theta)\bigr).
			\]
			Then $z$ is continuous and $2\pi$-periodic, $\max z<1$, and, on
			every component of $\{\theta:z(\theta)>0\}$,
			\[
			\chi=(1-z^2)^{-1/2},\qquad \chi+\chi_{\theta\theta}\ge0.
			\]
			At every endpoint in $\R$ of such a component, $z$ tends to zero.
			\item For $\rho:M\to(0,\infty)$ defined by
			$\rho(x,u(x))=\sqrt{|x-b|^2+u(x)^2}$,
			\[
			|\nabla_M\rho|(p)>0\qquad\text{for every }p\in M.
			\]
		\end{enumerate}
	\end{lemma}
	\begin{proof}
		\emph{Step 1: the Hessian in the positive phase.}
		In graph coordinates the metric and shape operator are
		\[
		g=I+Du\otimes Du,\qquad S=g^{-1}\nu D^2u.
		\]
		Since $U=u$ in $D$, differentiating the definition of $\Psi$ gives
		\[
		D^2\Psi=I+Du\otimes Du+uD^2u=g+uD^2u.
		\]
		The shape operator $S$ is self-adjoint with respect to $g$ and has
		eigenvalues $\kappa,-\kappa$. Consequently, for every
		base-coordinate vector $\xi$,
		\[
		g(S\xi,\xi)\ge-\kappa g(\xi,\xi),\qquad
		D^2u[\xi,\xi]=\nu^{-1}g(S\xi,\xi).
		\]
		Lemma~\ref{lem:sharp-curvature} now yields
		\[
		\begin{aligned}
			D^2\Psi[\xi,\xi]
			=g(\xi,\xi)+(u/\nu)g(S\xi,\xi)\ge(1-u\kappa/\nu)g(\xi,\xi)\ge0.
		\end{aligned}
		\]
		Thus the restriction of $\Psi$ to any line is convex on each
		interval contained in $D$.
		
		\emph{Step 2: extension across the zero boundary.}
		The boundary condition makes $U$, and hence $\Psi$, continuous
		on $\R^2$. We fix a line with affine parameter $t\in\R$ and write
		$q(t)=|x(t)-b|^2/2$. We also write $\Psi$ for its restriction
		to this line. The set $\{t\in\R:U(x(t))>0\}$ is open.
		Its connected components are disjoint open intervals $(a,c)$,
		where $-\infty\le a<c\le+\infty$. There are at most countably
		many such intervals, since each contains a rational number.
		By a \emph{finite endpoint}, we mean an endpoint belonging to
		$\R$, rather than $-\infty$ or $+\infty$.
		
		If $a\in\R$, continuity and maximality of the component imply
		$U(x(a))=0$: otherwise $U(x(t))>0$ on a neighborhood of $a$,
		contradicting that $a$ is an endpoint of the component.
		Thus $\Psi(a)=q(a)$. The same argument gives $\Psi(c)=q(c)$
		when $c\in\R$. On $(a,c)$, we have $\Psi\ge q$, and
		$\Psi$ is convex by Step~1. By continuity, this convexity
		extends to every finite endpoint.
		
		If $a\in\R$, then for every sufficiently small $h>0$ we have
		\[
		\frac{\Psi(a+h)-\Psi(a)}h
		\ge\frac{q(a+h)-q(a)}h.
		\]
		By convexity, the left-hand side has a limit as $h\to0^+$.
		This limit is at least $(dq/dt)(a)$ and is bounded above by
		any secant slope from $a$ to a fixed point in $(a,c)$.
		Hence the right derivative of $\Psi$ at $a$ is finite and
		is at least $(dq/dt)(a)$. Similarly, if $c\in\R$, then
		\[
		\frac{\Psi(c)-\Psi(c-h)}h
		\le\frac{q(c)-q(c-h)}h.
		\]
		Convexity gives a finite left derivative at $c$: it is bounded
		below by any secant slope from a fixed point in $(a,c)$ to $c$
		and above by $(dq/dt)(c)$. These arguments use no derivative
		of $u$ at the boundary. If an interval is unbounded, we impose
		no condition at its infinite endpoint.
		
		We now replace $q$ by $\Psi$ on any finite collection of component
		intervals and leave $q$ unchanged elsewhere. The resulting function
		is continuous and convex on each piece. At a junction from $q$ to $\Psi$,
		the left derivative is $(dq/dt)(a)$ and the right derivative
		is at least this value; at a junction from $\Psi$ to $q$, the left
		derivative is at most $(dq/dt)(c)$ and the right derivative
		equals this value.
		If two selected intervals share an endpoint, the left derivative
		at that point is at most the derivative of $q$ there, while
		the right derivative is at least that value. Thus the derivative is nondecreasing on each piece
		and has no downward jump at a junction. The resulting function
		is therefore convex on $\R$. This also covers unbounded
		component intervals, since only endpoints in $\R$ are junctions.
		
		If there are finitely many components, possibly none, selecting
		all of them proves that $\Psi$ is convex. Otherwise, we enumerate
		the components and let $\Psi_m$ equal $\Psi$ on the first $m$
		components and $q$ elsewhere. The preceding argument shows
		that every $\Psi_m$ is convex. Since $\Psi\ge q$, we have
		$\Psi_m\le\Psi_{m+1}$, and $\Psi_m(t)\to\Psi(t)$ for every
		$t\in\R$. For $s,t\in\R$ and $0\le\lambda\le1$, we pass
		to the limit in
		\[
		\Psi_m((1-\lambda)s+\lambda t)
		\le(1-\lambda)\Psi_m(s)+\lambda\Psi_m(t)
		\]
		to obtain the convexity inequality for $\Psi$. Since the line
		was arbitrary, $\Psi$ is convex on $\R^2$.
		
		\emph{Step 3: existence, uniqueness, and continuity of the radial root.}
		Assume $U(b)=0$ and translate $b$ to zero. Then
		$\Psi(0)=0$ and $\Psi(x)\ge|x|^2/2$. Since $\Psi$ is
		differentiable at every $x\in D$, the supporting-plane inequality
		at $x$ gives
		\[
		0=\Psi(0)\ge\Psi(x)-x\cdot D\Psi(x).
		\]
		Since $0\notin D$, it follows that
		\begin{equation}\label{eq:strict-ray}
			x\cdot D\Psi(x)\ge\Psi(x)\ge|x|^2/2>0.
		\end{equation}
		Strict increase along a ray also holds across the zero set.
		Indeed, convexity and $\Psi(0)=0$ imply, for $0<r_1<r_2$,
		\[
		\Psi(r_1\omega)
		\le\frac{r_1}{r_2}\Psi(r_2\omega),\qquad
		\Psi(r_2\omega)\ge\frac{r_2}{r_1}\Psi(r_1\omega)
		>\Psi(r_1\omega),
		\]
		where the strict inequality uses $\Psi(r_1\omega)>0$.
		The function $r\mapsto\Psi(r\omega)$ is continuous, starts at
		zero, and tends to infinity. Hence it takes the value $R^2/2$
		at exactly one radius $r_R(\omega)$. Since
		$\Psi(R\omega)\ge R^2/2$, this radius lies in $(0,R]$.
		
		The level equation gives
		\[
		U(r_R(\omega)\omega)^2=R^2-r_R(\omega)^2,
		\]
		so the root lies in $D$ if and only if $r_R(\omega)<R$.
		If $U(R\omega)=0$, uniqueness gives $r_R(\omega)=R$;
		if $U(R\omega)>0$, strict radial increase gives
		$r_R(\omega)<R$. This proves the three equivalent conditions
		in~(1). Moreover, in the positive case, any zero at a radius
		$r\in(r_R(\omega),R)$ would give
		\[
		\Psi(r\omega)=r^2/2<R^2/2=\Psi(r_R(\omega)\omega),
		\]
		contradicting strict increase. Thus the root and $R\omega$ lie
		in the same radial component of $D$.
		
		For fixed $R$, continuity at zero gives a ball on which
		$\Psi<R^2/2$; all radial roots lie outside this ball and are at
		most $R$. Suppose $\omega_j\to\omega$ in $S^1$. Every subsequential
		limit $r$ of $r_R(\omega_j)$ satisfies $\Psi(r\omega)=R^2/2$
		by continuity. Uniqueness forces $r=r_R(\omega)$, so the entire
		sequence converges. This proves continuity of $r_R$.
		At a positive root, \eqref{eq:strict-ray} gives
		\[
		\partial_r\Psi(r\omega)=D\Psi(r\omega)\cdot\omega>0.
		\]
		The implicit function theorem therefore makes $r_R$ smooth on
		the positive angular set. Every point of $M\cap\partial B_R$
		has a nonzero horizontal coordinate, and its radius must be this
		unique root. The displayed parametrization in~(1) follows.
		
		\emph{Step 4: regularity and the convex sublevel set.}
		On the graph, $\rho^2/2=\Psi|_D$. Differentiating in graph
		coordinates gives $\partial_i\rho=\Psi_i/\rho$, and hence
		\[
		|\nabla_M\rho|^2
		=\frac{g^{ij}\Psi_i\Psi_j}{\rho^2}>0,
		\]
		where we use the positive definiteness of $g^{-1}$ and
		$D\Psi\ne0$ from \eqref{eq:strict-ray}. This proves~(3); in particular every
		spherical section is a regular level curve in $M$.
		
		The sublevel set $\{\Psi\le R^2/2\}$ is closed and convex.
		It is contained in the closed disk of radius $R$ and contains
		a neighborhood of zero, so it is compact with zero in its
		interior. Continuity shows that every point with
		$\Psi<R^2/2$ is interior. At a point with $\Psi=R^2/2$, moving
		slightly inward or outward along its ray gives respectively
		$\Psi<R^2/2$ or $\Psi>R^2/2$. Therefore
		\[
		\partial\{\Psi\le R^2/2\}=\{\Psi=R^2/2\}.
		\]
		Intersecting this identity with $D$ gives exactly the horizontal
		projection in~(2).
		
		\emph{Step 5: the differential inequality for the projected radius.}
		On a positive angular component write
		\[
		x(\theta)=r(\theta)\omega(\theta),\qquad
		r(\theta)=r_R(\omega(\theta))=R\sqrt{1-z(\theta)^2}=R/\chi(\theta).
		\]
		The level equation is $\Psi(x(\theta))=R^2/2$.
		Using $\omega_{\theta\theta}=-\omega$, its first two angular
		derivatives give
		\[
		\begin{aligned}
			0&=r_\theta D\Psi\cdot\omega+rD\Psi\cdot\omega_\theta,\\
			0&=D^2\Psi[x_\theta,x_\theta]
			+(r_{\theta\theta}-r)D\Psi\cdot\omega
			+2r_\theta D\Psi\cdot\omega_\theta.
		\end{aligned}
		\]
		All derivatives of $\Psi$ here are evaluated at $x(\theta)\in D$.
		Eliminating $D\Psi\cdot\omega_\theta$ and using
		$D\Psi\cdot\omega>0$ from Step~3, we obtain
		\[
		r^2+2r_\theta^2-r r_{\theta\theta}
		=\frac{rD^2\Psi[x_\theta,x_\theta]}{D\Psi\cdot\omega}\ge0,
		\]
		where we use the convexity proved in Step~1. Finally, differentiating
		$r=R/\chi$ gives
		\[
		r_\theta=-\frac{R\chi_\theta}{\chi^2},\qquad
		r_{\theta\theta}
		=\frac{2R\chi_\theta^2}{\chi^3}
		-\frac{R\chi_{\theta\theta}}{\chi^2}.
		\]
		Substitution cancels the terms containing $\chi_\theta^2$ and yields
		\[
		0\le r^2+2r_\theta^2-r r_{\theta\theta}
		=R^2\frac{\chi+\chi_{\theta\theta}}{\chi^3}.
		\]
		Since $\chi>0$, this proves $\chi+\chi_{\theta\theta}\ge0$.
		
		Continuity of $U$ and $r_R$ makes $z$ continuous and
		$2\pi$-periodic. At a finite endpoint of a component of $\{z>0\}$,
		continuity and maximality of that component give $z=0$.
		The positive continuous function $r_R$ has a positive minimum
		on $S^1$, and
		\[
		z(\theta)^2=1-\frac{r_R(\omega(\theta))^2}{R^2}.
		\]
		Consequently $\max z<1$, completing~(2).
	\end{proof}
	
	\begin{figure}[!htbp]
		\centering
		\begin{minipage}[t]{.49\textwidth}
			\vspace{0pt}
			\centering
			\begin{tikzpicture}[font=\small,>=Stealth]
				\path[use as bounding box] (-2.65,-1.60) rectangle (3.20,3.50);
				\node at (.20,3.25) {(a) Graph and spherical section};
				\begin{scope}[x={(2.0cm,-.35cm)},y={(-.8cm,.85cm)},z={(0cm,2cm)}]
					% Exact model: u=x_1 on x_1>0, with R=1.
					\fill[gray!6] (-1.05,-1.05,0)--(1.05,-1.05,0)
					--(1.05,1.05,0)--(-1.05,1.05,0)--cycle;
					\foreach \a in {0,45,90,135} {
						\draw[gray!35,line width=.3pt] plot[domain=0:180,samples=55,variable=\t]
						({cos(\a)*cos(\t)},{sin(\a)*cos(\t)},{sin(\t)});
					}
					\foreach \h in {.35,.70} {
						\draw[gray!35,line width=.3pt] plot[domain=0:360,samples=65,variable=\t]
						({sqrt(1-\h*\h)*cos(\t)},{sqrt(1-\h*\h)*sin(\t)},\h);
					}
					\draw[gray!60,dashed,line width=.5pt]
					plot[domain=0:360,samples=80,variable=\t] ({cos(\t)},{sin(\t)},0);
					\filldraw[fill=figureblue!18,fill opacity=.55,draw=figureblue!40,line width=.4pt]
					(0,-1,0)--(.98,-1,.98)--(.98,1,.98)--(0,1,0)--cycle;
					\foreach \a in {.3,.6,.9} {
						\draw[figureblue!30,line width=.3pt] (\a,-1,\a)--(\a,1,\a);
					}
					\foreach \a in {-.6,0,.6} {
						\draw[figureblue!30,line width=.3pt] (0,\a,0)--(.98,\a,.98);
					}
					\foreach \t in {-60,-25,20,60} {
						\draw[gray!65,dashed,line width=.45pt]
						({cos(\t)/sqrt(2)},{sin(\t)},{cos(\t)/sqrt(2)})
						--({cos(\t)/sqrt(2)},{sin(\t)},0);
					}
					\draw[white,line width=2.5pt] plot[domain=-90:90,samples=65,variable=\t]
					({cos(\t)/sqrt(2)},{sin(\t)},{cos(\t)/sqrt(2)});
					\draw[figureorange,line width=1.4pt] plot[domain=-90:90,samples=65,variable=\t]
					({cos(\t)/sqrt(2)},{sin(\t)},{cos(\t)/sqrt(2)});
					\draw[white,line width=2.5pt] plot[domain=-90:90,samples=65,variable=\t]
					({cos(\t)/sqrt(2)},{sin(\t)},0);
					\draw[figureblue,line width=1.3pt] plot[domain=-90:90,samples=65,variable=\t]
					({cos(\t)/sqrt(2)},{sin(\t)},0);
					\draw[->,gray!65,line width=.4pt] (0,0,0)--(1.25,0,0) node[right] {$x_1$};
					\draw[->,gray!65,line width=.4pt] (0,0,0)--(0,1.25,0) node[above right] {$x_2$};
					\draw[->,gray!65,line width=.4pt] (0,0,0)--(0,0,1.15) node[above] {$x_3$};
					\fill (0,0,0) circle (1pt) node[below left] {$(b,0)$};
					\coordinate (graph-note) at (.98,.75,.98);
					\coordinate (sphere-note) at (-.65,0,{sqrt(1-.65*.65)});
					\coordinate (section-note) at ({cos(-20)/sqrt(2)},{sin(-20)},{cos(-20)/sqrt(2)});
					\coordinate (projection-note) at ({cos(-50)/sqrt(2)},{sin(-50)},0);
				\end{scope}
				\node at (2.40,2.90) {$M$};
				\draw[figureblue!60,line width=.4pt] (2.35,2.72)--(graph-note);
				\node at (-1.75,2.70) {$\partial B_R((b,0))$};
				\draw[gray!60,line width=.4pt] (-1.65,2.51)--(sphere-note);
				\node[text=figureorange,anchor=west] at (2.08,.65) {section};
				\draw[figureorange,line width=.4pt] (2.05,.66)--(section-note);
				\node[text=figureblue] at (1.10,-1.40) {horizontal projection};
				\draw[figureblue,line width=.4pt] (.90,-1.22)--(projection-note);
			\end{tikzpicture}
		\end{minipage}\hfill
		\begin{minipage}[t]{.49\textwidth}
			\vspace{0pt}
			\centering
			\begin{tikzpicture}[x=2cm,y=2cm,font=\small,>=Stealth]
				\path[use as bounding box] (-1.42,-1.62) rectangle (1.50,1.68);
				\node at (0,1.55) {(b) Convexity and angular support};
				\fill[figureblue!5] (0,-1.12) rectangle (1.12,1.12);
				\fill[gray!15] plot[domain=-90:90,samples=60,variable=\t]
				({cos(\t)/sqrt(2)},{sin(\t)})
				--plot[domain=90:270,samples=60,variable=\t]
				({cos(\t)},{sin(\t)})--cycle;
				\draw[gray!60,line width=.5pt] plot[domain=90:270,samples=60,variable=\t]
				({cos(\t)},{sin(\t)});
				\draw[figureorange,line width=1.2pt] plot[domain=-90:90,samples=60,variable=\t]
				({cos(\t)},{sin(\t)});
				\draw[figureblue,line width=1.3pt] plot[domain=-90:90,samples=60,variable=\t]
				({cos(\t)/sqrt(2)},{sin(\t)});
				\draw[gray!55,line width=.4pt] (0,-1.17)--(0,1.17);
				\pgfmathsetmacro{\rroot}{1/sqrt(1+cos(35)^2)}
				\coordinate (inner) at ({\rroot*cos(35)},{\rroot*sin(35)});
				\coordinate (outer) at ({cos(35)},{sin(35)});
				\draw[->,gray!85,line width=.55pt] (0,0)--({1.40*cos(35)},{1.40*sin(35)});
				\draw[gray!65,line width=.4pt] (0,0)--(.45,0);
				\draw[gray!75,line width=.4pt] (.27,0) arc[start angle=0,end angle=35,radius=.27];
				\node at (.37,.12) {$\theta$};
				\fill (0,0) circle (1pt) node[below left] {$b$};
				\fill[figureblue] (inner) circle (1.25pt);
				\fill[figureorange] (outer) circle (1.25pt);
				\node[anchor=north west,font=\footnotesize,text=figureblue] at (.38,.36)
				{$b+r_R(\omega)\omega$};
				\node[anchor=south east,font=\footnotesize,text=figureorange] at (.96,.68)
				{$b+R\omega$};
				\node[font=\footnotesize] at (-.43,.33) {$\{\Psi\le R^2/2\}$};
				\node at (.77,-.76) {$D$};
				\node[font=\footnotesize] at (-.55,-.62) {$U=0$};
				\node[font=\footnotesize] at (0,-1.35)
				{$r_R(\omega)<R\quad\Longleftrightarrow\quad b+R\omega\in D$};
			\end{tikzpicture}
		\end{minipage}
		\caption{The geometry of Lemma~\ref{lem:convex-forward}, shown for
			$D=\{x_1>0\}$, $u(x)=x_1$, $b=0$, and $R=1$.
			The graph meets the sphere in the orange arc in (a); its blue
			horizontal projection satisfies $2x_1^2+x_2^2=1$, $x_1>0$.
			In (b), the grey region is the convex sublevel set
			$\{\Psi\le R^2/2\}$. Each ray from $b$ meets its boundary once.
			The blue projected arc and the orange arc $D\cap\partial B_R$
			have the same set of polar angles. Dashed vertical segments in (a)
			join points of the spherical section to their projections.}
		\label{fig:radial-correspondence}
	\end{figure}
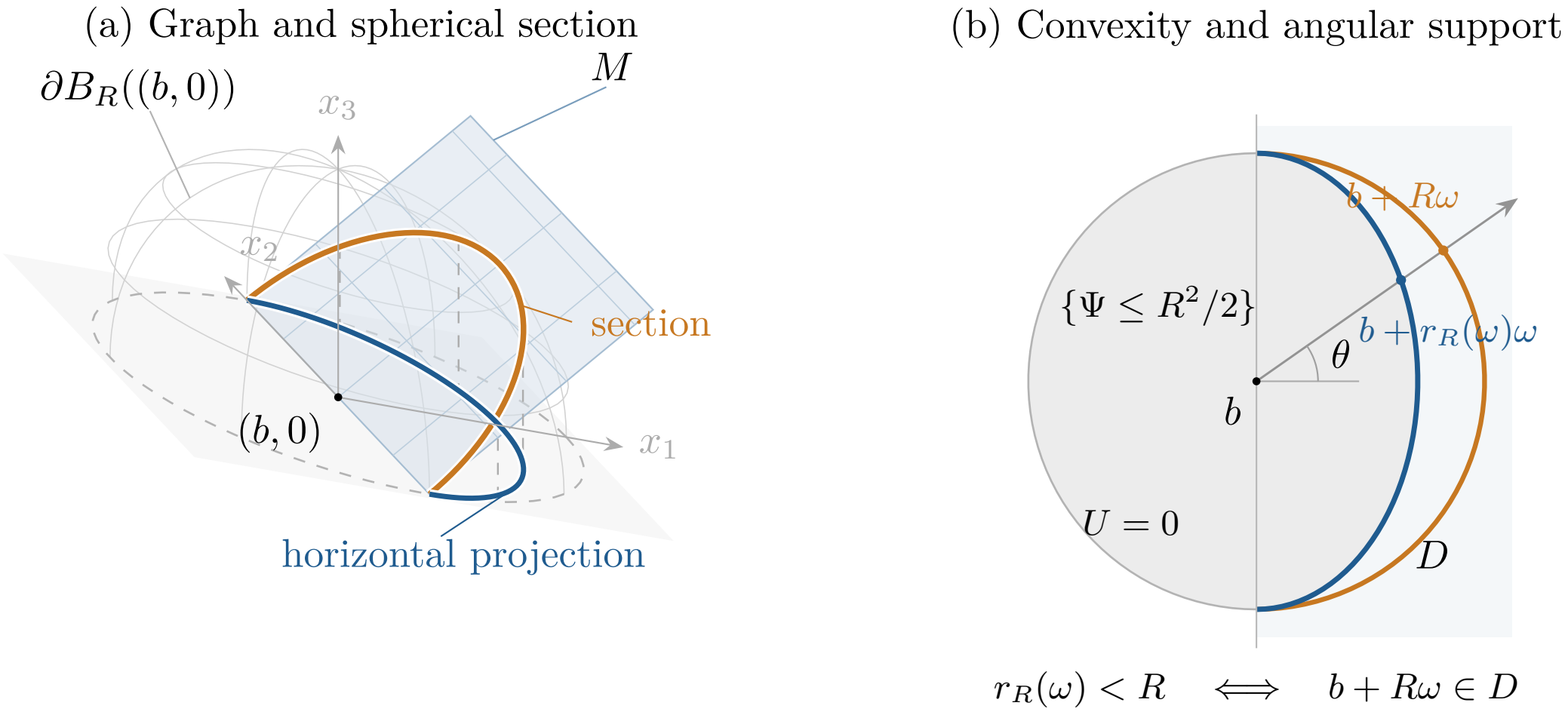
	
	\subsection{Notation for spherical sections}
	\label{subsec:spherical-notation}
	We use the following notation throughout the remaining sections.
	Translate the common zero center to $0$, and set $\rho=|(x,u(x))|$.
	For $R>0$, we write
	\[
	C_R=R^{-1}(M\cap\partial B_R),\qquad
	\Gamma=R^{-1}(x,u(x)),\qquad z=\Gamma\cdot e_3=u/R.
	\]
	Thus $C_R$ is the spherical section rescaled to the unit sphere, and
	$z$ is its height. On each positive angular component,
	\begin{equation}\label{eq:spherical-parametrization}
		\Gamma(\theta)=
		\bigl(\sqrt{1-z(\theta)^2}\cos\theta,
		\sqrt{1-z(\theta)^2}\sin\theta,z(\theta)\bigr).
	\end{equation}
	We write $\chi=(1-z^2)^{-1/2}$, so the projected radial coordinate
	is $r_R=R/\chi$. For a single arc parametrized on
	$[\theta_-,\theta_+]$, its angular width is
	$\alpha=\theta_+-\theta_-$. For the full section, we use the total width
	\[
	\alpha(R)=\mathcal{L}^{1}\bigl(\{\theta\in[0,2\pi):R\omega(\theta)\in D\}\bigr),
	\]
	where $\mathcal{L}^{1}$ denotes one-dimensional Lebesgue measure.
	Lemma~\ref{lem:convex-forward} identifies this set with the positive
	angular support of $C_R$.
	
	Let $d\sigma$ denote arclength on $M\cap\partial B_R$, and let
	$d\ell=R^{-1}d\sigma$ denote arclength on $C_R$. Differentiating
	\eqref{eq:spherical-parametrization} gives
	\begin{equation}\label{eq:spherical-arclength}
		\frac{d\ell}{d\theta}=|\Gamma'(\theta)|
		=\sqrt{1-z^2+\frac{(z')^2}{1-z^2}},\qquad
		z_\ell:=\frac{dz}{d\ell}
		=\frac{z'}{\sqrt{1-z^2+(z')^2/(1-z^2)}}.
	\end{equation}
	Throughout the paper, primes denote differentiation with respect to
	$\theta$; derivatives with respect to other variables are written
	explicitly. In particular $|z_\ell|\le1$.
	These coordinate and arclength conventions also apply to an arbitrary
	spherical arc written in the form \eqref{eq:spherical-parametrization}.
	
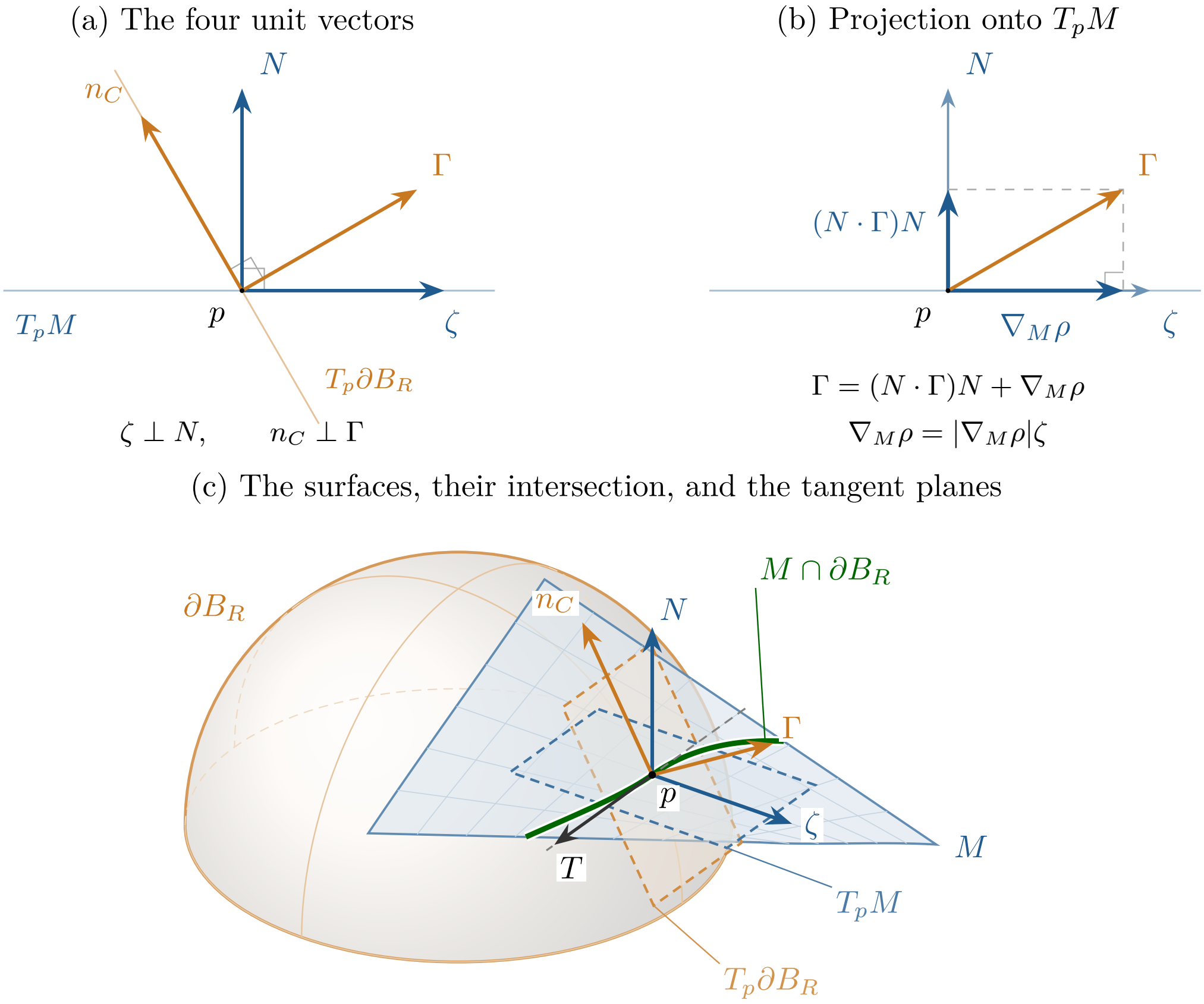
\begin{figure}[!htbp]
		\centering
		\begin{minipage}[t]{.49\textwidth}
			\vspace{0pt}\centering
			\begin{tikzpicture}[x=2.25cm,y=2.25cm,font=\small,>=Stealth]
				\path[use as bounding box] (-1.48,-.77) rectangle (1.49,1.43);
				\node at (0,1.33) {(a) The four unit vectors};
				% The slice is perpendicular to the tangent of the intersection curve.
				% Coordinates in the orthonormal basis (zeta,N): Gamma=(sqrt(3)/2,1/2).
				\draw[figureblue!40,line width=.55pt] (-1.18,0)--(1.25,0);
				\draw[figureorange!45,line width=.55pt]
				(.38,-.65818)--(-.63,1.09119);
				\node[figureblue,anchor=north west,font=\footnotesize] at (-1.18,-.06)
				{$T_pM$};
				\node[figureorange,anchor=west,font=\footnotesize] at (.35,-.45)
				{$T_p\partial B_R$};
				\draw[gray!70,line width=.4pt] (.11,0)--(.11,.11)--(0,.11);
				\draw[gray!70,line width=.4pt]
				(.10392,.06)--(.04392,.16392)--(-.06,.10392);
				\draw[->,figureblue,line width=1.1pt] (0,0)--(0,1);
				\node[figureblue,anchor=south west] at (.025,1.01) {$N$};
				\draw[->,figureblue,line width=1.1pt] (0,0)--(1,0);
				\node[figureblue,anchor=north] at (1.04,-.035) {$\zeta$};
				\draw[->,figureorange,line width=1.1pt] (0,0)--(.86603,.5);
				\node[figureorange,anchor=south west] at (.88,.51) {$\Gamma$};
				\draw[->,figureorange,line width=1.1pt] (0,0)--(-.5,.86603);
				\node[figureorange,anchor=south east] at (-.52,.87) {$n_C$};
				\fill (0,0) circle (.75pt);
				\node[anchor=north east] at (-.025,-.025) {$p$};
				\node[font=\footnotesize] at (0,-.71)
				{$\zeta\perp N,\qquad n_C\perp\Gamma$};
			\end{tikzpicture}
		\end{minipage}\hfill
		\begin{minipage}[t]{.49\textwidth}
			\vspace{0pt}\centering
			\begin{tikzpicture}[x=2.25cm,y=2.25cm,font=\small,>=Stealth]
				\path[use as bounding box] (-1.48,-.77) rectangle (1.49,1.43);
				\node at (0,1.33) {(b) Projection onto $T_pM$};
				\draw[figureblue!40,line width=.55pt] (-1.18,0)--(1.25,0);
				\draw[->,figureblue!65,line width=.7pt] (0,0)--(0,1);
				\node[figureblue,anchor=south west] at (.025,1.01) {$N$};
				\draw[->,figureblue!65,line width=.7pt] (0,0)--(1,0);
				\node[figureblue,anchor=north] at (1.10,-.035) {$\zeta$};
				\draw[gray!65,dashed,line width=.5pt]
				(0,.5)--(.86603,.5)--(.86603,0);
				\draw[gray!65,line width=.4pt]
				(.77603,0)--(.77603,.09)--(.86603,.09);
				\draw[->,figureblue,line width=1.25pt] (0,0)--(.86603,0);
				\node[figureblue,anchor=north] at (.43,-.055) {$\nabla_M\rho$};
				\draw[->,figureblue,line width=1.25pt] (0,0)--(0,.5);
				\node[figureblue,anchor=east,font=\footnotesize] at (-.045,.33) {$(N\cdot\Gamma)N$};
				\draw[->,figureorange,line width=1.1pt] (0,0)--(.86603,.5);
				\node[figureorange,anchor=south west] at (.88,.51) {$\Gamma$};
				\fill (0,0) circle (.75pt);
				\node[anchor=north east] at (-.025,-.025) {$p$};
				\node[font=\footnotesize] at (0,-.48)
				{$\Gamma=(N\cdot\Gamma)N+\nabla_M\rho$};
				\node[font=\footnotesize] at (0,-.71)
				{$\nabla_M\rho=|\nabla_M\rho|\zeta$};
			\end{tikzpicture}
		\end{minipage}
		\par\medskip
		% Local orthonormal coordinates (zeta,T,N), with p at the origin.
		% Exact model: z=x*tan(y/3), sphere radius 1.6, center -1.6*Gamma.
		% Orthographic camera: azimuth 35 degrees, elevation 30 degrees.
		% Both projection rows have length 1.9 cm and are perpendicular;
		% The upper hemisphere is bounded by an upper circular silhouette
		% and the front half of its projected equator (an ellipse).
		\begin{tikzpicture}[
			x={(1.556389cm,-.544898cm)},
			y={(-1.089795cm,-.778194cm)},z={(0cm,1.645448cm)},
			font=\small,>=Stealth,
			declare function={
				sheetheight(\v,\w)=\v*tan(deg(\w/3));
				sectionx(\w)=-\w^2/(1.6*(sqrt(3)/2+tan(deg(\w/3))/2)
				+sqrt(1.6^2*(sqrt(3)/2+tan(deg(\w/3))/2)^2
				-(1+tan(deg(\w/3))^2)*\w^2));
			}]
			\path[use as bounding box] (-5.5cm,-2.55cm) rectangle (4.25cm,3.46cm);
			\node at (-.62cm,3.19cm)
			{(c) The surfaces, their intersection, and the tangent planes};
			
			% Upper hemisphere containing the entire displayed intersection.
			\coordinate (sphere-center) at ({-1.6*sqrt(3)/2},0,-.8);
			\begin{scope}
				\clip ([xshift=3.04cm]sphere-center)
				arc[start angle=0,end angle=180,radius=3.04cm]
				arc[start angle=180,end angle=360,x radius=3.04cm,y radius=1.52cm]
				-- cycle;
				\shade[ball color=figureorange!18,opacity=.26]
				(sphere-center) circle[radius=3.04cm];
			\end{scope}
			\draw[figureorange!75,line width=.9pt]
			([xshift=3.04cm]sphere-center)
			arc[start angle=0,end angle=180,radius=3.04cm]
			arc[start angle=180,end angle=360,x radius=3.04cm,y radius=1.52cm];
			% Equator and upper meridians: rear portions dashed, front portions solid.
			\draw[figureorange!28,densely dashed,line width=.4pt]
			plot[domain=145:325,variable=\t,samples=55]
			({-1.6*sqrt(3)/2+1.6*cos(\t)},{1.6*sin(\t)},-.8);
			\draw[figureorange!44,line width=.45pt]
			plot[domain=-35:145,variable=\t,samples=55]
			({-1.6*sqrt(3)/2+1.6*cos(\t)},{1.6*sin(\t)},-.8);
			\draw[figureorange!28,densely dashed,line width=.4pt]
			plot[domain=135.187869:180,variable=\t,samples=55]
			({-1.6*sqrt(3)/2+1.6*cos(\t)},0,{-.8+1.6*sin(\t)});
			\draw[figureorange!44,line width=.45pt]
			plot[domain=0:135.187869,variable=\t,samples=55]
			({-1.6*sqrt(3)/2+1.6*cos(\t)},0,{-.8+1.6*sin(\t)});
			\draw[figureorange!28,densely dashed,line width=.4pt]
			plot[domain=125.176738:180,variable=\t,samples=55]
			({-1.6*sqrt(3)/2},{1.6*cos(\t)},{-.8+1.6*sin(\t)});
			\draw[figureorange!44,line width=.45pt]
			plot[domain=0:125.176738,variable=\t,samples=55]
			({-1.6*sqrt(3)/2},{1.6*cos(\t)},{-.8+1.6*sin(\t)});
			\node[figureorange,anchor=south east] at (-4.38cm,1.58cm) {$\partial B_R$};
			
			% A local minimal-surface patch, transparent so that the sphere stays visible.
			\path[fill=figureblue!14,fill opacity=.72,
			draw=figureblue!70,line width=.7pt]
			plot[domain=-1.4:1.4,variable=\t,samples=31]
			(\t,-.9,{sheetheight(\t,-.9)})
			-- plot[domain=-.9:.9,variable=\t,samples=31]
			(1.4,\t,{sheetheight(1.4,\t)})
			-- plot[domain=1.4:-1.4,variable=\t,samples=31]
			(\t,.9,{sheetheight(\t,.9)})
			-- plot[domain=.9:-.9,variable=\t,samples=31]
			(-1.4,\t,{sheetheight(-1.4,\t)}) -- cycle;
			\foreach \v in {-1.05,-.7,-.35,0,.35,.7,1.05}{
				\draw[figureblue!26,line width=.3pt]
				plot[domain=-.9:.9,variable=\t,samples=25]
				(\v,\t,{sheetheight(\v,\t)});
			}
			\foreach \w in {-.6,-.3,0,.3,.6}{
				\draw[figureblue!26,line width=.3pt]
				plot[domain=-1.4:1.4,variable=\t,samples=25]
				(\t,\w,{sheetheight(\t,\w)});
			}
			\node[figureblue,anchor=west] at (1.44,-.9,{sheetheight(1.4,-.9)}) {$M$};
			
			% Smaller flat patches indicate the tangent planes at p.
			\filldraw[fill=figureorange!18,fill opacity=.45,
			draw=figureorange!85,densely dashed,line width=.8pt]
			(.325,-.45,-.56292)--(-.325,-.45,.56292)
			--(-.325,.45,.56292)--(.325,.45,-.56292)--cycle;
			\filldraw[fill=figureblue!16,fill opacity=.45,
			draw=figureblue!85,densely dashed,line width=.8pt]
			(-.7,-.45,0)--(.85,-.45,0)--(.85,.45,0)--(-.7,.45,0)--cycle;
			
			% The actual intersection of the displayed surface patch with the sphere.
			\draw[white,line width=3.1pt]
			plot[domain=-.9:.9,variable=\t,samples=65]
			({sectionx(\t)},\t,{sheetheight(sectionx(\t),\t)});
			\draw[green!40!black,line width=1.7pt]
			plot[domain=-.9:.9,variable=\t,samples=65]
			({sectionx(\t)},\t,{sheetheight(sectionx(\t),\t)});
			\draw[black!50,densely dashed,line width=.6pt]
			(0,-.95,0)--(0,1.08,0);
			\draw[->,black!80,line width=1pt] (0,0,0)--(0,1,0);
			\node[anchor=north west,fill=white,inner sep=1pt]
			at (.05,1.05,-.015) {$T$};
			
			% The same four unit vectors as in panels (a) and (b).
			\draw[->,figureblue,line width=1.15pt] (0,0,0)--(1,0,0);
			\node[figureblue,anchor=west,fill=white,inner sep=1pt]
			at (1.06,0,.01) {$\zeta$};
			\draw[->,figureblue,line width=1.15pt] (0,0,0)--(0,0,1);
			\node[figureblue,anchor=south west,fill=white,inner sep=1pt]
			at (.025,0,1.03) {$N$};
			\draw[->,figureorange,line width=1.15pt] (0,0,0)--(.86603,0,.5);
			\node[figureorange,anchor=south west,fill=white,inner sep=1pt]
			at (.9,0,.52) {$\Gamma$};
			\draw[->,figureorange,line width=1.15pt] (0,0,0)--(-.5,0,.86603);
			\node[figureorange,anchor=south east,fill=white,inner sep=1pt]
			at (-.52,0,.9) {$n_C$};
			\fill (0,0,0) circle[radius=1.2pt];
			\node[anchor=north west,fill=white,inner sep=1pt]
			at (.03,0,-.055) {$p$};
			
			\draw[figureblue!80,line width=.45pt]
			(.85,.45,0)--(2.0cm,-1.25cm)
			node[anchor=north west,fill=white,inner sep=1pt] {$T_pM$};
			\draw[figureorange!80,line width=.45pt]
			(.325,.45,-.56292)--(.75cm,-2.1cm)
			node[anchor=north west,fill=white,inner sep=1pt] {$T_p\partial B_R$};
			\draw[green!40!black,line width=.45pt]
			({sectionx(-.8)},-.8,{sheetheight(sectionx(-.8),-.8)})
			--(1.15cm,2.08cm)
			node[anchor=south west,fill=white,inner sep=1pt] {$M\cap\partial B_R$};
		\end{tikzpicture}
		
		\caption{Local geometry at $p\in M\cap\partial B_R$.
			In (c), only the upper portion of the orange sphere $\partial B_R$
			containing the intersection is shown, together with a local blue
			patch of $M$; the dark curve is their intersection.
			The smaller flat patches with dashed edges lie in $T_pM$ and
			$T_p\partial B_R$. Their common line is tangent to the intersection
			at $p$, and $T$ is a unit vector along this line.
			Panels (a) and (b) are views in the plane perpendicular to $T$.
			The vectors $N$ and $\Gamma$ are the unit normals, while $\zeta$
			and $n_C$ are the respective unit conormals to the intersection.
			Panel (b) decomposes $\Gamma$ into its normal and tangential
			components relative to $T_pM$. The pictures show $0<N\cdot\Gamma<1$; the formulas hold
			whenever $|N\cdot\Gamma|<1$.}
		\label{fig:section-vectors}
	\end{figure}

	The normal $N$ and its vertical component $\nu$ are fixed at the
	beginning of this section. At $p\in M\cap\partial B_R$, the radial
	vector $\Gamma=p/R$ is the outward unit normal to the sphere. Its
	orthogonal projection onto $T_pM$ is
	\[
	\nabla_M\rho=\Gamma-(N\cdot\Gamma)N,\qquad
	|\nabla_M\rho|=\sqrt{1-(N\cdot\Gamma)^2}>0,
	\]
	where positivity follows from Lemma~\ref{lem:convex-forward}.
	We define
	\begin{equation}\label{eq:section-frame}
		\begin{gathered}
			\zeta=\frac{\nabla_M\rho}{|\nabla_M\rho|},\qquad
			n_C=\frac{N-(N\cdot\Gamma)\Gamma}{|\nabla_M\rho|},\\
			\delta=\zeta\cdot e_3
			=\frac{z-(N\cdot\Gamma)\nu}{|\nabla_M\rho|}.
		\end{gathered}
	\end{equation}
	In expressions on $C_R$, quantities defined on $M$ are evaluated
	at the corresponding point $R\Gamma$.
	These vectors are illustrated in Figure~\ref{fig:section-vectors}.
	By construction, we have
	\[
	N\cdot\zeta=0,\qquad |\zeta|=1,\qquad
	\frac{\partial\rho}{\partial\zeta}=|\nabla_M\rho|>0.
	\]
	Thus $\zeta$ lies in the tangent plane to $M$, is perpendicular
	to the spherical section, and points out of $M\cap B_R$.
	It is therefore the outward unit conormal along this part of the
	boundary. Since $u=x_3|_M$,
	\[
	\nabla_Mu=e_3-\nu N,\qquad
	\frac{\partial u}{\partial\zeta}
	=(e_3-\nu N)\cdot\zeta=e_3\cdot\zeta=\delta.
	\]
	In particular, $|\delta|\le1$.
	
	Similarly, $N-(N\cdot\Gamma)\Gamma$ is the orthogonal projection of $N$
	onto the tangent plane to the sphere and has norm $|\nabla_M\rho|$. Both $N$
	and $\Gamma$ are perpendicular to the tangent of the section,
	so $n_C$ is a unit conormal to the section within the sphere.
	Its orientation is fixed by
	\[
	n_C\cdot\Gamma=0,\qquad N\cdot n_C=|\nabla_M\rho|>0.
	\]
	The two orthogonal decompositions and their consequence are
	\[
	\begin{aligned}
		\Gamma&=(N\cdot\Gamma)N+|\nabla_M\rho|\zeta,\\
		N&=(N\cdot\Gamma)\Gamma+|\nabla_M\rho|n_C,\\
		\zeta&=|\nabla_M\rho|\Gamma-(N\cdot\Gamma)n_C.
	\end{aligned}
	\]
	
	To express their components, we use the orthonormal spherical frame
	\[
	e_\theta=(-\sin\theta,\cos\theta,0),\qquad
	e_\eta=(-z\cos\theta,-z\sin\theta,\sqrt{1-z^2}).
	\]
	The supporting-plane inequality \eqref{eq:strict-ray} gives
	\[
	n_C\cdot e_\eta=\frac{\nu-(N\cdot\Gamma)z}{|\nabla_M\rho|\sqrt{1-z^2}}
	=\frac{\nu\,x\cdot\nabla\Psi}{R^2|\nabla_M\rho|\sqrt{1-z^2}}>0.
	\]
	Consequently the unit tangent in the direction of increasing polar
	angle is $(n_C\cdot e_\eta)e_\theta-(n_C\cdot e_\theta)e_\eta$.
	Taking vertical and angular components yields
	\begin{equation}\label{eq:section-frame-identities}
		\begin{aligned}
			z_\ell&=-\sqrt{1-z^2}(n_C\cdot e_\theta),\qquad
			\theta_\ell=\frac{n_C\cdot e_\eta}{\sqrt{1-z^2}},\\
			\delta&=|\nabla_M\rho|z-(N\cdot\Gamma)\sqrt{1-z^2}(n_C\cdot e_\eta),\\
			\nu&=(N\cdot\Gamma)z+|\nabla_M\rho|\sqrt{1-z^2}(n_C\cdot e_\eta).
		\end{aligned}
	\end{equation}
	In particular, $(n_C\cdot e_\theta)^2+(n_C\cdot e_\eta)^2=1$.
	
	\section{Radial energy and the component bound}
	\label{sec:global-component-bound}
	
	We prove that at most two positive phases have pairwise disjoint domains.
	The geometric reduction in Section~\ref{sec:curvature} identifies their
	spherical sections with disjoint angular supports. The argument below
	converts the total angular width into growth of a bounded Dirichlet energy.
	We first state the two spherical estimates needed for this argument;
	their proofs are given in Section~\ref{sec:affine-rayleigh}.
	
	\subsection{Spherical estimates}
	We use the spherical parametrization and arclength conventions of
	Section~\ref{subsec:spherical-notation}. Fix $\theta_-<\theta_+$, set
	$\alpha=\theta_+-\theta_->0$, and let
	$z\in C^2((\theta_-,\theta_+))\cap C([\theta_-,\theta_+])$ satisfy
	\begin{equation}\label{condition of z}
		z(\theta_-)=z(\theta_+)=0,\qquad
		0<z(\theta)<1\quad(\theta_-<\theta<\theta_+).
	\end{equation}
	Let $\Gamma$ be the curve in \eqref{eq:spherical-parametrization}.
	Its projected-convexity condition is
	\begin{equation}\label{eq:convex-projected-profile}
		\chi+\chi''\ge0\quad\hbox{on }(\theta_-,\theta_+),
	\end{equation}
	where $\chi$ is defined in Section~\ref{subsec:spherical-notation} and
	primes on $\chi$ denote differentiation with respect to $\theta$.
	The width $\alpha$ measures planar angle; $\ell$ measures spherical
	arclength. All endpoint integrals are improper limits. For arbitrary
	finite angular intervals, integrals are taken along the parametrized
	curve, counting multiplicity.
	
	\begin{theorem}[Spherical length and height estimates]
		\label{thm:affine-rayleigh}
		Define the decreasing affine function
		\begin{equation}\label{eq:affine-choice}
			\lambda(\alpha)=\frac{\sqrt6}{4}
			\left(3-\frac{2\alpha}{\pi}\right),\qquad\alpha>0.
		\end{equation}
		For every $z\in C^2((\theta_-,\theta_+))\cap C([\theta_-,\theta_+])$
		satisfying \eqref{condition of z} and
		\eqref{eq:convex-projected-profile}, with
		$\alpha=\theta_+-\theta_->0$, the curve has finite length and satisfies
		\[
		\int_\Gamma d\ell\le\frac\pi2\alpha,
		\]
		together with
		\begin{equation}
			\left(\frac{\displaystyle\int_\Gamma z_\ell^2\,d\ell}
			{\displaystyle\int_\Gamma z^2\,d\ell}\right)^{1/2}
			\ge\lambda(\alpha).                \label{eq:affine-rayleigh}
		\end{equation}
		More generally, let $\{\Gamma_j\}_{j\in\mathcal J}$ be a nonempty
		finite or countable family of such parametrized curves, with height
		functions $z_j$ and widths $\alpha_j$. If
		$0<\alpha=\sum_j\alpha_j<\infty$, then
		\[
		\sum_j\int_{\Gamma_j}d\ell\le\frac\pi2\alpha,
		\]
		and
		\[
		\left(\frac{\displaystyle\sum_j\int_{\Gamma_j}(z_j)_\ell^2\,d\ell}
		{\displaystyle\sum_j\int_{\Gamma_j}z_j^2\,d\ell}\right)^{1/2}
		\ge\lambda(\alpha).
		\]
		The two energy sums are finite and the denominator is positive.
	\end{theorem}
	
	Whenever the positive angular support is a nonempty proper subset of the circle,
	Lemma~\ref{lem:convex-forward} verifies the hypotheses of this theorem
	for each of its component arcs. The height
	vanishes at finite endpoints, remains below $1$, and satisfies
	\eqref{eq:convex-projected-profile}. The countable-family statement
	therefore applies to the whole section.
	
	\subsection{Radial energy identities}
	We retain the notation of Section~\ref{subsec:spherical-notation}.
	The following identities will also be used in the sublinear argument.
	
	\begin{lemma}[Excess and its radial derivative]
		\label{lem:whole-link-flux}
		Let $(D,u)$ satisfy the hypotheses of Lemma~\ref{lem:sharp-curvature},
		and assume $0\notin D$. Suppose there is $R_0>0$ such that
		\[
		\varnothing\ne D\cap\partial B_R\ne\partial B_R
		\qquad\text{for every }R>R_0.
		\]
		Use $C_R$, $\alpha(R)$, $z$, and $\delta$ as defined in
		Section~\ref{subsec:spherical-notation}, and put
		\[
		P(R)=R^{-2}\int_{M\cap B_R}|\nabla_Mu|^2\,dA,
		\qquad s=\log R.
		\]
		Then $P(R)<\infty$ for every $R>R_0$, and
		$s\mapsto P(e^s)$ belongs to $AC_{\rm loc}((\log R_0,\infty))$.
		For every $R>R_0$,
		\begin{equation}
			P=\int_{C_R}z\delta\,d\ell,\qquad
			0\le P\le\frac\pi2\alpha\le\pi^2,             \label{eq:whole-link-flux}
		\end{equation}
		where $\ell$ is arclength on $C_R$. Regarding $P$ as a function of
		$s=\log R$, we have, for almost every $s>\log R_0$,
		\begin{equation}
			\frac{dP}{ds}+2P=\int_{C_R}\frac{\delta^2+z_\ell^2}{|\nabla_M\rho|}\,d\ell. \label{eq:whole-link-derivative}
		\end{equation}
	\end{lemma}
	\begin{proof}
		We first prove the flux identity and energy finiteness for each
		fixed $R>R_0$, and then differentiate with respect to $R$.
		
		\emph{Step 1:} Fix $R>R_0$. The set $D\cap\partial B_R$ is a countable
		union of disjoint open arcs; denote their angular widths by $\alpha_j$.
		Lemma~\ref{lem:convex-forward} identifies these arcs with the components
		of $C_R$ and verifies the hypotheses of Theorem~\ref{thm:affine-rayleigh}
		on each component. Summing their length bounds gives
		\begin{equation}\label{eq:whole-link-length}
			\int_{C_R}d\ell\le\frac\pi2\sum_j\alpha_j
			=\frac\pi2\alpha\le\pi^2.
		\end{equation}
		In particular, the integrals of $z^2$ and $z_\ell^2$ over $C_R$
		are finite, since $0\le z\le1$ and $|z_\ell|\le1$.
		The original section has length $R\int_{C_R}d\ell<\infty$.
		
		All level sets in this proof are taken in $M$.
		By Lemma~\ref{lem:convex-forward}, $|\nabla_M\rho|>0$ on $M$. The regular level set theorem therefore
		implies that $M\cap\partial B_R=\{\rho=R\}$ is a smooth
		one-dimensional submanifold of $M$. In particular, the restriction
		\[
		u|_{M\cap\partial B_R}:M\cap\partial B_R\longrightarrow\R
		\]
		is a smooth function on this submanifold.
		Choose $\varepsilon>0$ to be a regular value of both
		$u:M\to\R$ and this restriction.
		Explicitly, these conditions mean
		\[
		\begin{aligned}
			\nabla_Mu(p)&\ne0
			&&\text{if }u(p)=\varepsilon,\\
			\frac{du}{d\sigma}(p)&\ne0
			&&\text{if }\rho(p)=R\text{ and }u(p)=\varepsilon,
		\end{aligned}
		\]
		where $\sigma$ is a local arclength parameter along the spherical
		section in the second line, and $du/d\sigma$ is the derivative
		of the height along this curve. Applying Sard's theorem in a countable
		atlas on each of the two manifolds shows that the critical values
		of each map form a set of $\mathcal L^1$-measure zero. Their union
		also has measure zero, so almost every $\varepsilon>0$ satisfies
		both conditions, and such values can be chosen to decrease to zero.
		For such a value $\varepsilon$, write
		\[
		\Omega_\varepsilon
		=\{p\in M:\rho(p)<R,\ u(p)>\varepsilon\}.
		\]
		Its closure is compact in $M$: positions are bounded by $R$,
		and the lower height bound $\varepsilon$ excludes approach to
		$\partial D$ by continuity of the zero boundary values.
		The boundary of $\Omega_\varepsilon$, apart from its corner
		points, consists of
		\[
		\{p\in M:\rho(p)=R,\ u(p)>\varepsilon\},\qquad
		\{p\in M:\rho(p)<R,\ u(p)=\varepsilon\}.
		\]
		The first is smooth because $|\nabla_M\rho|>0$; the second
		is smooth by the regular-value condition for $u$. At a point
		where $\rho=R$ and $u=\varepsilon$, let $T$ be the unit tangent
		to $\{\rho=R\}$ in the direction of increasing $\sigma$. Then
		\[
		\langle\nabla_Mu,T\rangle=\frac{du}{d\sigma}\ne0,
		\qquad
		\langle\nabla_M\rho,T\rangle=\frac{d\rho}{d\sigma}=0.
		\]
		Since $\nabla_M\rho\ne0$, these identities show that
		$\nabla_Mu$ and $\nabla_M\rho$ are linearly independent.
		Thus the level curves $\{u=\varepsilon\}$ and $\{\rho=R\}$
		meet transversely. Their intersection is compact and
		discrete, hence finite. Consequently the closure of $\Omega_\varepsilon$ is a compact
		smooth surface with corners.
		Since height is an ambient coordinate function on a minimal
		surface, $\Delta_Mu=0$. By the divergence theorem on $M$, we have
		\[
		\begin{aligned}
			\int_{\Omega_\varepsilon}|\nabla_Mu|^2\,dA
			&=\int_{\Omega_\varepsilon}\bigl(|\nabla_Mu|^2+(u-\varepsilon)\Delta_Mu\bigr)\,dA\\
			&=\int_{\Omega_\varepsilon}	\operatorname{div}_M\bigl((u-\varepsilon)\nabla_Mu\bigr) \,dA\\
			&=\int_{\partial\Omega_\varepsilon}
			(u-\varepsilon)\partial_{\rm out}u\,d\sigma, 
		\end{aligned}
		\]
		where $\partial_{\rm out}$ is differentiation along the outward
		unit conormal in $M$, and $d\sigma$ denotes arclength on each
		smooth boundary portion. 
		On the spherical boundary portion $\{\rho=R,u>\varepsilon\}$,
		the outward unit conormal of $\Omega_{\varepsilon}$
		is  $\nabla_M\rho/|\nabla_M\rho|=\zeta$ (see
		Figure~\ref{fig:section-vectors}), hence
		\[
		\partial_{\rm out}u
		=\nabla_Mu\cdot\zeta=e_3\cdot\zeta=\delta.
		\]
		On the other boundary portion $\{\rho<R,u=\varepsilon\}$,
		the outward unit conormal of $\Omega_{\varepsilon}$ is $-\nabla_Mu/|\nabla_Mu|$, hence
		$\partial_{\rm out}u=-|\nabla_Mu|$. Since the corner points have
		zero arclength, we substitute the two boundary contributions to obtain
		\[
		\begin{aligned}
			\int_{\Omega_\varepsilon}|\nabla_Mu|^2\,dA
			&=\int_{\{\rho=R,\,u>\varepsilon\}}(u-\varepsilon)\delta\,d\sigma
			-\int_{\{\rho<R,\,u=\varepsilon\}}(u-\varepsilon)|\nabla_Mu|\,d\sigma\\
			&=\int_{\{\rho=R,\,u>\varepsilon\}}(u-\varepsilon)\delta\,d\sigma.
		\end{aligned}
		\]
		
		On the spherical boundary, $u=Rz$ and $d\sigma=R\,d\ell$.
		After division by $R^2$, we have
		\[
		\frac1{R^2}\int_{\Omega_\varepsilon}|\nabla_Mu|^2\,dA
		=\int_{C_R\cap\{z>\varepsilon/R\}}
		(z-\varepsilon/R)\delta\,d\ell.
		\]
		Let $\varepsilon\searrow0$ through the  regular values
		chosen above. The regions $\Omega_\varepsilon$ increase to
		$M\cap B_R$, so the left side converges monotonically to $P(R)$. On the right, we extend the
		integrand by zero to all of $C_R$. The extended integrand converges
		pointwise to $z\delta$ and has absolute value bounded by $1$, since
		$0\le z\le1$ and $|\delta|\le1$. The length bound
		\eqref{eq:whole-link-length} therefore permits dominated
		convergence. Thus
		\[
		P(R)=\int_{C_R}z\delta\,d\ell<\infty,
		\qquad
		0\le P(R)\le\int_{C_R}z|\delta|\,d\ell
		\le\int_{C_R}d\ell\le\frac\pi2\alpha(R).
		\]
		This proves \eqref{eq:whole-link-flux}.
		
		\emph{Step 2:} Each level set of $\rho$ has zero surface area,
		since it is a smooth one-dimensional submanifold of $M$.
		For $R_0<R_1<R_2$, the coarea formula therefore gives
		\[
		\begin{aligned}
			\int_{M\cap (B_{R_2} \setminus B_{R_{1}} ) }|\nabla_Mu|^2\,dA
			=\int_{\{R_1<\rho<R_2\}}|\nabla_Mu|^2\,dA=\int_{R_1}^{R_2}
			\left(\int_{\{\rho=t\}}
			\frac{|\nabla_Mu|^2}{|\nabla_M\rho|}\,d\sigma\right)dt.
		\end{aligned}
		\]
		The left side is finite by Step~1. Hence the nonnegative inner
		integral is locally integrable as a function of $t$. The radial
		energy is therefore locally absolutely continuous, and
		\[
		\frac{d}{dR}\int_{M\cap B_R}|\nabla_Mu|^2\,dA
		=\int_{M\cap\partial B_R}
		\frac{|\nabla_Mu|^2}{|\nabla_M\rho|}\,d\sigma
		\quad\text{for almost every }R>R_0.
		\]
		Multiplication by $R^{-2}$ and the smooth change of variable
		$R=e^s$ show that $s\mapsto P(e^s)$ is locally absolutely
		continuous as well.
		
		\emph{Step 3:} At a point of $M\cap\partial B_R$, the unit tangent in the
		direction of increasing polar angle and the outward conormal
		$\zeta$ form an orthonormal basis of the tangent plane to $M$, hence
		\[
		|\nabla_Mu|^2
		=\left(\frac{du}{d\sigma}\right)^2
		+\left(\frac{\partial u}{\partial\zeta}\right)^2.
		\]
		Along this fixed-radius section, $u=Rz$ and $d\sigma=R\,d\ell$,
		so
		\[
		\frac{du}{d\sigma}
		=R\frac{dz}{d\ell}\frac{d\ell}{d\sigma}=z_\ell,
		\qquad \frac{\partial u}{\partial\zeta}=\delta.
		\]
		Therefore,  $|\nabla_Mu|^2=z_\ell^2+\delta^2$.
		Since $d/ds=R\,d/dR$, differentiation of the definition of $P$
		and substitution of Step~2 yield
		\[
		\begin{aligned}
			\frac{dP}{ds}
			&=R\frac{d}{dR}\left[
			R^{-2}\int_{M\cap B_R}|\nabla_Mu|^2\,dA\right]\\
			&=-2P+\frac1R\int_{M\cap\partial B_R}
			\frac{|\nabla_Mu|^2}{|\nabla_M\rho|}\,d\sigma\\
			&=-2P+\int_{C_R}\frac{\delta^2+z_\ell^2}{|\nabla_M\rho|}\,d\ell
			\quad\text{for almost every }s>\log R_0.
		\end{aligned}
		\]
		This proves \eqref{eq:whole-link-derivative}. 
		
	\end{proof}
	
	By \eqref{eq:whole-link-flux} and the Cauchy--Schwarz inequality, we have
	\[
	P^2\le\left(\int_{C_R}z^2\,d\ell\right)
	\left(\int_{C_R}\delta^2\,d\ell\right).
	\]
	Since $0<|\nabla_M\rho|\le1$, the arithmetic--geometric mean inequality gives,
	for almost every $s>\log R_0$,
	\[
	\begin{aligned}
		\frac{dP}{ds}+2P
		&\ge\int_{C_R}\delta^2\,d\ell+\int_{C_R}z_\ell^2\,d\ell\ge2\left(\int_{C_R}\delta^2\,d\ell
		\int_{C_R}z_\ell^2\,d\ell\right)^{1/2}\ge2P\left(\frac{\displaystyle\int_{C_R}z_\ell^2\,d\ell}
		{\displaystyle\int_{C_R}z^2\,d\ell}\right)^{1/2}.
	\end{aligned}
	\]
	Thus, wherever $P>0$,
	\begin{equation}\label{eq:radial-rayleigh}
		\frac{d}{ds}\log P\ge2\left[
		\left(\frac{\displaystyle\int_{C_R}z_\ell^2\,d\ell}
		{\displaystyle\int_{C_R}z^2\,d\ell}\right)^{1/2}-1\right]
		\quad\hbox{for almost every }s.
	\end{equation}

	\subsection{Exclusion of three phases}
	The estimate \eqref{eq:radial-rayleigh} explains the choice of an affine
	lower bound: it can be summed using only the total angular width.
	At the average width $2\pi/3$, it must be strictly greater than $1$.
	Theorem~\ref{thm:affine-rayleigh} supplies this strict inequality, since
	$\lambda(2\pi/3)^2=25/24$.
	
	\begin{theorem}[At most two positive phases]
		\label{thm:at-most-two-components}
		Let $\{(D_i,u_i)\}_{i\in\mathcal I}$ be a family of positive phases
		as defined in Section~1. If $D_i\cap D_j=\varnothing$ for every
		$i\ne j$, then $|\mathcal I|\le2$.
	\end{theorem}
	\begin{proof}
		Suppose there are three positive phases. Choose the common center
		as in Section~1. Every sufficiently large base circle meets all three
		domains in disjoint nonempty open sets. Lemma~\ref{lem:convex-forward}
		identifies these angular sets with the positive spherical supports. Thus, for
		all sufficiently large $R$,
		\begin{equation}\label{eq:angular-budget-three}
			0<\alpha_i(R)<2\pi,\qquad
			\alpha_1+\alpha_2+\alpha_3\le2\pi.
		\end{equation}

		Each graph is nonconstant and has a fixed compact patch of positive
		height-gradient energy. Consequently $P_i>0$ on a tail, and on each
		compact radial interval in that tail $P_i$ has a positive lower bound.
		Thus $\log P_i$ is locally absolutely continuous there, and \eqref{eq:whole-link-flux} gives
		$P_i\le\pi^2$. 
		Applying Theorem~\ref{thm:affine-rayleigh} to each whole link and using
		\eqref{eq:radial-rayleigh}, for almost every $s$,
		\[
		\frac{d}{ds}\log P_i\ge2\bigl(\lambda(\alpha_i)-1\bigr).
		\]
		Since $\lambda$ is affine and decreasing,
		\eqref{eq:angular-budget-three} gives
		\[
		\sum_{i=1}^3\lambda(\alpha_i)
		=3\lambda\!\left(\frac{\alpha_1+\alpha_2+\alpha_3}{3}\right)
		\ge3\lambda(2\pi/3).
		\]
		Consequently, we have
		\begin{equation}
			\frac{d}{ds}\bigl(\log P_1+\log P_2+\log P_3\bigr)
			\ge6\bigl(\lambda(2\pi/3)-1\bigr)>0.       \label{eq:three-phase-growth}
		\end{equation}
		The right-hand side is a fixed positive constant, independent of $R$.
		For a fixed sufficiently large $R_1$, integration with respect to
		$s=\log R$ gives
		\[
		\sum_{i=1}^3\log P_i(R)
		\ge\sum_{i=1}^3\log P_i(R_1)
		+6\bigl(\lambda(2\pi/3)-1\bigr)\log(R/R_1).
		\]
		The right side tends to $+\infty$, contradicting
		$\sum_i\log P_i\le3\log(\pi^2)$. This proves the theorem.
	\end{proof}
	
	\section{Proof of the spherical estimates}
	\label{sec:affine-rayleigh}
	
	We prove Theorem~\ref{thm:affine-rayleigh}. Throughout this section,
	$z$ satisfies \eqref{condition of z} and
	\eqref{eq:convex-projected-profile}, and $\Gamma$, $\chi$, and $\ell$
	have the meanings fixed in Section~\ref{subsec:spherical-notation}.
	As throughout the paper, primes denote differentiation with respect to
	$\theta$.
	
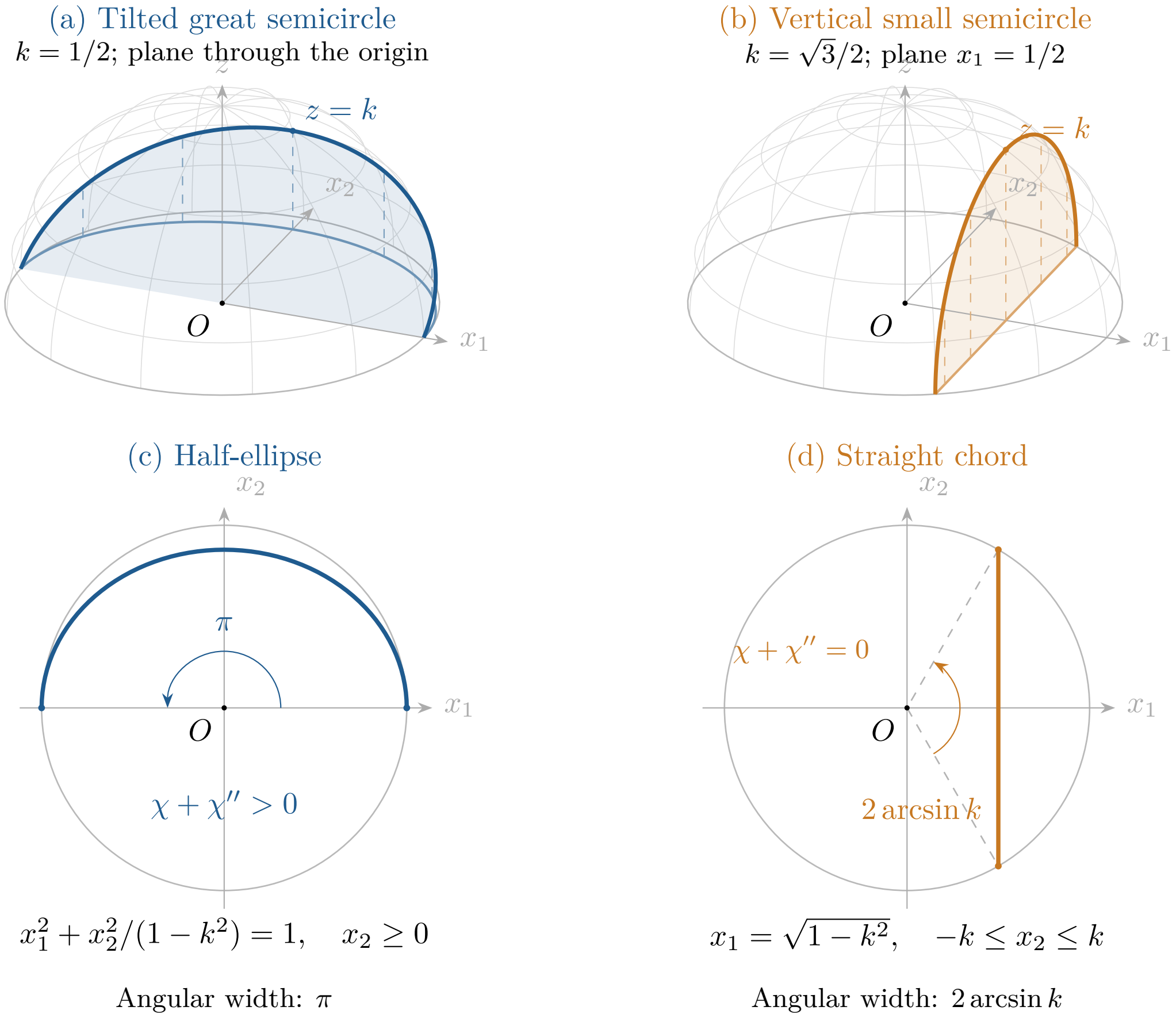
\begin{figure}[!htbp]
		\centering
		\begin{minipage}[t]{.49\textwidth}
			\centering
			\begin{tikzpicture}[font=\small,>=Stealth]
				\path[use as bounding box] (-3,-1.35) rectangle (3.15,3.55);
				\node[text=figureblue] at (0,3.25) {(a) Tilted great semicircle};
				\node[font=\footnotesize] at (0,2.87) {$k=1/2$; plane through the origin};
				\begin{scope}[x={(2.318cm,-.396cm)},y={(.937cm,.980cm)},z={(0cm,2.266cm)}]
					\foreach \a in {0,30,...,330} {
						\draw[gray!27,line width=.3pt] plot[domain=0:90,samples=35,variable=\t]
						({cos(\t)*cos(\a)},{cos(\t)*sin(\a)},{sin(\t)});
					}
					\foreach \h in {.25,.5,.75,.95} {
						\draw[gray!27,line width=.3pt] plot[domain=0:360,samples=65,variable=\t]
						({sqrt(1-\h*\h)*cos(\t)},{sqrt(1-\h*\h)*sin(\t)},\h);
					}
					\draw[gray!55,line width=.5pt] plot[domain=0:360,samples=80,variable=\t]
					({cos(\t)},{sin(\t)},0);
					\fill[figureblue,opacity=.11] plot[domain=0:180,samples=65,variable=\t] ({cos(\t)},{sqrt(3)/2*sin(\t)},{.5*sin(\t)}) -- cycle;
					\draw[->,gray!65,line width=.4pt] (0,0,0)--(1.12,0,0) node[right] {$x_1$};
					\draw[->,gray!65,line width=.4pt] (0,0,0)--(0,1.12,0) node[above right] {$x_2$};
					\draw[->,gray!65,line width=.4pt] (0,0,0)--(0,0,1.11) node[above] {$z$};
					\draw[figureblue!65,line width=.8pt] plot[domain=0:180,samples=65,variable=\t] ({cos(\t)},{sqrt(3)/2*sin(\t)},0);
					\draw[figureblue!60,dashed,line width=.4pt] (0.866025,0.433013,0)--(0.866025,0.433013,0.250000);
					\draw[figureblue!60,dashed,line width=.4pt] (0.500000,0.750000,0)--(0.500000,0.750000,0.433013);
					\draw[figureblue!60,dashed,line width=.4pt] (0.000000,0.866025,0)--(0.000000,0.866025,0.500000);
					\draw[figureblue!60,dashed,line width=.4pt] (-0.500000,0.750000,0)--(-0.500000,0.750000,0.433013);
					\draw[figureblue!60,dashed,line width=.4pt] (-0.866025,0.433013,0)--(-0.866025,0.433013,0.250000);
					\draw[figureblue,line width=1.3pt] plot[domain=0:180,samples=80,variable=\t] ({cos(\t)},{sqrt(3)/2*sin(\t)},{.5*sin(\t)});
					\fill[figureblue] (0,{sqrt(3)/2},.5) circle (1pt) node[above right] {$z=k$};
					\fill (0,0,0) circle (.85pt) node[below left] {$O$};
				\end{scope}
			\end{tikzpicture}
		\end{minipage}\hfill
		\begin{minipage}[t]{.49\textwidth}
			\centering
			\begin{tikzpicture}[font=\small,>=Stealth]
				\path[use as bounding box] (-3,-1.35) rectangle (3.15,3.55);
				\node[text=figureorange] at (0,3.25) {(b) Vertical small semicircle};
				\node[font=\footnotesize] at (0,2.87) {$k=\sqrt3/2$; plane $x_1=1/2$};
				\begin{scope}[x={(2.318cm,-.396cm)},y={(.937cm,.980cm)},z={(0cm,2.266cm)}]
					\foreach \a in {0,30,...,330} {
						\draw[gray!27,line width=.3pt] plot[domain=0:90,samples=35,variable=\t]
						({cos(\t)*cos(\a)},{cos(\t)*sin(\a)},{sin(\t)});
					}
					\foreach \h in {.25,.5,.75,.95} {
						\draw[gray!27,line width=.3pt] plot[domain=0:360,samples=65,variable=\t]
						({sqrt(1-\h*\h)*cos(\t)},{sqrt(1-\h*\h)*sin(\t)},\h);
					}
					\draw[gray!55,line width=.5pt] plot[domain=0:360,samples=80,variable=\t]
					({cos(\t)},{sin(\t)},0);
					\fill[figureorange,opacity=.11] plot[domain=0:180,samples=65,variable=\t] (.5,{-sqrt(3)/2*cos(\t)},{sqrt(3)/2*sin(\t)}) -- cycle;
					\draw[->,gray!65,line width=.4pt] (0,0,0)--(1.12,0,0) node[right] {$x_1$};
					\draw[->,gray!65,line width=.4pt] (0,0,0)--(0,1.12,0) node[above right] {$x_2$};
					\draw[->,gray!65,line width=.4pt] (0,0,0)--(0,0,1.11) node[above] {$z$};
					\draw[figureorange!65,line width=.8pt] plot[domain=0:180,samples=65,variable=\t] (.5,{-sqrt(3)/2*cos(\t)},0);
					\draw[figureorange!60,dashed,line width=.4pt] (0.500000,-0.750000,0)--(0.500000,-0.750000,0.433013);
					\draw[figureorange!60,dashed,line width=.4pt] (0.500000,-0.433013,0)--(0.500000,-0.433013,0.750000);
					\draw[figureorange!60,dashed,line width=.4pt] (0.500000,-0.000000,0)--(0.500000,-0.000000,0.866025);
					\draw[figureorange!60,dashed,line width=.4pt] (0.500000,0.433013,0)--(0.500000,0.433013,0.750000);
					\draw[figureorange!60,dashed,line width=.4pt] (0.500000,0.750000,0)--(0.500000,0.750000,0.433013);
					\draw[figureorange,line width=1.3pt] plot[domain=0:180,samples=80,variable=\t] (.5,{-sqrt(3)/2*cos(\t)},{sqrt(3)/2*sin(\t)});
					\fill[figureorange] (.5,0,{sqrt(3)/2}) circle (1pt) node[above right] {$z=k$};
					\fill (0,0,0) circle (.85pt) node[below left] {$O$};
				\end{scope}
			\end{tikzpicture}
		\end{minipage}
		\par\medskip
		\begin{minipage}[t]{.49\textwidth}
			\centering
			\begin{tikzpicture}[x=2.1cm,y=2.1cm,font=\small,>=Stealth]
				\path[use as bounding box] (-1.45,-1.72) rectangle (1.50,1.48);
				\node[text=figureblue] at (0,1.37) {(c) Half-ellipse};
				\draw[gray!55,line width=.5pt] (0,0) circle (1);
				\draw[->,gray!65,line width=.4pt] (-1.12,0)--(1.14,0) node[right] {$x_1$};
				\draw[->,gray!65,line width=.4pt] (0,-1.10)--(0,1.10) node[above right] {$x_2$};
				\draw[figureblue,line width=1.4pt] plot[domain=0:180,samples=65,variable=\t]
				({cos(\t)},{sqrt(3)/2*sin(\t)});
				\fill[figureblue] (-1,0) circle (1.1pt);
				\fill[figureblue] (1,0) circle (1.1pt);
				\draw[figureblue,->] (.31,0) arc[start angle=0,end angle=180,radius=.31];
				\node[text=figureblue] at (0,.46) {$\pi$};
				\node[text=figureblue] at (0,-.53) {$\chi+\chi^{\prime\prime}>0$};
				\node at (0,-1.24) {$x_1^2+x_2^2/(1-k^2)=1,\quad x_2\ge0$};
				\node[font=\footnotesize] at (0,-1.60) {Angular width: $\pi$};
				\fill (0,0) circle (.85pt) node[below left] {$O$};
			\end{tikzpicture}
		\end{minipage}\hfill
		\begin{minipage}[t]{.49\textwidth}
			\centering
			\begin{tikzpicture}[x=2.1cm,y=2.1cm,font=\small,>=Stealth]
				\path[use as bounding box] (-1.45,-1.72) rectangle (1.50,1.48);
				\node[text=figureorange] at (0,1.37) {(d) Straight chord};
				\draw[gray!55,line width=.5pt] (0,0) circle (1);
				\draw[->,gray!65,line width=.4pt] (-1.12,0)--(1.14,0) node[right] {$x_1$};
				\draw[->,gray!65,line width=.4pt] (0,-1.10)--(0,1.10) node[above right] {$x_2$};
				\draw[gray!60,dashed,line width=.5pt] (.5,{sqrt(3)/2})--(0,0)--(.5,{-sqrt(3)/2});
				\draw[figureorange,line width=1.4pt] (.5,{-sqrt(3)/2})--(.5,{sqrt(3)/2});
				\fill[figureorange] (.5,{-sqrt(3)/2}) circle (1.1pt);
				\fill[figureorange] (.5,{sqrt(3)/2}) circle (1.1pt);
				\draw[figureorange,->] ({.29*cos(-60)},{.29*sin(-60)})
				arc[start angle=-60,end angle=60,radius=.29];
				\node[text=figureorange,font=\footnotesize] at (-.58,.32) {$\chi+\chi^{\prime\prime}=0$};
				\node[text=figureorange] at (.08,-.55) {$2\arcsin k$};
				\node at (0,-1.24) {$x_1=\sqrt{1-k^2},\quad -k\le x_2\le k$};
				\node[font=\footnotesize] at (0,-1.60) {Angular width: $2\arcsin k$};
				\fill (0,0) circle (.85pt) node[below left] {$O$};
			\end{tikzpicture}
		\end{minipage}
		\caption{The two comparison models, with $k=1/2$ on the left and
			$k=\sqrt3/2$ on the right. The upper panels show semicircles on the
			unit sphere; the shaded regions lie in their cutting planes, and
			dashed segments indicate vertical projection. The lower panels show
			the horizontal projections. The tilted great semicircle has arclength
			and angular width $\pi$. The vertical small semicircle has arclength
			$\pi k$ and minimum angular width $2\arcsin k$. These are comparison
			curves: the original arc in both height ranges satisfies the same
			condition $\chi+\chi''\ge0$.}
		\label{fig:comparison-models}
	\end{figure}

	We first derive the length and slope bounds from projected convexity.
	The Rayleigh estimate then reduces to $\pi/2\le\alpha\le\pi$.
	Small and large maximum heights are treated separately, by comparison
	with the two semicircles in Figure~\ref{fig:comparison-models}.
	The proofs allow arbitrary critical sets and countably many monotone
	components.
	
	\begin{lemma}[Length and speed bounds]
		\label{lem:convex-arc-length}
		Let $z\in C^2((\theta_-,\theta_+))\cap C([\theta_-,\theta_+])$
		satisfy \eqref{condition of z} and
		\eqref{eq:convex-projected-profile}. Set
		$\alpha=\theta_+-\theta_->0$ and
		$k=\max_{[\theta_-,\theta_+]}z\in(0,1)$.
		Then, for every $\theta\in(\theta_-,\theta_+)$,
		\begin{equation}
			|z'|\le\frac{(1-z^2)\sqrt{k^2-z^2}}{\sqrt{1-k^2}\,z},
			\label{eq:convex-arc-speed}
		\end{equation}
		Moreover,
		\begin{equation}\label{eq:convex-arc-length}
			\alpha\ge2\arcsin k,\qquad
			\int_\Gamma d\ell\le\frac\pi2\alpha.
		\end{equation}
	\end{lemma}
	
	\begin{proof}
		We first control the angular derivative of the height, then integrate
		that bound to obtain the minimum angular width. Finally we compare
		the length of each monotone part with a small-circle branch. 
		
		\emph{Step 1: the slope bound.}
		The endpoint values and the definition of $k$ give
		\[
		\chi(\theta_-)=\chi(\theta_+)=1,\qquad
		1<\chi\le\frac1{\sqrt{1-k^2}}\quad\hbox{on }(\theta_-,\theta_+).
		\]
		We claim that \eqref{eq:convex-projected-profile} implies
		\begin{align}
			\label{consequence of convexity}
			\chi^2+(\chi')^2\le\frac1{1-k^2} \quad\hbox{on }(\theta_-,\theta_+).
		\end{align}
		At a point where $\chi'=0$, this follows from the upper bound for
		$\chi$. If $\chi'(\theta_0)>0$, let $(a,b)$ be the component of
		$\{\chi'>0\}$ containing $\theta_0$. The zero endpoint height
		implies $b<\theta_+$, and maximality gives $\chi'(b)=0$.
		On $(a,b)$,
		\[
		\bigl(\chi^2+(\chi')^2\bigr)'
		=2\chi'(\chi+\chi'')\ge0,
		\]
		which implies
		\begin{align}
			\label{explicit estimate of chiprime}
			\chi(\theta_0)^2+\chi'(\theta_0)^2
			\le\chi(b)^2+\chi'(b)^2=\chi(b)^2\le\frac1{1-k^2}.
		\end{align}
		If $\chi'(\theta_0)<0$, we apply the same identity backwards to the
		left endpoint of the decreasing component. This proves
		\eqref{consequence of convexity} throughout $(\theta_-,\theta_+)$.
		
		Using $\chi'=zz'/(1-z^2)^{3/2}$ and \eqref{consequence of convexity}, we obtain
		\[
		\frac{z^2(z')^2}{(1-z^2)^3}
		\le\frac1{1-k^2}-\frac1{1-z^2}
		=\frac{k^2-z^2}{(1-k^2)(1-z^2)},
		\]
		hence \eqref{eq:convex-arc-speed} holds. 
		
		\emph{Step 2: the minimum angular width.}
		Every intermediate height $t\in(0,k)$ is attained at least once
		before and once after a point of maximum height. By Sard's theorem,
		the critical values form a set of measure zero, so almost every
		such height has at least two regular preimages. The slope bound
		\eqref{eq:convex-arc-speed} and the one-dimensional area formula,
		applied first on compact subintervals and then followed by monotone
		convergence, yield
		\[
		\begin{aligned}
			\alpha
			&\ge\int_{\{0<z<k\}}
			\frac{\sqrt{1-k^2}\,z|z'|}{(1-z^2)\sqrt{k^2-z^2}}\,d\theta\\
			&\ge2\int_0^k
			\frac{\sqrt{1-k^2}\,t}{(1-t^2)\sqrt{k^2-t^2}}\,dt\\
			&=2\left[-\arctan
			\frac{\sqrt{k^2-t^2}}{\sqrt{1-k^2}}\right]_0^k
			=2\arcsin k.
		\end{aligned}
		\]
		This is the first inequality in \eqref{eq:convex-arc-length}.
		
		\emph{Step 3: length on one monotone component.}
		Let $(a,b)$ be a connected component of $\{z'>0\}$.
		The argument in Step~1 gives 
		$b<\theta_+$ and $z'(b)=0$. By
		\eqref{explicit estimate of chiprime}, we have
		\[
		\frac{z^2(z')^2}{(1-z^2)^3}
		\le\frac1{1-z(b)^2}-\frac1{1-z^2}
		=\frac{z(b)^2-z^2}{(1-z(b)^2)(1-z^2)}
		\quad\hbox{on }(a,b),
		\]
		hence
		\begin{align}
			\label{upper bound of z prime monotone}
			0<z'\le
			\frac{(1-z^2)\sqrt{z(b)^2-z^2}}{\sqrt{1-z(b)^2}\,z} \quad\hbox{on }(a,b). 
		\end{align}
		We claim that
		\begin{align}
			\label{estimate of arclength monotone}
			\int_a^b\left(\sqrt{1-z^2+\frac{(z')^2}{1-z^2}}
			-\frac\pi2\right)d\theta\le0.
		\end{align}
		All changes of variable below are first made on compact subintervals
		of $(a,b)$; passage to the endpoints is justified after
		\eqref{meaning of the error}. Since $z'>0$, the change of variable
		$dz=z'\,d\theta$ gives
		\begin{align*}
			\int_a^b\left(\sqrt{1-z^2+\frac{(z')^2}{1-z^2}}
			-\frac\pi2\right)d\theta=\int_{z(a)}^{z(b)}
			\frac{\sqrt{1-z^2+(z')^2/(1-z^2)}-\pi/2}{z'}\,dz.
		\end{align*}
		
		In the height integral, $z'$ is evaluated at the unique point of
		$(a,b)$ with height $z$.
		For fixed $z\in(z(a),z(b))$, differentiation with respect to
		$p>0$ yields
		\[
		\frac{d}{dp}
		\left(\frac{\sqrt{1-z^2+p^2/(1-z^2)}-\pi/2}{p}\right)
		=\frac{\displaystyle\frac\pi2-
			\frac{1-z^2}{\sqrt{1-z^2+p^2/(1-z^2)}}}{p^2}
		\ge0,
		\]
		where we use
		\[
		\frac{1-z^2}{\sqrt{1-z^2+p^2/(1-z^2)}}
		\le\sqrt{1-z^2}\le1<\frac\pi2.
		\]
		Combining this monotonicity with
		\eqref{upper bound of z prime monotone}, we obtain
		\begin{align*}
			\frac{\sqrt{1-z^2+(z')^2/(1-z^2)}-\pi/2}{z'}
			&\le
			\frac{\displaystyle\sqrt{1-z^2+
					\frac{(1-z^2)(z(b)^2-z^2)}{(1-z(b)^2)z^2}}-\pi/2}
			{\displaystyle\frac{(1-z^2)\sqrt{z(b)^2-z^2}}{\sqrt{1-z(b)^2}\,z}}\\
			&=\frac{z(b)}{\sqrt{z(b)^2-z^2}}
			-\frac\pi2\,
			\frac{\sqrt{1-z(b)^2}\,z}{(1-z^2)\sqrt{z(b)^2-z^2}}.
		\end{align*}
		Consequently, we have
		\begin{align}
			\int_a^b\left(\sqrt{1-z^2+\frac{(z')^2}{1-z^2}}
			-\frac\pi2\right)d\theta
			& \le
			\int_{z(a)}^{z(b)}\frac{z(b)}{\sqrt{z(b)^2-z^2}}\,dz
			-\frac\pi2\int_{z(a)}^{z(b)}
			\frac{\sqrt{1-z(b)^2}\,z}
			{(1-z^2)\sqrt{z(b)^2-z^2}}\,dz \nonumber \\
			&=z(b)\left[\arcsin\frac{z}{z(b)}\right]_{z(a)}^{z(b)}-\frac{\pi}{2} \left[-\arctan
			\frac{\sqrt{z(b)^2-z^2}}{\sqrt{1-z(b)^2}}
			\right]_{z(a)}^{z(b)}\nonumber \\
			&=z(b)\arccos\frac{z(a)}{z(b)}-\frac{\pi}{2}\arctan\sqrt{\frac{z(b)^2-z(a)^2}{1-z(b)^2}},\label{meaning of the error}
		\end{align}
		where we pass to $(a,b)$ by monotone convergence in the nonnegative
		arclength integrals, using the finiteness of the two comparison
		integrals and convergence of the angular term to $\pi(b-a)/2$.
		This also proves finite length on this component without any
		endpoint bound on $z'$.
		
		Set $\phi=\arccos(z(a)/z(b))\in(0,\pi/2]$. Using
		$\arctan t\ge t/\sqrt{1+t^2}$ for $t\ge0$ and
		$\sin\phi\ge2\phi/\pi$, we obtain
		\begin{align*}
			\arctan\sqrt{\frac{z(b)^2-z(a)^2}{1-z(b)^2}}
			=\arctan\frac{z(b)\sin\phi}{\sqrt{1-z(b)^2}}
			\ge\frac{z(b)\sin\phi}
			{\sqrt{1-z(b)^2\cos^2\phi}}\ge z(b)\sin\phi\ge\frac2\pi z(b)\phi.
		\end{align*}
		Substituting this estimate into \eqref{meaning of the error}, we obtain 
		\begin{align*}
			\int_a^b\left(\sqrt{1-z^2+\frac{(z')^2}{1-z^2}}
			-\frac\pi2\right)d\theta \leq 0, 
		\end{align*}
		hence \eqref{estimate of arclength monotone} holds. 
		
		On a component of
		$\{z'<0\}$, the same argument applies with $-z'$ in place of
		$z'$ and with $z(a)$ as the larger endpoint height.
		Since $z'$ is continuous, $\{z'\ne0\}$ is open. Its components
		are pairwise disjoint open intervals, each containing a rational
		number, so there are at most countably many. On each component,
		the preceding estimate bounds its arclength by $\pi/2$ times its
		angular width. On the complementary set $\{z'=0\}$, the
		arclength factor is $\sqrt{1-z^2}\le1$. Summing the nonnegative
		arclength integrals over the components and adding the contribution
		of this complementary set proves the second inequality in
		\eqref{eq:convex-arc-length}, including finiteness of the total
		length.
	\end{proof}
	
	\begin{remark}[The comparison arc in \eqref{meaning of the error}]
		For an increasing component $(a,b)$, the right-hand side of
		\eqref{meaning of the error} is the spherical length of a comparison
		arc minus $\pi/2$ times its planar angular width. This arc lies in the
		vertical plane $x_1=\sqrt{1-z(b)^2}$ and has parametrization
		\[
		\bigl(\sqrt{1-z(b)^2},-z(b)\sin\phi,z(b)\cos\phi\bigr),
		\qquad 0\le\phi\le\arccos\frac{z(a)}{z(b)}.
		\]
		The endpoint at height $z(b)$ is the highest point of the small
		circle; the other endpoint has height $z(a)$. This arc belongs to
		the vertical small-semicircle model illustrated in
		Figure~\ref{fig:comparison-models}(b).
		Its speed with respect to $\phi$ is $z(b)$, and the polar angle
		of its horizontal projection is
		\[
		\theta=-\arctan\frac{z(b)\sin\phi}{\sqrt{1-z(b)^2}}.
		\]
		As $\phi$ decreases from $\arccos(z(a)/z(b))$ to $0$, both
		$\theta$ and the height increase. This gives the same orientation
		as the original increasing branch. Consequently, the expression
		on the right of
		\eqref{meaning of the error} is precisely
		\[
		\underbrace{z(b)\arccos\frac{z(a)}{z(b)}}_{\text{spherical length}}
		-\frac\pi2\,
		\underbrace{\arctan\sqrt{\frac{z(b)^2-z(a)^2}{1-z(b)^2}}}
		_{\text{planar angular width}}.
		\]
		The horizontal projection is the straight segment
		\[
		x_1=\sqrt{1-z(b)^2},\qquad
		-\sqrt{z(b)^2-z(a)^2}\le x_2\le0.
		\]
		On this comparison arc,
		$\chi=\cos\theta/\sqrt{1-z(b)^2}$, so
		$\chi+\chi''=0$ and
		$\chi^2+(\chi')^2=1/(1-z(b)^2)$.
		Thus its increasing height profile attains equality in
		\eqref{upper bound of z prime monotone}. The substitution in Step~3
		therefore compares the original branch with this explicit circular
		arc at each height. The two branches have the same endpoint heights;
		the comparison concerns length minus $\pi/2$ times angular width.
		The original branch need not have a straight horizontal projection.

	\end{remark}

	\emph{Reduction of Theorem~\ref{thm:affine-rayleigh}.}
	
	For a single arc, write $k=\max z$.
	By Lemma~\ref{lem:convex-arc-length}, $\Gamma$ has finite length.
	Since $|z_\ell|\le1$ and the endpoint heights vanish, the height
	function is Lipschitz in arclength and has zero boundary values.
	The one-dimensional Dirichlet Poincar\'e inequality therefore applies
	and, together with Lemma~\ref{lem:convex-arc-length}, gives
	\[
	\left(\frac{\displaystyle\int_\Gamma z_\ell^2\,d\ell}
	{\displaystyle\int_\Gamma z^2\,d\ell}\right)^{1/2}
	\ge\frac{\pi}{\displaystyle\int_\Gamma d\ell}
	\ge\frac2\alpha.
	\]
	
	The secant of $2/\alpha$ through the angles $\pi/2$ and $\pi$ is
	$(2/\pi)(3-2\alpha/\pi)$. The function in
	\eqref{eq:affine-choice} has this affine form with a slightly
	smaller coefficient. Its normalization has two useful properties:
	\begin{equation}\label{eq:affine-normalization}
		\lambda(2\pi/3)^2=\frac{25}{24}>1,
		\qquad
		\alpha\lambda(\alpha)^2\le\frac{3\pi}{4}
		\quad\hbox{for }\frac\pi2\le\alpha\le\pi,
	\end{equation}
	where, for the second inequality, we use the value $3\pi/4$
	at $\alpha=\pi/2$ and the derivative identity
	\[
	\frac{d}{d\alpha}\bigl(\alpha\lambda(\alpha)^2\bigr)
	=\frac38\left(3-\frac{2\alpha}{\pi}\right)
	\left(3-\frac{6\alpha}{\pi}\right)\le0.
	\]
	The two comparisons below will use this single bound on
	$\alpha\lambda(\alpha)^2$.
	
	Since $\sqrt6/4<2/\pi$, the identity
	\begin{equation}\label{eq:poincare-affine}
		\frac2\alpha-\frac2\pi\left(3-\frac{2\alpha}{\pi}\right)
		=\frac{4(\alpha-\pi/2)(\alpha-\pi)}{\pi^2\alpha}
	\end{equation}
	shows that Poincar\'e already proves the assertion for
	$0<\alpha\le\pi/2$ and $\pi\le\alpha\le3\pi/2$.
	For $\alpha\ge3\pi/2$, one has $\lambda(\alpha)\le0$.
	It therefore remains to prove the estimate on $[\pi/2,\pi]$.
	We divide the remaining proof according to the maximum height.
	Section~\ref{subsec:rayleigh-small-height} treats $k\le1/\sqrt3$
	by comparison with a tilted great semicircle.
	Section~\ref{subsec:rayleigh-large-height} treats $k\ge1/\sqrt3$
	by comparison with a vertical small semicircle; the comparison and its
	nonnegativity are proved together there. The estimates are summarized below.
	\begin{center}
		\renewcommand{\arraystretch}{1.25}
		\begin{tabular}{@{}lll@{}}
			\hline
			Angular width & Maximum height & Estimate \\
			\hline
			$0<\alpha\le\pi/2$ or $\pi\le\alpha\le3\pi/2$
			& any & Poincar\'e inequality \\
			$\pi/2\le\alpha\le\pi$ & $k\le1/\sqrt3$
			& tilted great semicircle \\
			$\pi/2\le\alpha\le\pi$ & $k\ge1/\sqrt3$
			& vertical small semicircle \\
			$\alpha\ge3\pi/2$ & any & nonnegativity \\
			\hline
		\end{tabular}
	\end{center}
	
	The two models are displayed in Figure~\ref{fig:comparison-models}.
	Both height ranges use the same projected-convexity condition
	$\chi+\chi''\ge0$. For small height, the tilted great semicircle
	gives a support inequality whose integral contains the nonnegative
	angular difference $\pi-\alpha$. For large height, the vertical
	small semicircle attains the slope bound and has the least possible angular
	width; the additional width $\alpha-2\arcsin k$ produces a loss
	that must be estimated. The height cutoff comes from the support
	inequality, rather than a change in the convexity assumption.
	
	\subsection{Small maximum height}
	\label{subsec:rayleigh-small-height}
	
	\begin{proposition}[Small-height energy estimate]
		\label{prop:small-height-action}
		Let $z\in C^2((\theta_-,\theta_+))\cap C([\theta_-,\theta_+])$
		satisfy \eqref{condition of z} and
		\eqref{eq:convex-projected-profile}, and let $\Gamma$ be the
		spherical arc defined by \eqref{eq:spherical-parametrization}.
		Set $\alpha=\theta_+-\theta_-$ and
		$k=\max_{[\theta_-,\theta_+]}z$. If
		$\pi/2\le\alpha\le\pi$ and $0<k\le1/\sqrt3$, then
		\begin{equation}\label{eq:small-height-action}
			\int_\Gamma(z_\ell^2-z^2)\,d\ell
			\ge(\pi-\alpha)k^2\sqrt{1-k^2}.
		\end{equation}
	\end{proposition}
	
	\begin{proof}
		\emph{Step 1: the pointwise lower bound.}
		For any spherical height graph, \eqref{eq:spherical-arclength} gives
		\begin{align}
			\label{angular integrand}
			(z_\ell^2-z^2)\frac{d\ell}{d\theta}
			=\frac{(z')^2}{\sqrt{1-z^2+(z')^2/(1-z^2)}}
			-z^2\sqrt{1-z^2+\frac{(z')^2}{1-z^2}}.
		\end{align}
		A term proportional to $|z'|$ can be integrated using
		$|z'|\,d\theta=|dz|$, while a constant term records the angular
		width. We therefore seek a tangent lower bound whose intercept
		is independent of the height.
		
		Fix a height $z\in[0,k]$. With $z$ and $k$ held constant, we write
		the angular integrand as a function of the nonnegative slope:
		\[
		F(p)=\frac{p^2}{\sqrt{1-z^2+p^2/(1-z^2)}}
		-z^2\sqrt{1-z^2+\frac{p^2}{1-z^2}},\qquad p\ge0.
		\]
		At a point of maximum height, $z=k$ and $z'=0$, so the
		angular integrand is $-k^2\sqrt{1-k^2}$. To obtain a tangent
		with this same intercept at every height, set
		\[
		p_0=\frac{(1-z^2)\sqrt{k^2-z^2}}{\sqrt{1-k^2}}.
		\]
		We compute the tangent line to $F$ at $p_0$. Differentiation with
		respect to $p$ gives
		\[
		\frac{dF}{dp}(p)=\frac{(2-3z^2)p}
		{(1-z^2)\sqrt{1-z^2+p^2/(1-z^2)}}
		-\frac{p^3}
		{(1-z^2)\bigl(1-z^2+p^2/(1-z^2)\bigr)^{3/2}}.
		\]
		Since $1-z^2+p_0^2/(1-z^2)=(1-z^2)^2/(1-k^2)$, substitution yields
		\[
		F(p_0)=\frac{(1-z^2)(k^2-2z^2)}{\sqrt{1-k^2}},
		\qquad
		\frac{dF}{dp}(p_0)=\frac{\sqrt{k^2-z^2}(2-k^2-2z^2)}{1-z^2}.
		\]
		The intercept of this tangent is
		\[
		\begin{aligned}
			F(p_0)-p_0\frac{dF}{dp}(p_0)
			&=\frac{(1-z^2)(k^2-2z^2)
				-(k^2-z^2)(2-k^2-2z^2)}{\sqrt{1-k^2}}\\
			&=-k^2\sqrt{1-k^2}.
		\end{aligned}
		\]
		In particular, the intercept is independent of the height $z$.
		Thus the tangent has precisely the form needed for integration:
		\[
		F(p_0)+\frac{dF}{dp}(p_0)(p-p_0)
		=-k^2\sqrt{1-k^2}
		+\frac{\sqrt{k^2-z^2}(2-k^2-2z^2)}{1-z^2}\,p.
		\]
		
		We now prove that $F(p)\ge F(p_0)+(dF/dp)(p_0)(p-p_0)$ for
		every $p\ge0$. Differentiating the expression for $(dF/dp)(p)$ gives
		\[
		\frac{d^2F}{dp^2}(p)=\frac{(2-3z^2)(1-z^2)^2-p^2}
		{(1-z^2)\bigl(1-z^2+p^2/(1-z^2)\bigr)^{5/2}}.
		\]
		Hence $dF/dp$ increases up to $(1-z^2)\sqrt{2-3z^2}$ and decreases
		thereafter. This turning point is larger than $p_0$, since
		\[
		(1-z^2)^2(2-3z^2)-p_0^2=(1-z^{2})^{2} \big( 	(2-3z^2)-\frac{k^2-z^2}{1-k^2} \big)
		=\frac{(1-z^2)^{3}(2-3k^2)}{1-k^2}>0.
		\]
		Moreover, using
		\begin{align*}
			\lim_{p \rightarrow \infty} \frac{dF}{dp}(p)=\frac{ 2-3z^{2}}{ \sqrt{1-z^{2}}  }-\sqrt{1-z^{2}}=\frac{ 1-2z^{2}}{ \sqrt{1-z^{2}}  },
		\end{align*}
		we have
		\begin{align*}
			\big( \lim_{p\to\infty}\frac{dF}{dp}(p) \big)^{2}-\big( \frac{dF}{dp}(p_0) \big)^{2}&=\frac{(1-2z^2)^2}{1-z^2}-\left(\frac{dF}{dp}(p_0)\right)^2\\
			&\quad=\frac{(1-k^2)
				\bigl[k^4-3k^2+1-(1-3k^2)z^2\bigr]}{(1-z^2)^2}\\
			&\quad\ge\frac{(1-k^2)(1-2k^2)^2}{(1-z^2)^2}>0,
		\end{align*}
		where we use $1-3k^2\ge0$ and $z^2\le k^2$.
		Both $(dF/dp)(p_0)$ and the limiting derivative are nonnegative,
		so $\lim_{p\to\infty}(dF/dp)(p)\ge(dF/dp)(p_0)$.
		It follows that
		\[
		\frac{dF}{dp}(p)\le \frac{dF}{dp}(p_0)\quad \text{for } 0\le p\le p_0,\qquad
		\frac{dF}{dp}(p)\ge \frac{dF}{dp}(p_0)\quad \text{for } p\ge p_0.
		\]
		Therefore, for every $p\ge0$,
		\begin{align}
			\label{affine lower bound}
			F(p)-F(p_0)-\frac{dF}{dp}(p_0)(p-p_0)
			=\int_{p_0}^p\bigl(\frac{dF}{dp}(s)-\frac{dF}{dp}(p_0)\bigr)\,ds\ge0.
		\end{align}
		Taking $p=|z'|$ in \eqref{affine lower bound} and using
		\eqref{angular integrand} and the tangent formula above, we obtain
		\begin{equation}\label{eq:small-height-support}
			(z_\ell^2-z^2)\frac{d\ell}{d\theta}
			\ge-k^2\sqrt{1-k^2}
			+\frac{\sqrt{k^2-z^2}(2-k^2-2z^2)}{1-z^2}\,|z'|,
		\end{equation}
		with equality when $|z'|=p_0$.
		
		\emph{Step 2: integrate the pointwise inequality.}
		Almost every height in $(0,k)$ has at least two regular preimages,
		and the coefficient of $|z'|$ in \eqref{eq:small-height-support}
		is nonnegative.
		The height integral is evaluated directly as follows:
		\[
		\begin{aligned}
			&2\int_0^k
			\frac{\sqrt{k^2-t^2}(2-k^2-2t^2)}{1-t^2}\,dt\\
			&\quad=2\left[
			t\sqrt{k^2-t^2}
			+k^2\sqrt{1-k^2}\,
			\arctan\frac{\sqrt{1-k^2}\,t}{\sqrt{k^2-t^2}}
			\right]_0^k\\
			&\quad=\pi k^2\sqrt{1-k^2}.
		\end{aligned}
		\]
		The value at the upper endpoint is the limit as $t\uparrow k$.
		By the one-dimensional area formula, applied first on compact
		subintervals and then followed by monotone convergence as in
		Lemma~\ref{lem:convex-arc-length}, we obtain
		\[
		\begin{aligned}
			\int_\Gamma(z_\ell^2-z^2)\,d\ell
			&\ge-\alpha k^2\sqrt{1-k^2}
			+\int_{\theta_-}^{\theta_+}
			\frac{\sqrt{k^2-z^2}(2-k^2-2z^2)}{1-z^2}\,|z'|\,d\theta\\
			&\ge-\alpha k^2\sqrt{1-k^2}
			+2\int_0^k
			\frac{\sqrt{k^2-t^2}(2-k^2-2t^2)}{1-t^2}\,dt\\
			&=-\alpha k^2\sqrt{1-k^2}+\pi k^2\sqrt{1-k^2}\\
			&=(\pi-\alpha)k^2\sqrt{1-k^2}.
		\end{aligned}
		\]
		This proves \eqref{eq:small-height-action}.
	\end{proof}
	
	\begin{remark}[The comparison great semicircle]
		\label{rem:small-height-model}
		For $0<k<1$, consider the curve in
		Figure~\ref{fig:comparison-models}(a):
		\[
		\bigl(\cos\ell,\sqrt{1-k^2}\sin\ell,k\sin\ell\bigr),
		\qquad0\le\ell\le\pi.
		\]
		Its coordinates satisfy
		\[
		x_1^2+x_2^2+z^2=1,\qquad
		kx_2-\sqrt{1-k^2}\,z=0.
		\]
		The second equation defines a plane through the origin, so the
		curve is an upper great semicircle. Its squared speed is
		\[
		\sin^2\ell+(1-k^2)\cos^2\ell+k^2\cos^2\ell=1;
		\]
		thus $\ell$ is arclength. Its height and projected polar angle satisfy
		\[
		z=k\sin\ell,\qquad z_\ell=k\cos\ell,\qquad
		\theta_\ell=\frac{\sqrt{1-k^2}}{1-z^2},\qquad
		\theta(0)=0,\quad\theta(\pi)=\pi.
		\]
		Consequently, we have
		\[
		|z'|=\frac{|z_\ell|}{\theta_\ell}
		=\frac{(1-z^2)\sqrt{k^2-z^2}}{\sqrt{1-k^2}},
		\qquad
		\int_0^\pi(z_\ell^2-z^2)\,d\ell
		=k^2\int_0^\pi\cos(2\ell)\,d\ell=0.
		\]
		For $k\le1/\sqrt3$, this is an equality case of
		Proposition~\ref{prop:small-height-action}: both sides of
		\eqref{eq:small-height-action} vanish when $\alpha=\pi$.
		Moreover, at each height, $|z'|$ equals the value $p_0$
		used in the proof. Thus the affine lower bound
		\eqref{affine lower bound} is obtained by taking the tangent to
		the angular integrand at the slope of this great semicircle.
		This explains the choice of $p_0$.
		
		The tangent has the same intercept $-k^2\sqrt{1-k^2}$ at every
		height. On the semicircle, equality in
		\eqref{eq:small-height-support}, zero energy difference, and
		angular width $\pi$ give
		\[
		0=-\pi k^2\sqrt{1-k^2}
		+2\int_0^k
		\frac{\sqrt{k^2-t^2}(2-k^2-2t^2)}{1-t^2}\,dt.
		\]
		This gives a geometric interpretation of the integral evaluated
		in the proof. For a curve with the same maximum height
		$k\le1/\sqrt3$ and angular width $\alpha$, the constant term contributes
		$-\alpha k^2\sqrt{1-k^2}$, while the height term is no smaller
		than for the semicircle: its coefficient is nonnegative and each
		intermediate height is attained at least twice. The resulting lower
		bound is $(\pi-\alpha)k^2\sqrt{1-k^2}$. These properties of the great
		semicircle motivate the comparison in
		Proposition~\ref{prop:small-height-action}.
	\end{remark}
	
	\emph{Application to Theorem~\ref{thm:affine-rayleigh}.}
	Under the hypotheses of Proposition~\ref{prop:small-height-action},
	the slope bound \eqref{eq:convex-arc-speed} gives
	\[
	\begin{aligned}
		\frac{d\ell}{d\theta}
		=\sqrt{1-z^2+\frac{(z')^2}{1-z^2}}\le\sqrt{1-z^2+
			\frac{(1-z^2)(k^2-z^2)}{(1-k^2)z^2}}
		=\frac{k(1-z^2)}{\sqrt{1-k^2}\,z}.
	\end{aligned}
	\]
	Since $z(1-z^2)\le z\le k$, we obtain
	\[
	0<\int_\Gamma z^2\,d\ell
	\le\frac{k}{\sqrt{1-k^2}}
	\int_{\theta_-}^{\theta_+}z(1-z^2)\,d\theta
	\le\frac{\alpha k^2}{\sqrt{1-k^2}}.
	\]
	Together with \eqref{eq:small-height-action},
	$\pi-\alpha\ge0$, and $1-k^2\ge2/3$, this gives
	\[
	\begin{aligned}
		\frac{\displaystyle\int_\Gamma z_\ell^2\,d\ell}
		{\displaystyle\int_\Gamma z^2\,d\ell}
		&=1+\frac{\displaystyle\int_\Gamma(z_\ell^2-z^2)\,d\ell}
		{\displaystyle\int_\Gamma z^2\,d\ell}\\
		&\ge1+\frac{(\pi-\alpha)k^2\sqrt{1-k^2}}
		{\alpha k^2/\sqrt{1-k^2}}\\
		&=1+\frac{(\pi-\alpha)(1-k^2)}{\alpha}
		\ge\frac{2\pi+\alpha}{3\alpha}.
	\end{aligned}
	\]
	Finally, $\alpha\ge\pi/2$ and \eqref{eq:affine-normalization} imply
	\[
	\begin{aligned}
		\frac{2\pi+\alpha}{3\alpha}-\lambda(\alpha)^2
		=\frac1\alpha\left(\frac{2\pi+\alpha}{3}
		-\alpha\lambda(\alpha)^2\right)\ge\frac1\alpha\left(\frac{5\pi}{6}-\frac{3\pi}{4}\right)
		=\frac{\pi}{12\alpha}>0.
	\end{aligned}
	\]
	Taking square roots proves \eqref{eq:affine-rayleigh} for
	$k\le1/\sqrt3$.
	
	\subsection{Large maximum height}
	\label{subsec:rayleigh-large-height}
	
	\begin{proposition}[Rayleigh estimate at large height]
		\label{prop:large-height-action}
		Let $z\in C^2((\theta_-,\theta_+))\cap C([\theta_-,\theta_+])$
		satisfy \eqref{condition of z} and
		\eqref{eq:convex-projected-profile}, and let $\Gamma$ be the
		spherical arc defined by \eqref{eq:spherical-parametrization}.
		Set $\alpha=\theta_+-\theta_-$ and
		$k=\max_{[\theta_-,\theta_+]}z$. If
		$\pi/2\le\alpha\le\pi$ and $1/\sqrt3\le k<1$, then
		\[
		\left(
		\frac{\displaystyle\int_\Gamma z_\ell^2\,d\ell}
		{\displaystyle\int_\Gamma z^2\,d\ell}
		\right)^{1/2}\ge\lambda(\alpha),
		\]
		where $\lambda$ is defined by \eqref{eq:affine-choice}.
	\end{proposition}
	
	\begin{proof}
		Since $\lambda(\alpha)>0$, it suffices to prove
		\[
		\int_\Gamma\bigl(z_\ell^2-\lambda(\alpha)^2z^2\bigr)\,d\ell\ge0.
		\]
		Lemma~\ref{lem:convex-arc-length} gives
		\[
		2\arcsin k\le\alpha,\qquad
		|z'|\le\frac{(1-z^2)\sqrt{k^2-z^2}}
		{\sqrt{1-k^2}\,z}.
		\]
		
		In angular coordinates, we have
		\begin{equation}\label{eq:angular-height-energy}
			\begin{aligned}
				&\int_\Gamma\bigl(z_\ell^2-\lambda(\alpha)^2z^2\bigr)\,d\ell\\
				&\quad=\int_{\theta_-}^{\theta_+}
				\left[
				\frac{(z')^2}{\sqrt{1-z^2+(z')^2/(1-z^2)}}
				-\lambda(\alpha)^2z^2
				\sqrt{1-z^2+\frac{(z')^2}{1-z^2}}
				\right]d\theta.
			\end{aligned}
		\end{equation}
		On a monotone branch, $|z'|\,d\theta=|dz|$.
		We seek a constant adjustment for which the angular integrand
		divided by the slope is decreasing.
		For each fixed height $0<z\le k$, define
		\begin{align*}
			F(p)=\frac{p^{2}}{\sqrt{1-z^2+p^2/(1-z^2)}}
			-\lambda(\alpha)^2z^2
			\sqrt{1-z^2+\frac{p^2}{1-z^2}}, \quad 0\le p \leq  \frac{(1-z^2)\sqrt{k^2-z^2}}
			{\sqrt{1-k^2}\,z}. 
		\end{align*}
		The admissible range of $p$ gives
		\[
		\sqrt{1-z^2+\frac{p^2}{1-z^2}}
		\leq \sqrt{1-z^{2}+\frac{ (1-z^{2})^{2}(k^{2}-z^{2})}{ (1-z^{2})(1-k^{2})z^{2} }}
		=\frac{k(1-z^2)}{\sqrt{1-k^2}\,z},
		\]
		which implies
		\begin{align}
			\label{eq:circle-comparison-constant}
			F(p) \geq 
			-\lambda(\alpha)^2\frac{k(1-z^2)z}{\sqrt{1-k^2}}  \ge-\frac{2\lambda(\alpha)^2k}{3\sqrt3\sqrt{1-k^2}},
		\end{align}
		where we use $t(1-t^2)\le2/(3\sqrt3)$ for $0\le t\le1$.
		For $p>0$, direct differentiation gives
		\begin{align}
			p^2\frac{d}{dp}\big( \frac{F(p)}{p}\big)&=
			\frac{1-z^2}{\sqrt{1-z^2+p^2/(1-z^2)}}
			\left[
			\frac{p^2}{1-z^2+p^2/(1-z^2)}+\lambda(\alpha)^2z^2
			\right] \nonumber \\
			&\le\frac{1-z^2}{\sqrt{1-z^2+p^2/(1-z^2)}}
			\left[
			\frac{p^2}{1-z^2+p^2/(1-z^2)}+z^2
			\right]\max\{1,\lambda(\alpha)^2\} \nonumber \\
			&=\frac{1-z^2}{\sqrt{1-z^2+p^2/(1-z^2)}}
			\left[
			1-\frac{(1-z^2)^2}{1-z^2+p^2/(1-z^2)}
			\right]\max\{1,\lambda(\alpha)^2\} \nonumber \\
			&\le\frac2{3\sqrt3}\max\{1,\lambda(\alpha)^2\}. \label{eq:crossing-derivative}
		\end{align}
		The numerator in the following quotient is nonnegative by
		\eqref{eq:circle-comparison-constant}, while
		\eqref{eq:crossing-derivative} gives
		\[
		\frac{d}{dp}\left[
		\frac{F(p)+\frac2{3\sqrt3}\max\{1,\lambda(\alpha)^2\}
			\max\{1,k/\sqrt{1-k^2}\}}{p}\right]\le0
		\qquad(p>0).
		\]
		Hence, wherever $z'\ne0$, comparison with the maximal
		admissible slope gives
		\begin{align}
			&\frac1{|z'|}\left[F(|z'|)
			+\frac2{3\sqrt3}\max\{1,\lambda(\alpha)^2\}
			\max\left\{1,\frac{k}{\sqrt{1-k^2}}\right\}\right] \nonumber \\
			&\ge
			\frac{k^2-(1+\lambda(\alpha)^2k^2)z^2}
			{k\sqrt{k^2-z^2}}+
			\frac2{3\sqrt3}\max\{1,\lambda(\alpha)^2\}
			\max\{\sqrt{1-k^2},k\}
			\frac{z}{(1-z^2)\sqrt{k^2-z^2}}
			\ge0. 	\label{eq:heightwise-circle-comparison}
		\end{align}
		
		Almost every height in $(0,k)$ has at least two regular preimages.
		Integrate \eqref{eq:heightwise-circle-comparison} over the
		monotone branches using $|z'|\,d\theta=|dz|$.
		On the critical set, the adjusted integrand is nonnegative by
		\eqref{eq:circle-comparison-constant}, including at height $z=k$.
		By applying the area formula on compact subintervals and using
		the nonnegativity of the adjusted integrands to pass to the endpoints
		and sum over the countably many components of $\{z'\ne0\}$, we obtain
		\begin{align}
			&\int_\Gamma\bigl(z_\ell^2-\lambda(\alpha)^2z^2\bigr)\,d\ell \nonumber\\
			&\quad\ge 2\int_0^k
			\frac{k^2-(1+\lambda(\alpha)^2k^2)t^2}
			{k\sqrt{k^2-t^2}}\,dt \nonumber\\
			&\qquad+
			\frac2{3\sqrt3}\max\{1,\lambda(\alpha)^2\}
			\max\left\{1,\frac{k}{\sqrt{1-k^2}}\right\}
			\cdot 2\int_0^k
			\frac{\sqrt{1-k^2}\,t}
			{(1-t^2)\sqrt{k^2-t^2}}\,dt\nonumber \\
			&\qquad-\frac2{3\sqrt3}\max\{1,\lambda(\alpha)^2\}
			\max\left\{1,\frac{k}{\sqrt{1-k^2}}\right\} \alpha\nonumber \\
			&\quad=
			\frac{\pi k}{2}\bigl(1-\lambda(\alpha)^2k^2\bigr)
			-\frac2{3\sqrt3}\max\{1,\lambda(\alpha)^2\}
			\max\left\{1,\frac{k}{\sqrt{1-k^2}}\right\}
			(\alpha-2\arcsin k),\label{eq:circle-comparison}
		\end{align}
		where we use
		\[
		\begin{aligned}
			2\int_0^k
			\frac{k^2-(1+\lambda(\alpha)^2k^2)t^2}
			{k\sqrt{k^2-t^2}}\,dt
			&=\frac{\pi k}{2}\bigl(1-\lambda(\alpha)^2k^2\bigr),\\
			2\int_0^k
			\frac{\sqrt{1-k^2}\,t}
			{(1-t^2)\sqrt{k^2-t^2}}\,dt
			&=2\arcsin k.
		\end{aligned}
		\]
		We next show that the final expression in
		\eqref{eq:circle-comparison} is nonnegative by
		dividing into two cases.
		
		\emph{Case 1: the range $\pi/2\le\alpha\le3\pi/4$.}
		By \eqref{eq:affine-normalization}, we have
		\[
		\lambda(\alpha)^2\le\frac{3\pi}{4\alpha},
		\qquad 1\le\frac{3\pi}{4\alpha}.
		\]
		Consequently, the final expression in
		\eqref{eq:circle-comparison} is bounded below by
		\[
		\begin{aligned}
			k\left\{\frac\pi2-\frac{3\pi}{4\alpha}
			\left[\frac{\pi k^2}{2}
			+\frac2{3\sqrt3}\max\left\{\frac1k,\frac1{\sqrt{1-k^2}}\right\}
			(\alpha-2\arcsin k)\right]\right\}.
		\end{aligned}
		\]
		It is therefore enough to prove
		\begin{equation}\label{eq:circle-angle-control}
			G(k):=	\frac{\pi k^2}{2}
			+\frac2{3\sqrt3}
			\max\left\{\frac1k,\frac1{\sqrt{1-k^2}}\right\}
			(\alpha-2\arcsin k)\le\frac{2\alpha}{3}. 
		\end{equation}
		
		If $1/\sqrt3\le k\le1/\sqrt2$, we compute
		\[
		\begin{aligned}
			\frac{d^2}{dk^2}\left[
			\frac{\pi k^2}{2}
			+\frac{2(\alpha-2\arcsin k)}{3\sqrt3\,k}\right]=\pi+\frac2{3\sqrt3}
			\left[\frac{4-6k^2}{k^2(1-k^2)^{3/2}}
			+\frac{2(\alpha-2\arcsin k)}{k^3}\right]>0,
		\end{aligned}
		\]
		so $G$ is convex on $[1/\sqrt3,1/\sqrt2]$.
		Thus \eqref{eq:circle-angle-control} follows from the endpoint estimates
		\[
		\begin{aligned}
			G(1/\sqrt3)&=	\frac\pi6+\frac23\left(\alpha-2\arcsin\frac1{\sqrt3}\right)
			\le
			\frac{2\alpha}{3},\\
			G(1/\sqrt2)&=	\frac\pi4+\frac{2\sqrt2}{3\sqrt3}
			\left(\alpha-\frac\pi2\right)
			\le\frac{2\alpha}{3}.
		\end{aligned}
		\]
		
		If $k\ge1/\sqrt2$, we fix $k$ and regard
		\eqref{eq:circle-angle-control} as an inequality in $\alpha$.
		Since both sides are affine in $\alpha$ and $2\arcsin k\le\alpha\le3\pi/4$, it suffices to check
		$\alpha=2\arcsin k$ and $\alpha=3\pi/4$.
		Set $\phi=\arccos k\in[\pi/8,\pi/4]$.
		At $\alpha=2\arcsin k$, the required inequality is
		\[
		\cos^2\phi\le\frac8{3\pi}\left(\frac\pi2-\phi\right).
		\]
		The function $\cos^2\phi$ is concave on this interval, and its
		tangent at $\pi/4$ gives
		\[
		\cos^2\phi\le\frac12+\frac\pi4-\phi
		\le\frac8{3\pi}\left(\frac\pi2-\phi\right).
		\]	
		At $\alpha=3\pi/4$, the required inequality is
		\[
		\sin^3\phi\ge\frac8{3\sqrt3\,\pi}
		\left(\phi-\frac\pi8\right).
		\]
		Since $(d^2/d\phi^2)(\sin^3\phi)=3\sin\phi(2-3\sin^2\phi)>0$ on
		$[\pi/8,\pi/4]$, the tangent at $\pi/6$ gives
		\[
		\begin{aligned}
			\sin^3\phi
			\ge\frac18+\frac{3\sqrt3}{8}\left(\phi-\frac\pi6\right)=\frac{8-\pi\sqrt3}{64}
			+\frac{3\sqrt3}{8}\left(\phi-\frac\pi8\right)\ge\frac8{3\sqrt3\,\pi}\left(\phi-\frac\pi8\right).
		\end{aligned}
		\]
		
		Therefore, \eqref{eq:circle-angle-control} holds, and the final
		expression in \eqref{eq:circle-comparison} is nonnegative for
		$\pi/2\le\alpha\le3\pi/4$.
		
		\emph{Case 2: the range $3\pi/4\le\alpha\le\pi$.}
		Here $\lambda(\alpha)^2\le\lambda(3\pi/4)^2=27/32<1$.
		For fixed $k$, the right-hand side of
		\eqref{eq:circle-comparison} is therefore concave in $\alpha$:
		\[
		\begin{aligned}
			\frac{d^2}{d\alpha^2}\left[
			\frac{\pi k}{2}\bigl(1-\lambda(\alpha)^2k^2\bigr)
			-\frac2{3\sqrt3}
			\max\left\{1,\frac{k}{\sqrt{1-k^2}}\right\}
			(\alpha-2\arcsin k)\right]=-\pi k^3\left(\frac{d\lambda}{d\alpha}\right)^2<0.
		\end{aligned}
		\]
		At the lower endpoint of the admissible interval, either
		$\alpha=3\pi/4$, covered by Case~1, or $\alpha=2\arcsin k$,
		where the subtracted term vanishes and
		$1-\lambda(\alpha)^2k^2>0$.
		It remains to check positivity at $\alpha=\pi$, that is,
		\begin{equation}\label{positivity at pi}
			\frac{\pi k}{2}\left(1-\frac38k^2\right)
			-\frac2{3\sqrt3}\max\left\{1,\frac{k}{\sqrt{1-k^2}}\right\}
			(\pi-2\arcsin k)>0.
		\end{equation}
		For $1/\sqrt3<k<1/\sqrt2$, the derivative of the left-hand side is
		\[
		\frac\pi2\left(1-\frac98k^2\right)
		+\frac4{3\sqrt3\sqrt{1-k^2}}>0.
		\]
		By continuity, it is therefore bounded below on
		$[1/\sqrt3,1/\sqrt2]$ by its value at $k=1/\sqrt3$, namely
		\[
		\frac1{\sqrt3}\left(
		\frac43\arcsin\frac1{\sqrt3}-\frac{11\pi}{48}\right)
		\ge\frac1{\sqrt3}\left(\frac4{3\sqrt3}-\frac{11\pi}{48}\right)>0.
		\]
		For $k\ge1/\sqrt2$, set $\phi=\arccos k\in(0,\pi/4]$.
		The same left-hand side equals
		\[
		\begin{aligned}
			&\frac{k}{\sqrt{1-k^2}}
			\left[\frac\pi2\sin\phi
			\left(1-\frac38\cos^2\phi\right)
			-\frac4{3\sqrt3}\phi\right]\\
			&\quad\ge\frac{k}{\sqrt{1-k^2}}
			\left[\frac{5\pi}{16}\sin\phi
			-\frac4{3\sqrt3}\phi\right]>0,
		\end{aligned}
		\]
		where we use $\sin\phi\ge(2\sqrt2/\pi)\phi$ on $[0,\pi/4]$.
		This proves \eqref{positivity at pi}.
		
		Therefore, the final expression in
		\eqref{eq:circle-comparison} is nonnegative, and hence
		\[
		\int_\Gamma z_\ell^2\,d\ell
		\ge\lambda(\alpha)^2\int_\Gamma z^2\,d\ell.
		\]
		Dividing by $\int_\Gamma z^2\,d\ell>0$ and taking square roots
		proves the proposition.
	\end{proof}
	
	\begin{remark}[The comparison small semicircle]
		\label{rem:large-height-model}
		For $0<k<1$, the vertical plane $x_1=\sqrt{1-k^2}$ intersects
		the unit sphere in a circle of radius $k$. Its upper semicircle,
		shown in Figure~\ref{fig:comparison-models}(b), is
		\[
		\bigl(\sqrt{1-k^2},-k\cos\phi,k\sin\phi\bigr),
		\qquad0\le\phi\le\pi.
		\]
		Its speed is $k$, and hence
		\[
		z=k\sin\phi,\qquad d\ell=k\,d\phi,\qquad
		z_\ell=\cos\phi.
		\]
		Consequently, we have
		\[
		\int_0^{\pi k} z_\ell^2\,d\ell=\frac{\pi k}{2},
		\qquad
		\int_0^{\pi k} z^2\,d\ell=\frac{\pi k^3}{2},
		\qquad
		\left(\frac{\int_0^{\pi k} z_\ell^2\,d\ell}
		{\int_0^{\pi k} z^2\,d\ell}\right)^{1/2}=\frac1k,
		\]
		where $\ell$ is measured from the first endpoint of this semicircle.
		Its horizontal projection is the straight chord
		\[
		x_1=\sqrt{1-k^2},\qquad-k\le x_2\le k.
		\]
		The polar angle satisfies
		\[
		\theta=-\arctan\frac{k\cos\phi}{\sqrt{1-k^2}},
		\qquad
		\theta(0)=-\arcsin k,\quad\theta(\pi)=\arcsin k.
		\]
		For $0<\phi<\pi$, we have
		\[
		\frac{d\theta}{d\phi}
		=\frac{\sqrt{1-k^2}\,z}{1-z^2},
		\qquad
		|z'|=\frac{(1-z^2)\sqrt{k^2-z^2}}
		{\sqrt{1-k^2}\,z}.
		\]
		Also $\chi=\cos\theta/\sqrt{1-k^2}$, so $\chi+\chi''=0$.
		Thus the model attains both the minimum angular width
		$2\arcsin k$ and the slope upper bound in
		Lemma~\ref{lem:convex-arc-length}.
		
		The first term on the last line of \eqref{eq:circle-comparison}
		is the energy difference
		$\pi k/2-\lambda(\alpha)^2\pi k^3/2$ of this model, with
		$\lambda(\alpha)$ evaluated at the original angular width.
		The subtracted term accounts for the additional width
		$\alpha-2\arcsin k$.
		This explains the slope comparison in
		\eqref{eq:heightwise-circle-comparison}: the maximal slope is
		the slope of an explicit curve, and the adjustment makes the
		comparison integrand nonnegative, allowing integration even when
		a height is attained more than twice.
	\end{remark}
	
	Proposition~\ref{prop:large-height-action}, together with
	Section~\ref{subsec:rayleigh-small-height} and the initial
	Poincar\'e reduction, proves Theorem~\ref{thm:affine-rayleigh}
	for a single arc.
	
	\subsection{Countable unions}
	
	Let $\alpha_j$ be the individual angular widths and
	$\alpha=\sum_j\alpha_j<\infty$.
	If $\lambda(\alpha)\ge0$, monotonicity gives
	$\lambda(\alpha_j)\ge\lambda(\alpha)\ge0$, and hence
	\[
	\begin{aligned}
		\sum_j\int_{\Gamma_j}(z_j)_\ell^2\,d\ell
		\ge\sum_j\lambda(\alpha_j)^2\int_{\Gamma_j}z_j^2\,d\ell\ge\lambda(\alpha)^2\sum_j\int_{\Gamma_j}z_j^2\,d\ell.
	\end{aligned}
	\]
	If $\lambda(\alpha)<0$, the assertion follows from nonnegativity.
	The length bound gives
	$\sum_j\int_{\Gamma_j}d\ell\le\pi\alpha/2$; since
	$0\le z_j\le1$ and $|(z_j)_\ell|\le1$, both energy sums are finite.
	This completes the proof of Theorem~\ref{thm:affine-rayleigh}.
	
	\section{Sublinear connectedness}
	\label{sec:clean-sublinear}
	We prove that two positive minimal graphs with zero boundary values
	cannot have disjoint base domains if both heights grow sublinearly.
	
	\begin{theorem}\label{thm:clean-sublinear}
		For $i=1,2$, we consider nonempty connected open sets $D_i\subset\R^2$
		and functions $u_i\in C^2(D_i)\cap C(\overline D_i)$ satisfying
		\eqref{eq:minimal-equation} in $D_i$, with $u_i>0$ in $D_i$ and
		$u_i=0$ on $\partial D_i$. If
		\[
		\lim_{r\to\infty}\frac1r\sup_{x\in D_i\cap B_r}u_i(x)=0
		\qquad(i=1,2),
		\]
		then $D_1\cap D_2\ne\varnothing$.
	\end{theorem}
	Together with the nodal-domain reduction in
	Corollary~\ref{cor:connected-graph}, this implies connectedness of
	a nonempty sublinear zero-boundary minimal graph without planar
	components.
	
	Two positive linear functions on opposite half-planes have disjoint
	base domains. Their spherical sections are tilted great semicircles,
	each of angular width $\pi$. This is the critical comparison model:
	the angular estimate used for three phases gives no strictly positive
	growth rate for two such sections. We must use the sublinear growth
	assumption to exclude two disjoint phases.
	
	\noindent\emph{Proof outline.}
	For a single phase with sublinear height growth, we construct a corrected logarithmic energy
	$\mathcal L$ such that, for almost every sufficiently large $s=\log R$,
	\[
	\frac{d\mathcal L}{ds}\ge2\left(1-\frac\alpha\pi\right),
	\qquad \lim_{s\to\infty}\mathcal L=-\infty.
	\]
	For two disjoint phases, $\alpha_1+\alpha_2\le2\pi$ makes
	$\mathcal L_1+\mathcal L_2$ nondecreasing. The limit above then gives
	a contradiction. Proposition~\ref{prop:clean-single-phase} provides
	this single-phase conclusion, and the final proof of
	Theorem~\ref{thm:clean-sublinear} applies it to the two phases.
	
	The estimates in the next three subsections supply the inputs to this proposition.
	Section~\ref{subsec:clean-radial-variation} gives an exact equation for the
	radial variation of the angular height moment $a$.
	Section~\ref{subsec:clean-fields} compares the height integrals with
	their values on the tilted half-plane and bounds the error in that
	equation. Section~\ref{subsec:clean-radial} gives an energy inequality
	with nonnegative terms that absorb these errors. We combine these
	results when differentiating $\mathcal L$ in
	Section~\ref{subsec:clean-logarithmic}.
	
	\medskip
	\noindent\textbf{Standing assumptions for one phase.}
	Until the final proof of Theorem~\ref{thm:clean-sublinear}, we fix one
	positive phase $(D,u)$ as defined in Section~1 and assume that
	$0\notin D$. We also assume that there is $R_0>0$ such that, for every
	$R>R_0$, the set $D\cap\partial B_R$ is nonempty and
	$\partial B_R\setminus D$ contains a nonempty relatively open arc.
	These conditions imply the hypotheses of Lemma~\ref{lem:whole-link-flux}.
	We use the notation and orientation of Section~\ref{subsec:spherical-notation},
	and retain $P$ and $s=\log R$ from Section~\ref{sec:global-component-bound}.
	Every quantity in the estimates below refers to this single phase.
	We impose sublinear growth only in Proposition~\ref{prop:clean-single-phase}.
	
	\subsection{Spherical sections and radial identities}
	\label{subsec:clean-radial-variation}
	The main conclusion of this subsection is
	Lemma~\ref{lem:clean-radial-variation}, which gives integral formulas for
	$da/ds$ and the error term $\mathcal E$ defined below. We will estimate
	this error in the next subsection and use the defining identity for
	$\mathcal E$ to differentiate the corrected energy.
	
	For each fixed $R>R_0$, we extend $z=z(R,\theta)$ by zero outside its
	positive angular support. Lemma~\ref{lem:convex-forward} gives a
	continuous function on the angular circle. In angular integrals below,
	\[
	\{z>0\}=\{\theta\in[0,2\pi):z(R,\theta)>0\}
	=\{\theta\in[0,2\pi):R\omega(\theta)\in D\}.
	\]
	Thus $\int_{\{z>0\}}$ includes every positive support interval,
	while $\int_{C_R}$ includes every component of this phase's spherical
	section and denotes integration with respect to spherical arclength. We define
	\[
	h=\max_{\theta\in[0,2\pi]}z(R,\theta)^2,\qquad
	w=1-\frac{\alpha(R)}\pi,\qquad
	a=\frac1\pi\int_{\{z>0\}}z^2\,d\theta
	=\frac1\pi\int_0^{2\pi}z^2\,d\theta.
	\]
	The maximum is attained by continuity. The preceding properties give
	\[
	0<h<1,\qquad -1<w<1,\qquad 0<a\le\frac{\alpha}{\pi}h\le2h.
	\]
	The lemma below shows that $a$ is locally absolutely continuous with
	respect to $s=\log R$. For almost every $R>R_0$, we define the
	\textit{error term} by
	\[
	\mathcal E=\pi a(1-a/2)+\frac{\pi}{2}(1-a)\frac{da}{ds}-P.
	\]
	
	\begin{lemma}
		\label{lem:clean-radial-variation}
		Under the standing assumptions for one phase, $a$ is locally
		absolutely continuous with respect to $s=\log R$, and
		\begin{equation}\label{eq:angular-moment-derivative}
			\frac{da}{ds}=-\frac2\pi\int_{C_R}\frac{z(N\cdot\Gamma)}{|\nabla_M\rho|}\,d\ell
		\end{equation}
		for almost every $R>R_0$. For almost every such radius, we also have
		\begin{equation}\label{eq:clean-cap-exact}
			\mathcal E=\pi a(1-a/2)-\int_{C_R}\frac{z^2}{|\nabla_M\rho|}\,d\ell
			+\int_{C_R}\frac{z(\nu-(1-a))(N\cdot\Gamma)}{|\nabla_M\rho|}\,d\ell.
		\end{equation}
	\end{lemma}
	\begin{proof}
		We write $\mathcal{L}^{2}$ for two-dimensional Lebesgue measure.
		On each occupied ray, the region between the projected sphere
		intersection and the planar circle has radial endpoints
		$R\sqrt{1-z^2}$ and $R$. By radial monotonicity, we therefore have
		\[
		\frac{\pi R^2}{2}a
		=\int_{\{z>0\}}\int_{R\sqrt{1-z^2}}^R r\,dr\,d\theta
		=\mathcal{L}^{2}\bigl(\{x\in D:|x|<R<\sqrt{|x|^2+u(x)^2}\}\bigr).
		\]
		Since the projected spherical level set is a regular level curve in
		$D$, it has zero planar area. Using $\nu\,dA=dx$, we therefore obtain
		\[
		\frac{\pi R^2}{2}a=\mathcal{L}^{2}(D\cap B_R)-\int_{M\cap B_R}\nu\,dA.
		\]
		We will differentiate this identity to find $da/ds$ without
		differentiating the endpoints of the angular support.
		
		First, Lemma~\ref{lem:convex-arc-length} gives
		$\int_{C_R}d\ell\le\pi\alpha/2\le\pi^2$.
		By $|\nabla_Mu|^2+\nu^2=1$, $\nu\,dA=dx$, and the finiteness
		of $P(R)$ from Lemma~\ref{lem:whole-link-flux}, we have
		\[
		\operatorname{Area}(M\cap B_R)
		=R^2P(R)+\int_{M\cap B_R}\nu^2\,dA
		\le R^2P(R)+\pi R^2<\infty.
		\]
		Since $|\nabla_M\rho|>0$, the coarea formula on radial annuli shows that
		$R\mapsto\operatorname{Area}(M\cap B_R)$ is locally absolutely
		continuous, with
		\begin{equation}\label{eq:area-coarea}
			\frac{d}{dR}\operatorname{Area}(M\cap B_R)
			=\int_{M\cap\partial B_R}\frac{1}{|\nabla_M\rho|}\,d\sigma
			=R\int_{C_R}\frac{1}{|\nabla_M\rho|}\,d\ell
			\quad\text{for almost every }R>R_0.
		\end{equation}
		In particular, $\int_{C_R}|\nabla_M\rho|^{-1}\,d\ell<\infty$ for
		almost every $R>R_0$. 
		
		To prove \eqref{eq:angular-moment-derivative}, we differentiate $\mathcal{L}^{2}(D\cap B_R)$ and
		$\int_{M\cap B_R}\nu\,dA$ separately.
		Since the measures are locally finite and $|\nabla_M\rho|>0$ on $M$,
		planar polar integration and the coarea formula give local absolute
		continuity of both terms in $R$ and the identities
		\[
		\frac{d}{dR}\mathcal{L}^{2}(D\cap B_R)=R\alpha(R),\qquad
		\frac{d}{dR}\int_{M\cap B_R}\nu\,dA
		=R\int_{C_R}\frac{\nu}{|\nabla_M\rho|}\,d\ell
		\quad\hbox{for almost every }R.
		\]
		The identities in \eqref{eq:section-frame-identities} give
		\[
		\int_{C_R}\sqrt{1-z^2}(n_C\cdot e_\eta)\,d\ell
		=\int_{\{z>0\}}(1-z^2)\,d\theta=\alpha-\pi a.
		\]
		Hence we have
		\[
		\begin{aligned}
			\int_{C_R}\frac{\nu}{|\nabla_M\rho|}\,d\ell
			&=\int_{C_R}\frac{z(N\cdot\Gamma)}{|\nabla_M\rho|}\,d\ell
			+\int_{C_R}\sqrt{1-z^2}(n_C\cdot e_\eta)\,d\ell\\
			&=\int_{C_R}\frac{z(N\cdot\Gamma)}{|\nabla_M\rho|}\,d\ell+\alpha-\pi a.
		\end{aligned}
		\]
		Differentiating the area formula for $a$ with respect to
		$s=\log R$ gives
		\[
		\begin{aligned}
			\frac{da}{ds}&=\frac2\pi\left(\alpha-\int_{C_R}\frac{\nu}{|\nabla_M\rho|}\,d\ell\right)-2a\\
			&=-\frac2\pi\int_{C_R}\frac{z(N\cdot\Gamma)}{|\nabla_M\rho|}\,d\ell.
		\end{aligned}
		\]
		This proves \eqref{eq:angular-moment-derivative} and the local absolute
		continuity of $a$. 
		
		To prove \eqref{eq:clean-cap-exact}, we use
		\eqref{eq:whole-link-flux} and the formula for $\delta$ in
		\eqref{eq:section-frame}:
		\[
		P=\int_{C_R}z\delta\,d\ell
		=\int_{C_R}\frac{z^2}{|\nabla_M\rho|}\,d\ell
		-\int_{C_R}\frac{z\nu(N\cdot\Gamma)}{|\nabla_M\rho|}\,d\ell.
		\]
		By \eqref{eq:angular-moment-derivative}, we also have
		\[
		\frac{\pi}{2}(1-a)\frac{da}{ds}
		=-(1-a)\int_{C_R}\frac{z(N\cdot\Gamma)}{|\nabla_M\rho|}\,d\ell.
		\]
		We substitute these identities into the definition of $\mathcal E$
		to obtain \eqref{eq:clean-cap-exact}.
	\end{proof}
	
	The following model calculation explains the occurrence of
	$\pi a(1-a/2)$ in the error term $\mathcal E$.
	
	\begin{remark}[The tilted half-plane model]\label{rem:clean-model}
		We fix $0<h<1$ and consider
		\[
		D=\{x\in\R^2:x_2>0\},\qquad u(x)=\sqrt{\frac{h}{1-h}}\,x_2.
		\]
		The graph is an open half-plane whose boundary line contains the
		origin. Its rescaled spherical
		section is independent of $R$ and has the arclength parametrization
		\[
		\Gamma(\ell)=(\cos\ell,\sqrt{1-h}\sin\ell,\sqrt h\sin\ell),
		\qquad 0<\ell<\pi.
		\]
		The quantities introduced above satisfy
		\[
		\alpha=\pi,\qquad w=0,\qquad a=1-\sqrt{1-h},\qquad
		P=\frac{\pi h}{2},\qquad \mathcal E=0.
		\]
		These relations follow directly from the geometry. The projection
		of $M\cap B_R$ is a half-elliptical region with semiaxes $R$ and
		$R\sqrt{1-h}$. The area of $D\cap B_R$ outside this region
		is $\pi R^2(1-\sqrt{1-h})/2$, which gives the stated value of $a$.
		Since the plane passes through the origin, we have
		\[
		N\cdot\Gamma=0,\qquad |\nabla_M\rho|=1,\qquad
		\nu=\sqrt{1-h}=1-a,\qquad \delta=z.
		\]
		By the divergence theorem in the form \eqref{eq:whole-link-flux}
		and $z=\sqrt h\sin\ell$, we have
		\[
		P=\int_{C_R}z^2\,d\ell
		=h\int_0^\pi\sin^2\ell\,d\ell
		=\frac{\pi h}{2}=\pi a(1-a/2).
		\]
		Moreover, $d\theta/d\ell=\sqrt{1-h}/(1-z^2)$, so
		\[
		\int_{\{z>0\}}z^2(1-z^2)\,d\theta
		=\sqrt{1-h}\int_{C_R}z^2\,d\ell=\pi a(1-a)(1-a/2).
		\]
		All these normalized quantities are independent of $R$. Thus
		$da/ds=dP/ds=0$, and the definition
		of $\mathcal E$ gives $\mathcal E=0$. The relation
		$a=1-\sqrt{1-h}$ gives $h=2a-a^2$. Thus, for $0<a<1$,
		$\pi a(1-a/2)$ is the energy of the tilted half-plane with the same
		value of $a$. Both height-moment comparisons in the next subsection
		are equalities on this model. The model has linear height
		growth and does not satisfy the sublinear hypothesis of
		Theorem~\ref{thm:clean-sublinear}.
	\end{remark}
	
	\subsection{Comparison with a tilted great semicircle}
	\label{subsec:clean-fields}
	The next lemma quantifies the differences from the model identities
	$\int_{C_R}z^2\,d\ell=\pi a(1-a/2)$ and
	$\int_{\{z>0\}}z^2(1-z^2)\,d\theta=\pi a(1-a)(1-a/2)$.
	It also bounds the error term $\mathcal E$ from
	Lemma~\ref{lem:clean-radial-variation}. We express the bounds in terms of
	$h$, $w$, and a nonnegative comparison quantity.
	
	For $0<h\le1/4$, we set
	\[
	\mathcal R=\int_{C_R}\frac1{|\nabla_M\rho|}\,d\ell-\alpha-\pi a(w+w^2/2).
	\]
	In the model of Remark~\ref{rem:clean-model}, we have $\mathcal R=0$.
	The quantity $\mathcal R$ is the sum of
	$\int_{C_R}d\ell-\alpha-\pi a(w+w^2/2)$ and the nonnegative radial term
	$\int_{C_R}(|\nabla_M\rho|^{-1}-1)\,d\ell$. The proof below shows
	that the first difference is also nonnegative.
	
	\begin{lemma}[Height moments and the error term]
		\label{lem:clean-comparisons}
		Under the standing assumptions for one phase, there is a universal constant $C_*>0$ such that, for almost every
		$R>R_0$ with $0<h(R)\le1/4$, one has $\mathcal R\ge0$ and
		\begin{align}
			0\le\int_{C_R}z^2\,d\ell-\pi a(1-a/2)
			&\le C_*\bigl(h\mathcal R+h^2w^2\bigr),
			\label{eq:clean-height-moment}\\
			|\mathcal E|
			&\le C_*\bigl(\sqrt h\,\mathcal R+h^2w^2\bigr),
			\label{eq:clean-D}\\
			\left|\int_{\{z>0\}} z^2(1-z^2)\,d\theta-\pi a(1-a)(1-a/2)\right|
			&\le C_*\bigl(h\mathcal R+h\sqrt{h\mathcal R}+h^2|w|\bigr).
			\label{eq:clean-I}
		\end{align}
		The constant $C_*$ is independent of the phase, the radius, and the
		angular width.
	\end{lemma}
	\begin{proof}
		We fix a radius for which the coarea integral is finite and the
		identities of Lemma~\ref{lem:clean-radial-variation} hold.
		We use $C_*$ for universal upper bounds and enlarge it finitely many
		times. Only its independence of the phase, the radius, and $w$ is
		needed. The powers of $h$ and the factors of $w$ are retained explicitly.
		In this proof, we write $\beta=w+w^2/2$, so that
		$1+2\beta=(1+w)^2$.
		
		\emph{Step 1: the two comparison fields.}
		We choose the first comparison field from the model in
		Remark~\ref{rem:clean-model}. Since $0<h\le1/4$, we have
		$\sqrt{1-h}\ge1/3$; also $-1\le w\le1$ and $-1/2\le\beta\le3/2$.
		At this fixed radius, we choose the angular origin in an open interval
		on which $z=0$ and fix $\theta_0\in(0,2\pi)$ with
		$z(\theta_0)=\sqrt h$. We define
		\[
		\sigma(\theta)=
		\begin{cases}
			1,&0\le\theta\le\theta_0,\\
			-1,&\theta_0<\theta<2\pi.
		\end{cases}
		\]
		Thus $\sigma$ records the side of the chosen maximum on which
		$\theta$ lies; it does not depend on the sign of $z'$.
		The function $z$ need not be monotone on either side, as illustrated
		in Figure~\ref{fig:sigma-comparison-fields}(a).
		For every continuous function $b$ on $[0,\sqrt h]$, the integrals below
		are absolutely convergent, since $b$ is bounded and
		$\int_{\{z>0\}}|z'|\,d\theta
		=\int_{C_R}|z_\ell|\,d\ell\le\int_{C_R}d\ell<\infty$.
		Every positive support component not containing $\theta_0$ has
		zero height at both endpoints. By the fundamental theorem of calculus
		on each component, splitting at $\theta_0$ and then summing over all
		components, we obtain
		\[
		\int_{\{z>0,\,\theta<\theta_0\}}b(z)z'\,d\theta
		=-\int_{\{z>0,\,\theta>\theta_0\}}b(z)z'\,d\theta
		=\int_0^{\sqrt h}b(t)\,dt.
		\]
		By the definition of $\sigma$, the two contributions therefore add:
		\begin{equation}\label{eq:clean-primitive}
			\int_{\{z>0\}}\sigma b(z)z'\,d\theta
			=2\int_0^{\sqrt h}b(t)\,dt.
		\end{equation}
		
		We define the unit spherical fields along the link by
		\[
		\begin{aligned}
			Y_0&=-\sigma\frac{\sqrt{h-z^2}}{\sqrt{1-z^2}}e_\theta
			+\frac{\sqrt{1-h}}{\sqrt{1-z^2}}e_\eta,\\
			Y&=-\sigma\sqrt{1-\frac{[\sqrt{1-h}-\beta(h-z^2)]^2}{1-z^2}}e_\theta
			+\frac{\sqrt{1-h}-\beta(h-z^2)}{\sqrt{1-z^2}}e_\eta.
		\end{aligned}
		\]
		In the orthonormal frame $(e_\theta,e_\eta)$ of $T_\Gamma S^2$,
		the $e_\theta$ components of both fields are nonpositive when
		$\sigma=1$ and nonnegative when $\sigma=-1$.
		The correction from $Y_0$ to $Y$ changes the $e_\eta$ component
		by $-\beta(h-z^2)/\sqrt{1-z^2}$ while preserving unit length
		and the prescribed horizontal sign; see
		Figure~\ref{fig:sigma-comparison-fields}(b)--(c).
		At $z=\sqrt h$, we have $Y_0=Y=e_\eta$, so the change of
		$\sigma$ at $\theta_0$ causes no discontinuity there.
		When $w=0$, we have $\beta=0$ and $Y=Y_0$ at every height.
		
		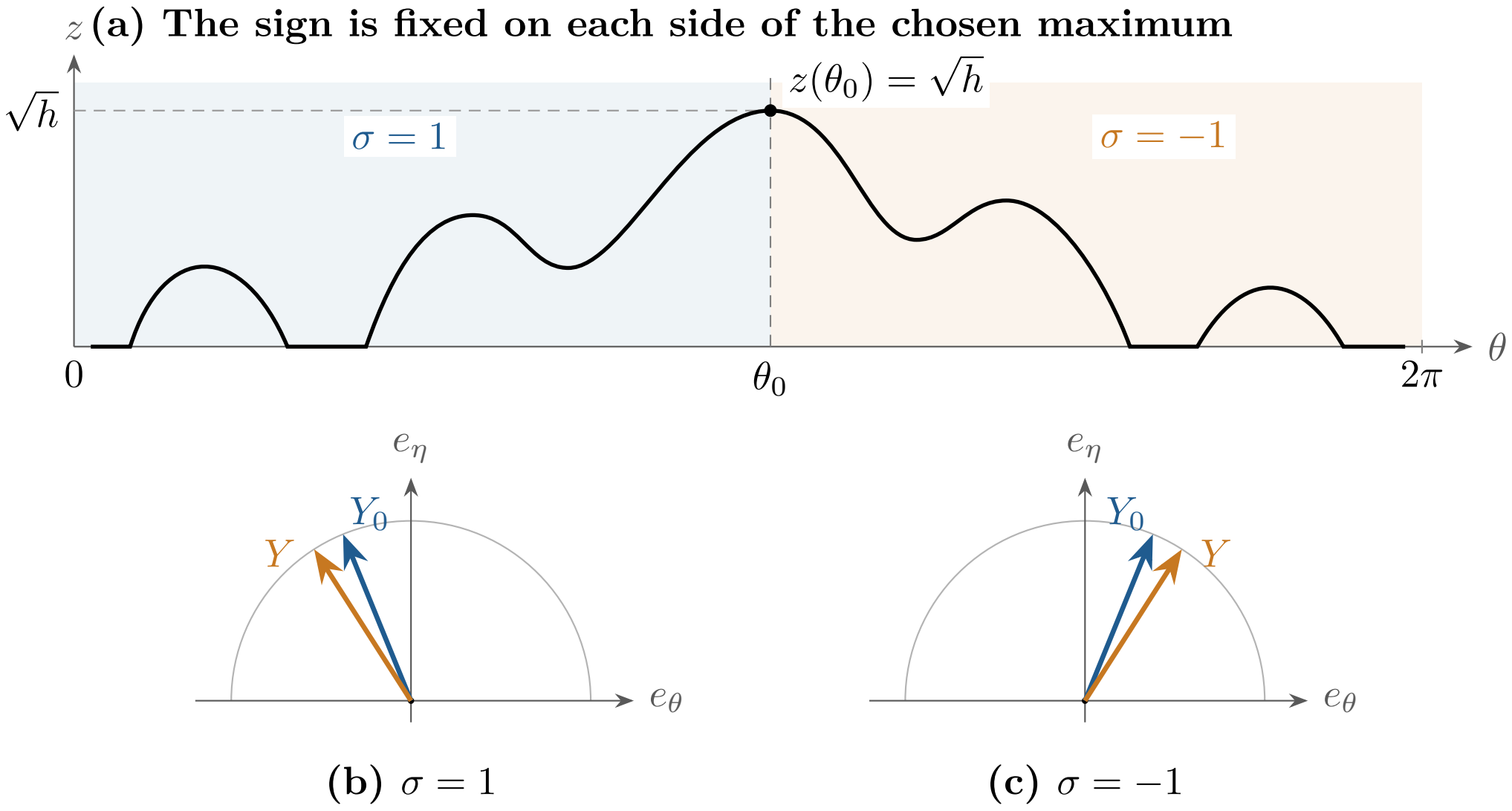
\begin{figure}[!htbp]
			\centering
			\begin{tikzpicture}[x=1cm,y=1cm,>=Stealth,font=\small]
				% Panel (a): a schematic height profile and the single sign change.
				\node[anchor=west,font=\small\bfseries] at (0,2.85)
				{(a) The sign is fixed on each side of the chosen maximum};
				\fill[figureblue!7] (0,0) rectangle (6.2,2.35);
				\fill[figureorange!8] (6.2,0) rectangle (12,2.35);
				\draw[->,black!65] (0,0)--(12.45,0) node[right] {$\theta$};
				\draw[->,black!65] (0,0)--(0,2.6) node[above] {$z$};
				\draw[black!40,densely dashed] (0,2.1)--(6.2,2.1);
				\node[left] at (0,2.1) {$\sqrt h$};
				\draw[black!50,densely dashed] (6.2,0)--(6.2,2.42);
				\draw[black!50] (12,-.06)--(12,.06);
				\node[below] at (0,0) {$0$};
				\node[below] at (6.2,0) {$\theta_0$};
				\node[below] at (12,0) {$2\pi$};
				\draw[black,line width=1pt] (.15,0)--(.5,0)
				.. controls (.8,.95) and (1.5,.95) .. (1.9,0)
				--(2.6,0)
				.. controls (2.85,.72) and (3.15,1.17) .. (3.55,1.17)
				.. controls (3.95,1.17) and (4.05,.7) .. (4.4,.7)
				.. controls (4.9,.7) and (5.45,2.1) .. (6.2,2.1)
				.. controls (6.85,2.1) and (7.05,.95) .. (7.5,.95)
				.. controls (7.8,.95) and (7.95,1.3) .. (8.3,1.3)
				.. controls (8.75,1.3) and (9.2,.55) .. (9.4,0)
				--(10,0)
				.. controls (10.4,.7) and (10.9,.7) .. (11.3,0)
				--(11.85,0);
				\fill (6.2,2.1) circle (1.6pt);
				\node[above right,fill=white,inner sep=1.5pt] at (6.3,2.12)
				{$z(\theta_0)=\sqrt h$};
				\node[text=figureblue,fill=white,inner sep=2pt] at (2.9,1.87)
				{$\sigma=1$};
				\node[text=figureorange,fill=white,inner sep=2pt] at (9.7,1.87)
				{$\sigma=-1$};
				% Panels (b)--(c): exact unit-vector components in local frames.
				% Illustration: h=1/4, z^2=1/8, w=1/2, beta=5/8.
				\pgfmathsetmacro{\sigmayzero}{sqrt(6/7)}
				\pgfmathsetmacro{\sigmaxzero}{sqrt(1/7)}
				\pgfmathsetmacro{\sigmaycorr}{(sqrt(3/4)-(5/8)*(1/8))/sqrt(7/8)}
				\pgfmathsetmacro{\sigmaxcorr}{sqrt(1-\sigmaycorr*\sigmaycorr)}
				\foreach \center/\side/\panel in {3/-1/b,9/1/c}{
					\begin{scope}[shift={(\center,-3.15)},x=1.6cm,y=1.6cm]
						\draw[black!30] (1,0) arc[start angle=0,end angle=180,radius=1];
						\draw[->,black!65] (-1.2,0)--(1.24,0) node[right] {$e_\theta$};
						\draw[->,black!65] (0,-.12)--(0,1.24) node[above] {$e_\eta$};
						\fill (0,0) circle (.8pt);
						\draw[->,figureblue,line width=1.25pt]
						(0,0)--({\side*\sigmaxzero},\sigmayzero);
						\draw[->,figureorange,line width=1.25pt]
						(0,0)--({\side*\sigmaxcorr},\sigmaycorr);
						\node[text=figureblue] at ({\side*.23},1.04) {$Y_0$};
						\node[text=figureorange] at ({\side*.73},.82) {$Y$};
						\node[anchor=north,font=\small\bfseries] at (0,-.27)
						{(\panel) $\sigma=\pgfmathparse{-\side}\pgfmathprintnumber{\pgfmathresult}$};
					\end{scope}
				}
			\end{tikzpicture}
			\caption{The sign convention and comparison fields in Lemma~\ref{lem:clean-comparisons}.
				Panel (a) is a schematic profile for the sign convention:
				$\sigma$ changes only at the chosen maximum, even if $z'$ changes
				sign elsewhere; additional positive support components are allowed.
				Panels (b)--(c) show the components of the unit vectors $Y_0$ (blue)
				and $Y$ (orange) in the local frame $(e_\theta,e_\eta)$ of
				$T_\Gamma S^2$, at a fixed height $0<z<\sqrt h$ and with $w>0$.
				The horizontal components have opposite signs on the two sides.
				At $z=\sqrt h$, both vectors equal $e_\eta$.}
			\label{fig:sigma-comparison-fields}
		\end{figure}
		
		By $\sqrt{1-h}-3h/2>0$ and $\sqrt{1-h}+h/2\le1$, we also have
		$0\le Y\cdot e_3=\sqrt{1-h}-\beta(h-z^2)\le1$. To verify that both fields are real-valued and establish the
		required quadratic comparison, we observe that the horizontal coefficient of $Y$
		has magnitude
		\[
		\frac{\sqrt{h-z^2}}{\sqrt{1-z^2}}\sqrt{1+2\sqrt{1-h}\beta-\beta^2(h-z^2)}.
		\]
		The radicand in the second square root is at least
		$(1+(1+\sqrt{1-h})\beta)(1-(1-\sqrt{1-h})\beta)$. The factorization
		\[
		\begin{split}
			&(1+(1+\sqrt{1-h})\beta)(1-(1-\sqrt{1-h})\beta)
			-(1-w)^2[1+(1+\sqrt{1-h})\beta]^2\\
			&\qquad=(1+(1+\sqrt{1-h})\beta)w^2
			\left(2\sqrt{1-h}-\tfrac{1+\sqrt{1-h}}{2}w^2\right)\ge0
		\end{split}
		\]
		shows that the square root is at least
		$(1-w)[1+(1+\sqrt{1-h})\beta]\ge0$.
		We use the elementary integral identities
		\[
		2\int_0^{\sqrt h}\frac{\sqrt{h-z^2}}{1-z^2}\,dz
		=\pi(1-\sqrt{1-h}),\qquad
		2\int_0^{\sqrt h}\frac{z^2\sqrt{h-z^2}}{1-z^2}\,dz
		=\frac{\pi}{2}(1-\sqrt{1-h})^2.
		\]
		To see how these integrals enter the calibration, we use \eqref{eq:section-frame-identities} to write
		\[
		n_C\cdot Y_0
		=\sigma\frac{\sqrt{h-z^2}}{1-z^2}z_\ell+\sqrt{1-h}\theta_\ell.
		\]
		After integration, \eqref{eq:clean-primitive} evaluates the first
		term and the second gives $\sqrt{1-h}\alpha$. Multiplying first by $z^2$
		gives the weighted identity in exactly the same way.
		For $Y$, the coefficient of $\sigma z_\ell$ is also a function of
		$z$ alone. We apply the primitive identity first, and then use the
		radicand lower bound inside the resulting integral over $0\le z\le \sqrt h$.
		This bounds the contribution involving $\sigma z_\ell$ below by
		$\pi (1-\sqrt{1-h})(1-w)[1+(1+\sqrt{1-h})\beta]=\alpha((1-\sqrt{1-h})+\beta h)$.
		The remaining contribution is
		$(\sqrt{1-h}-\beta h)\alpha+\beta\pi a$. Adding the two expressions gives
		$\alpha+\beta\pi a$. This order of integration does
		not require $\sigma z'$ to have a fixed sign.
		No sign or limit of a boundary gradient is used.
		
		Combining these calculations, we obtain
		\begin{equation}\label{eq:clean-unit-moments}
			\begin{aligned}
				\int_{C_R} n_C\cdot Y_0\,d\ell&=\sqrt{1-h}\alpha+\pi(1-\sqrt{1-h}),\\
				\int_{C_R} z^2 n_C\cdot Y_0\,d\ell&=\sqrt{1-h}\pi a+\frac{\pi(1-\sqrt{1-h})^2}{2},\\
				\int_{C_R} n_C\cdot Y\,d\ell&\ge\alpha+\beta\pi a.
			\end{aligned}
		\end{equation}
		
		The first identity in \eqref{eq:clean-unit-moments} gives
		\[
		\frac12\int_{C_R}|n_C-Y_0|^2\,d\ell
		=\int_{C_R}d\ell-\sqrt{1-h}\alpha-\pi(1-\sqrt{1-h})\ge0.
		\]
		By the last inequality in \eqref{eq:clean-unit-moments} and the
		definition of $\mathcal R$, we have
		\[
		\mathcal R\ge\int_{C_R}(|\nabla_M\rho|^{-1}-1)\,d\ell
		+\int_{C_R}(1-n_C\cdot Y)\,d\ell\ge0.
		\]
		Since both comparison fields are unit vectors and
		\[
		\frac{(N\cdot\Gamma)^2}{|\nabla_M\rho|}
		=(1+|\nabla_M\rho|)(|\nabla_M\rho|^{-1}-1),
		\]
		it follows that
		\begin{equation}\label{eq:clean-deficit-basic}
			\begin{gathered}
				\int_{C_R}\frac{(N\cdot\Gamma)^2}{|\nabla_M\rho|}\,d\ell\le2\mathcal R,\\
				0\le\int_{C_R}z^2(|\nabla_M\rho|^{-1}-1)\,d\ell\le h\mathcal R,\\
				\int_{C_R}|n_C-Y|^2\,d\ell\le2\mathcal R,
			\end{gathered}
		\end{equation}
		where we use $1-n_C\cdot Y=|n_C-Y|^2/2$,
		$1+|\nabla_M\rho|\le2$, and $z^2\le h$.

		\emph{Step 2: the angular moment.}
		We compare the vertical flux directly with the field $Y_0$.
		Its definition and unit length give
		\[
		\begin{gathered}
			Y_0\cdot\bigl(\sqrt{1-z^2}\,e_\eta-\sqrt{1-h}Y_0\bigr)=0,\qquad
			\left|\sqrt{1-z^2}\,e_\eta-\sqrt{1-h}Y_0\right|^2=h-z^2.
		\end{gathered}
		\]
		Subtracting $\sqrt{1-h}$ times the first identity in
		\eqref{eq:clean-unit-moments} from the vertical flux gives
		\[
		\begin{aligned}
			-\pi(a+\sqrt{1-h}-1+hw)
			&=\int_{C_R}(n_C-Y_0)\cdot
			\bigl(\sqrt{1-z^2}\,e_\eta-\sqrt{1-h}Y_0\bigr)\,d\ell,\\
			\pi^2(a+\sqrt{1-h}-1+hw)^2
			&\le h\left(\int_{C_R}|n_C-Y_0|^2\,d\ell\right)
			\left(\int_{C_R}d\ell\right),
		\end{aligned}
		\]
		where we use
		$\alpha-\pi a-\sqrt{1-h}(\sqrt{1-h}\alpha+\pi(1-\sqrt{1-h}))
		=-\pi(a+\sqrt{1-h}-1+hw)$ for the equality and
		Cauchy--Schwarz for the inequality.
		Also, the preceding identity and the definition of $\mathcal R$ give
		\[
		\begin{aligned}
			\frac12\int_{C_R}|n_C-Y_0|^2\,d\ell
			&=\mathcal R-\int_{C_R}(|\nabla_M\rho|^{-1}-1)\,d\ell
			+\pi\beta(a+\sqrt{1-h}-1)+\frac\pi2w^2(1-\sqrt{1-h})\\
			&=\mathcal R-\int_{C_R}(|\nabla_M\rho|^{-1}-1)\,d\ell+\pi\beta(a+\sqrt{1-h}-1+hw)\\
			&\quad+\pi w^2\bigl\{(1-\sqrt{1-h})/2-h(1+w/2)\bigr\}\\
			&\le\mathcal R+\pi\beta(a+\sqrt{1-h}-1+hw),
		\end{aligned}
		\]
		where we use $1-\sqrt{1-h}\le h$ and $-1\le w\le1$ to make
		the term in braces nonpositive. Since $\int_{C_R}d\ell\le\pi^2$ and $|\beta|\le3|w|/2$, Young's
		inequality absorbs the term linear in $|a+\sqrt{1-h}-1+hw|$ and yields
		\[
		\begin{aligned}
			(a+\sqrt{1-h}-1+hw)^2
			&\le C_*h\mathcal R+C_*h|w|\,|a+\sqrt{1-h}-1+hw|\\
			&\le C_*h\mathcal R+\tfrac12(a+\sqrt{1-h}-1+hw)^2+C_*h^2w^2.
		\end{aligned}
		\]
		It follows that
		\begin{equation}\label{eq:clean-x}
			(a+\sqrt{1-h}-1)^2\le C_*\bigl(h\mathcal R+h^2w^2\bigr).
		\end{equation}
		We substitute this into the displayed identity for the squared-distance integral and use
		$|w|\sqrt{h\mathcal R}\le(\mathcal R+hw^2)/2$ to obtain
		\begin{equation}\label{eq:clean-W0}
			0\le\frac12\int_{C_R}|n_C-Y_0|^2\,d\ell\le C_*\bigl(\mathcal R+hw^2\bigr).
		\end{equation}
		Both estimates hold for every $\mathcal R\ge0$.
		
		\emph{Step 3: the spherical height moment.}
		Since $1-n_C\cdot Y_0=|n_C-Y_0|^2/2$, the weighted
		identity in \eqref{eq:clean-unit-moments} gives
		\[
		\int_{C_R}z^2\,d\ell-\pi a(1-a/2)
		=\frac\pi2(a+\sqrt{1-h}-1)^2
		+\frac12\int_{C_R}z^2|n_C-Y_0|^2\,d\ell,
		\]
		where we use
		$\sqrt{1-h}\pi a+\pi(1-\sqrt{1-h})^2/2
		=\pi a(1-a/2)+\pi(a+\sqrt{1-h}-1)^2/2$.
		Both terms are nonnegative. Since $z^2\le h$, equations
		\eqref{eq:clean-x} and \eqref{eq:clean-W0} yield
		\[
		0\le\int_{C_R}z^2\,d\ell-\pi a(1-a/2)
		\le\frac\pi2(a+\sqrt{1-h}-1)^2
		+\frac h2\int_{C_R}|n_C-Y_0|^2\,d\ell
		\le C_*\bigl(h\mathcal R+h^2w^2\bigr),
		\]
		which proves \eqref{eq:clean-height-moment}. By
		\eqref{eq:clean-deficit-basic}, it also gives
		\begin{equation}\label{eq:clean-coarea-moment}
			0\le\int_{C_R}\frac{z^2}{|\nabla_M\rho|}\,d\ell-\pi a(1-a/2)
			\le C_*\bigl(h\mathcal R+h^2w^2\bigr).
		\end{equation}
		
		\emph{Step 4: the error term.}
		The global length bound and \eqref{eq:clean-deficit-basic} give
		\[
		\int_{C_R}\frac{z^2}{|\nabla_M\rho|}\,d\ell
		\le h\left(\int_{C_R}d\ell+\mathcal R\right)\le C_*h(1+\mathcal R).
		\]
		Cauchy--Schwarz therefore yields
		\[
		\int_{C_R}\frac{z|N\cdot\Gamma|}{|\nabla_M\rho|}\,d\ell
		\le\left(\int_{C_R}\frac{z^2}{|\nabla_M\rho|}\,d\ell
		\int_{C_R}\frac{(N\cdot\Gamma)^2}{|\nabla_M\rho|}\,d\ell\right)^{1/2}
		\le C_*\sqrt h\bigl(\sqrt{\mathcal R}+\mathcal R\bigr).
		\]
		In particular, \eqref{eq:angular-moment-derivative} implies
		\begin{equation}\label{eq:clean-simple-moments}
			\left|\frac{da}{ds}\right|\le C_*\sqrt h\bigl(\sqrt{\mathcal R}+\mathcal R\bigr).
		\end{equation}
		The normal decomposition is
		\[
		\begin{aligned}
			\nu-\sqrt{1-h}={}&-\beta(h-z^2)+(|\nabla_M\rho|-1)(Y\cdot e_3)+z(N\cdot\Gamma)\\
			&+|\nabla_M\rho|\sqrt{1-z^2}(n_C-Y)\cdot e_\eta.
		\end{aligned}
		\]
		We use $0\le Y\cdot e_3\le1$, $|N\cdot\Gamma|(1-|\nabla_M\rho|)\le (N\cdot\Gamma)^2$, and
		\eqref{eq:clean-deficit-basic}. Cauchy--Schwarz controls the last
		term, and the preceding weighted flux bound controls the first:
		\[
		\begin{aligned}
			\left|\int_{C_R}\frac{z(\nu-\sqrt{1-h})(N\cdot\Gamma)}{|\nabla_M\rho|}\,d\ell\right|
			&\le C_*\left(h|w|\int_{C_R}\frac{z|N\cdot\Gamma|}{|\nabla_M\rho|}\,d\ell
			+\sqrt h\,\mathcal R\right)\\
			&\le C_*\left(\sqrt h\,\mathcal R
			+h^{3/2}|w|\sqrt{\mathcal R}+h^{3/2}\mathcal R\right)\\
			&\le C_*\left(\sqrt h\,\mathcal R+h^{5/2}w^2\right),
		\end{aligned}
		\]
		where we use Young's inequality in the last step.
		To estimate the term involving $da/ds$, we use both
		\[
		|a+\sqrt{1-h}-1|\le C_*\bigl(\sqrt{h\mathcal R}+h|w|\bigr),
		\qquad |a+\sqrt{1-h}-1|\le2h.
		\]
		We apply the first bound to the $\sqrt{\mathcal R}$ term in
		\eqref{eq:clean-simple-moments}, and the second to its
		$\mathcal R$ term. This gives
		\[
		\left|(a+\sqrt{1-h}-1)\frac{da}{ds}\right|
		\le C_*\left(h\mathcal R+h^{3/2}|w|\sqrt{\mathcal R}
		+h^{3/2}\mathcal R\right)
		\le C_*\bigl(h\mathcal R+h^2w^2\bigr).
		\]
		Finally, \eqref{eq:clean-cap-exact} can be written as
		\[
		\begin{aligned}
			\mathcal E={}&\pi a(1-a/2)-\int_{C_R}\frac{z^2}{|\nabla_M\rho|}\,d\ell
			-\frac\pi2(a+\sqrt{1-h}-1)\frac{da}{ds}\\
			&+\int_{C_R}\frac{z(\nu-\sqrt{1-h})(N\cdot\Gamma)}{|\nabla_M\rho|}\,d\ell.
		\end{aligned}
		\]
		Combining the preceding estimates proves \eqref{eq:clean-D}.
		
		\emph{Step 5: the weighted angular moment.}
		Since
		$\int_{\{z>0\}} z^2(1-z^2)\,d\theta =\int_{C_R}z^2\sqrt{1-z^2}(n_C\cdot e_\eta)\,d\ell$,
		the same orthogonal splitting as in Step~2 gives the exact identity
		\[
		\begin{aligned}
			\int_{\{z>0\}} z^2(1-z^2)\,d\theta-\sqrt{1-h}\int_{C_R}z^2\,d\ell
			={}&\sqrt{1-h}\int_{C_R}z^2(n_C\cdot Y_0-1)\,d\ell\\
			&+\int_{C_R}z^2(n_C-Y_0)\cdot
			\bigl(\sqrt{1-z^2}\,e_\eta-\sqrt{1-h}Y_0\bigr)\,d\ell.
		\end{aligned}
		\]
		The first term has absolute value at most $h \int_{C_R}|n_C-Y_0|^2\,d\ell/2$.
		For the second, we use Cauchy--Schwarz, the squared-norm identity
		in Step~2, and $z^2(h-z^2)\le h^2/4$. Thus
		\begin{equation}\label{eq:clean-Istar-middle}
			\begin{aligned}
				&\left|\int_{\{z>0\}} z^2(1-z^2)\,d\theta-\sqrt{1-h}\int_{C_R}z^2\,d\ell\right|\\
				&\quad\le\frac h2\int_{C_R}|n_C-Y_0|^2\,d\ell
				+\frac h2\left(\int_{C_R}|n_C-Y_0|^2\,d\ell
				\int_{C_R}z^2\,d\ell\right)^{1/2}.
			\end{aligned}
		\end{equation}
		Since $\int_{C_R}z^2\,d\ell\le h\int_{C_R}d\ell\le\pi^2h$, the right-hand side of
		\eqref{eq:clean-Istar-middle} is at most
		\[
		C_*\bigl(h\mathcal R+h\sqrt{h\mathcal R}+h^2|w|\bigr).
		\]
		We add $\sqrt{1-h}|\int_{C_R}z^2\,d\ell-\pi a(1-a/2)|$ and $|a+\sqrt{1-h}-1|\pi a(1-a/2)$.
		Equations \eqref{eq:clean-height-moment} and \eqref{eq:clean-x},
		together with $\pi a(1-a/2)\le2\pi h$, give \eqref{eq:clean-I}.
	\end{proof}
	
	\subsection{A radial energy inequality}
	\label{subsec:clean-radial}
	The following lemma gives the lower bound for $dP/ds$ used
	in Proposition~\ref{prop:clean-single-phase}. Its first term records
	the dependence on the angular width through $w=1-\alpha/\pi$.
	The remaining nonnegative terms control the energy difference
	$P-\int_{C_R}z^2\,d\ell$ and absorb the comparison errors from
	Lemma~\ref{lem:clean-comparisons}. We retain these terms explicitly
	because sublinear growth provides no prescribed decay rate for $h$. We fix a universal
	$\varepsilon>0$ such that
	\begin{equation}\label{eq:clean-epsilon}
		\frac{\varepsilon}{1-\varepsilon^2/2}<\frac14,
		\qquad 1-5\varepsilon^2>0,
		\qquad (1+\varepsilon-\varepsilon^2)(1-5\varepsilon^2)>1.
	\end{equation}
	Such a choice is possible: the product in the last condition is
	$1+\varepsilon-6\varepsilon^2-5\varepsilon^3+5\varepsilon^4$.
	The angular coefficient $2w+(1+\varepsilon)w^2$ exceeds
	$2w+w^2$ by $\varepsilon w^2$, whereas the positive terms retained
	for the errors have coefficients of size $\varepsilon^2$.
	Choosing $\varepsilon$ small therefore preserves strict positivity
	of the final quadratic form.
	
	\begin{lemma}\label{lem:clean-reserve}
		Under the standing assumptions for one phase, there exist universal
		constants $c_*>0$ and $h_0\in(0,1/4]$ such that
		\begin{equation}\label{eq:clean-reserved}
			\begin{split}
				\frac{dP}{ds}\ge{}&\bigl(2w+(1+\varepsilon)w^2\bigr)\int_{\{z>0\}} z^2(1-z^2)\,d\theta\\
				&+(1-2\varepsilon^2)
				\frac{(P-\int_{C_R}z^2\,d\ell)^2}{\int_{C_R}z^2\,d\ell}
				+\varepsilon^2\mathcal R+c_*hw^2
			\end{split}
		\end{equation}
		for almost every $s>\log R_0$ with $0<h(e^s)\le h_0$,
		where $s=\log R$.
	\end{lemma}
	On the tilted half-plane, $w=\mathcal R=0$ and
	$P=\int_{C_R}z^2\,d\ell$, so every term in
	\eqref{eq:clean-reserved} vanishes. Thus this inequality retains the
	critical model as an equality case.
	
	\begin{proof}
		We first construct a support line for the angular energy while
		retaining the nonnegative comparison term
		$\varepsilon^2(\int_{C_R}d\ell-\alpha-\pi a(w+w^2/2))$.
		Part of the radial square supplies
		$\varepsilon^2\int_{C_R}(|\nabla_M\rho|^{-1}-1)\,d\ell$, so the sum is
		$\varepsilon^2\mathcal R$.
		
		\emph{Step 1: choosing the tangent by its intercept.}
		For fixed $z$ and $w$, we regard $p$ as an independent slope variable
		and define
		\[
		\begin{aligned}
			G(z,p)={}&\frac{p^2}{\sqrt{1-z^2+p^2/(1-z^2)}}
			-(z^2+\varepsilon^2)\sqrt{1-z^2+\frac{p^2}{1-z^2}}\\
			&+\varepsilon^2-\bigl(2w+(1+\varepsilon)w^2\bigr) z^2(1-z^2)+\varepsilon^2(w+w^2/2) z^2.
		\end{aligned}
		\]
		The terms with coefficient $\varepsilon^2$ subtract the
		comparison error $\int_{C_R}d\ell-\alpha-\pi a(w+w^2/2)$. It therefore suffices to bound $\int_{\{z>0\}} G(z,z')\,d\theta$
		from below while keeping this nonnegative error.
		We seek $G(z,p)\ge-B+b(z)|p|$, with $b\ge0$ and $B$ independent
		of $z$. Integration over $\{z>0\}$ then contributes $-\alpha B$
		from the constant term, while the primitive of $b$ controls the
		slope term. This is why we require a common intercept. For $p\ge0$, we write the contact slope in terms of
		\[
		v_0=\frac{1-z^2}{\sqrt{1-z^2+p^2/(1-z^2)}},\qquad
		p=\frac{(1-z^2)\sqrt{1-z^2-v_0^2}}{v_0}.
		\]
		Here $0<v_0\le\sqrt{1-z^2}$. At the actual slope $p=|z'|$,
		the first expression equals $n_C\cdot e_3$ by
		\eqref{eq:section-frame-identities}; in particular its value at
		the maximum height is $\sqrt{1-h}$. Differentiation gives
		\[
		\begin{aligned}
			G_p&=\frac{\sqrt{1-z^2-v_0^2}(1-\varepsilon^2-2z^2+v_0^2)}{1-z^2},\\
			G-pG_p&=-(1+\varepsilon^2)v_0+v_0^3+\varepsilon^2-\bigl(2w+(1+\varepsilon)w^2\bigr)z^2(1-z^2)+\varepsilon^2(w+w^2/2) z^2.
		\end{aligned}
		\]
		At $z=\sqrt h$, take $v_0=\sqrt{1-h}$ and $p=0$. The intercept there is
		$-B$, where
		\[
		B=h\sqrt{1-h}+\varepsilon^2(\sqrt{1-h}-1)+\bigl(2w+(1+\varepsilon)w^2\bigr) h(1-h)-\varepsilon^2(w+w^2/2) h.
		\]
		Requiring the same intercept at every height gives the equation
		\begin{equation}\label{eq:clean-contact-cubic}
			\begin{aligned}
				(1+\varepsilon^2)v_0-v_0^3
				={}&\sqrt{1-h}(h+\varepsilon^2)\\
				&+(h-z^2)\left[\bigl(2w+(1+\varepsilon)w^2\bigr)(1-h-z^2)-\varepsilon^2(w+w^2/2)\right].
			\end{aligned}
		\end{equation}
		Thus the contact points are determined by the constant-intercept
		requirement.
		
		\emph{Step 2: existence and global validity of the support line.}
		We put $z=\sqrt h\,t$, $0\le t\le1$, and write
		$v_0=\sqrt{1-ht^2-h(1-t^2)r}$. We subtract the cubic at $v_0=\sqrt{1-h}$
		and use $v_0-\sqrt{1-h}=(h-z^2)(1-r)/(v_0+\sqrt{1-h})$. After cancellation,
		\[
		(r-1)\frac{v_0^2+v_0\sqrt{1-h}+(1-h)-(1+\varepsilon^2)}{v_0+\sqrt{1-h}}
		=\bigl(2w+(1+\varepsilon)w^2\bigr)(1-h-ht^2)-\varepsilon^2(w+w^2/2).
		\]
		This equation extends smoothly to $h=0$ and $t=1$. At $h=0$ its
		derivative with respect to $r$ is $1-\varepsilon^2/2$, and its
		solution is
		\[
		r_0=(1+w)^2+\frac{\varepsilon}{1-\varepsilon^2/2}w^2>0
		\qquad(-1\le w\le1),
		\]
		where we use that the two squares cannot vanish simultaneously. Compactness and the
		implicit function theorem therefore give a smooth positive branch
		$r=r(h,t,w)$ for all sufficiently small $h$, bounded above and away
		from zero uniformly in $t,w$. In particular, $r\to r_0$ uniformly
		with two $w$ derivatives. Throughout this proof the constants may
		depend on the fixed universal $\varepsilon$.
		
		We define
		\[
		b(z)=\frac{\sqrt{1-z^2-v_0^2}(1-\varepsilon^2-2z^2+v_0^2)}{1-z^2}.
		\]
		For fixed $z$, direct differentiation gives
		\[
		G_{pp}(z,p)=
		\frac{2-\varepsilon^2-3z^2-(1+\varepsilon^2)(p/(1-z^2))^2}
		{(1-z^2)^{3/2}\bigl(1+(p/(1-z^2))^2\bigr)^{5/2}}.
		\]
		For sufficiently small $h$, the numerator changes sign exactly
		once on $p\ge0$. Thus $G_p$ first increases and then decreases. At the chosen contact, the bounds for $r$ give
		\[
		v_0^2\ge1-C_*h,\qquad
		(p/(1-z^2))^2\le C_*h,\qquad 0\le b(z)\le C_*\sqrt h.
		\]
		For small $h$ the contact lies on the increasing branch. Moreover,
		\[
		\lim_{p\to\infty}G_p(z,p)
		=\frac{1-\varepsilon^2-2z^2}{\sqrt{1-z^2}}
		\longrightarrow1-\varepsilon^2>0
		\]
		uniformly for $0\le z\le\sqrt h$, so this limit exceeds $b(z)$.
		Consequently $G_p-b(z)$ is nonpositive before contact and
		nonnegative afterwards, including on the decreasing branch.
		The minimum of $G-b(z)p$ on $p\ge0$ is therefore $-B$.
		Evenness gives the global support inequality for every real $p$.
		
		\emph{Step 3: positivity of the integrated support.}
		To evaluate the integrated support inequality, we define
		\[
		Q(h,w)=\frac{2\displaystyle\int_0^{\sqrt h}b(z)\,dz-\pi(1-w)B}{\pi h}.
		\]
		Since $\alpha=\pi(1-w)$, the numerator is precisely the integrated
		support bound. After $z=\sqrt h\,t$, its nonsingular expression is
		\[
		\begin{aligned}
			Q(h,w)={}&\frac2\pi\int_0^1\sqrt{1-t^2}\sqrt r\,
			\frac{1-\varepsilon^2-2ht^2+v_0^2}{1-ht^2}\,dt\\
			&-(1-w)\left(\sqrt{1-h}-\frac{\varepsilon^2}{1+\sqrt{1-h}}
			+\bigl(2w+(1+\varepsilon)w^2\bigr) (1-h)-\varepsilon^2(w+w^2/2)\right).
		\end{aligned}
		\]
		The positive lower bound for $r$ and the bounds on the denominators
		control the integrand and its first two $w$ derivatives by
		$C_*\sqrt{1-t^2}$. Thus $Q$ converges uniformly with two $w$ derivatives to
		\[
		Q(0,w)=(1-\varepsilon^2/2)
		\{\sqrt{r_0}-(1-w)r_0\}.
		\]
		The sign of this limit follows from the factorization
		\[
		1-(1-w)^2r_0
		=w^2\left[2-w^2-
		\frac{\varepsilon}{1-\varepsilon^2/2}(1-w)^2\right].
		\]
		The bracket is concave in $w$ and is positive at both endpoints
		of $[-1,1]$ by \eqref{eq:clean-epsilon}. We rationalize to obtain
		\[
		Q(0,w)=(1-\varepsilon^2/2)
		\frac{\sqrt{r_0}\,[1-(1-w)^2r_0]}{1+(1-w)\sqrt{r_0}}
		\ge c_*w^2
		\]
		for a universal $c_*>0$.
		
		To transfer this estimate to $h>0$ even when $|w|$ is arbitrarily
		small, we need the exact identities
		\[
		Q(h,0)=0,\qquad Q_w(h,0)=0.
		\]
		At $w=0$, the contact branch is $v_0=\sqrt{1-h}$. The two action integrals
		evaluated in Section~\ref{subsec:clean-fields} give
		\[
		2\int_0^{\sqrt h}b(z)\,dz=\pi B(h,0),\qquad
		B(h,0)=h\sqrt{1-h}+\varepsilon^2(\sqrt{1-h}-1).
		\]
		For the derivative, we differentiate \eqref{eq:clean-contact-cubic}
		at $w=0$ and the formula for $b$ with respect to $v_0$:
		\[
		\begin{aligned}
			(1+\varepsilon^2-3(1-h))(v_0)_w
			&=(h-z^2)\{2(1-h-z^2)-\varepsilon^2\},\\
			\partial_{v_0}b
			&=\frac{v_0(1+\varepsilon^2-3v_0^2)}
			{(1-z^2)\sqrt{1-z^2-v_0^2}}.
		\end{aligned}
		\]
		By cancelling the common factor and extending to the top by
		continuity, we obtain
		\[
		\left.b_w(z)\right|_{w=0}
		=\frac{\sqrt{1-h}\sqrt{h-z^2}\,[2(1-h-z^2)-\varepsilon^2]}{1-z^2}.
		\]
		By the same action integrals, we now obtain
		\[
		\begin{aligned}
			2\int_0^{\sqrt h}\left.b_w(z)\right|_{w=0}\,dz
			&=\pi h\sqrt{1-h}(2\sqrt{1-h}-1)-\pi\varepsilon^2\sqrt{1-h}(1-\sqrt{1-h})\\
			&=\pi\{B_w(h,0)-B(h,0)\},
		\end{aligned}
		\]
		where $B_w(h,0)=2h(1-h)-\varepsilon^2h$.
		This proves both zero identities. Taylor's formula therefore yields
		\[
		Q(h,w)-Q(0,w)
		=w^2\int_0^1(1-t)
		\{Q_{ww}(h,tw)-Q_{ww}(0,tw)\}\,dt.
		\]
		Uniform convergence of $Q_{ww}$ allows us to decrease $h_0$ and
		$c_*$ so that
		\[
		2\int_0^{\sqrt h}b(z)\,dz-\alpha B\ge c_*hw^2.
		\]
		The exact zeros are essential: they preserve the factor $w^2$
		in the error, including when $w$ tends to zero faster than $h$.
		Since $b\ge0$, we integrate its primitive on both sides of a
		maximum and discard the nonnegative contributions from additional
		support components to obtain
		\[
		\int_{\{z>0\}} b(z)|z'|\,d\theta\ge2\int_0^{\sqrt h}b(z)\,dz.
		\]
		Integrating the support inequality and then substituting the definition of $G$
		gives
		\begin{equation}\label{eq:clean-static-reserve}
			\begin{aligned}
				\int_{C_R}(z_\ell^2-z^2)\,d\ell
				\ge{}&\bigl(2w+(1+\varepsilon)w^2\bigr)\int_{\{z>0\}} z^2(1-z^2)\,d\theta\\
				&+\varepsilon^2\left[\mathcal R-\int_{C_R}(|\nabla_M\rho|^{-1}-1)\,d\ell\right]+c_*hw^2.
			\end{aligned}
		\end{equation}
		
		\emph{Step 4: adding the radial square.}
		Since $\delta^2+z_\ell^2=1-\nu^2$, we have, for every $t\in\R$,
		\[
		\begin{aligned}
			\frac{\delta^2+z_\ell^2}{|\nabla_M\rho|}-2t z\delta
			={}&z_\ell^2-t^2z^2+(\delta-t z)^2\\
			&+(|\nabla_M\rho|^{-1}-1)(1-\nu^2).
		\end{aligned}
		\]
		The normal and conormal identities in
		\eqref{eq:section-frame-identities}, together with
		$(1-z^2)(n_C\cdot e_\eta)^2+z^2=1-z_\ell^2$, give
		\[
		\begin{aligned}
			&(\delta-z)^2+(|\nabla_M\rho|^{-1}-1)(1-\nu^2)\\
			&\quad=(|\nabla_M\rho|^{-1}-1)(1-z^2)
			+(1-|\nabla_M\rho|)(1-z_\ell^2)\\
			&\quad\ge(1-z^2)(|\nabla_M\rho|^{-1}-1),
		\end{aligned}
		\]
		where we use $|\nabla_M\rho|\le1$ and $|z_\ell|\le1$.
		We complete the square to obtain
		\[
		\begin{aligned}
			(\delta-t z)^2-2\varepsilon^2(\delta-z)^2
			+\frac{2\varepsilon^2}{1-2\varepsilon^2}(t-1)^2z^2=(1-2\varepsilon^2)
			\left[\delta-z-\frac{t-1}{1-2\varepsilon^2}z\right]^2\ge0.
		\end{aligned}
		\]
		The term $(|\nabla_M\rho|^{-1}-1)(1-\nu^2)$ is nonnegative and
		$2\varepsilon^2<1$. Combining the last two inequalities and using
		$2\varepsilon^2(1-z^2)\ge\varepsilon^2$, we obtain
		\[
		\begin{aligned}
			(\delta-t z)^2+(|\nabla_M\rho|^{-1}-1)(1-\nu^2)\ge\varepsilon^2(|\nabla_M\rho|^{-1}-1)
			-\frac{2\varepsilon^2}{1-2\varepsilon^2}(t-1)^2z^2.
		\end{aligned}
		\]
		We integrate, use \eqref{eq:whole-link-flux} and
		\eqref{eq:whole-link-derivative}, and apply
		\eqref{eq:clean-static-reserve}. The two
		comparison errors add to $\varepsilon^2\mathcal R$. After moving the term
		$2(1-t)P$ to the right, we obtain
		\[
		\begin{aligned}
			\frac{dP}{ds}\ge{}&\bigl(2w+(1+\varepsilon)w^2\bigr) \int_{\{z>0\}} z^2(1-z^2)\,d\theta+\varepsilon^2\mathcal R+c_*hw^2\\
			&+2(t-1)\left(P-\int_{C_R}z^2\,d\ell\right)
			-\frac{(t-1)^2}{1-2\varepsilon^2}\int_{C_R}z^2\,d\ell.
		\end{aligned}
		\]
		The last line is a concave quadratic in $t-1$. Its maximum is
		\[
		(1-2\varepsilon^2)
		\frac{(P-\int_{C_R}z^2\,d\ell)^2}{\int_{C_R}z^2\,d\ell},
		\]
		attained at
		$t-1=(1-2\varepsilon^2)(P/\int_{C_R}z^2\,d\ell-1)$.
		This proves \eqref{eq:clean-reserved}.
	\end{proof}
	
	\subsection{The corrected logarithmic energy for one phase}
	\label{subsec:clean-logarithmic}
	We now combine the radial identity for $a$ with the energy inequality
	to obtain the single-phase conclusion in the proof outline.
	For $P>0$ and $0<a<1$, we define the corrected logarithmic energy by
	\begin{equation}\label{eq:clean-L}
		\begin{aligned}
			\mathcal L(a,P)
			&=\log\frac P\pi-2\log(1-a/2)
			+\frac a{1-a}\log\frac{P}{\pi a(1-a/2)}\\
			&=\frac{1}{1-a}\log\frac{P}{\pi a(1-a/2)}+\log\frac a{1-a/2}.
		\end{aligned}
	\end{equation}
	For the model of Remark~\ref{rem:clean-model}, $P=\pi a(1-a/2)$ and $a$ is
	constant, so $\mathcal L=\log[a/(1-a/2)]$ and
	$d\mathcal L/ds=0=2w$.
	The correction is chosen so that its derivative with respect to $a$
	is a positive multiple of $\log\bigl(P/[\pi a(1-a/2)]\bigr)$. Substitution of
	the defining identity for $\mathcal E$ therefore gives a nonnegative term
	proportional to $(P-\pi a(1-a/2))\log\bigl(P/[\pi a(1-a/2)]\bigr)$. We use the preceding estimates
	to control the remaining error in this differentiation.
	
	\begin{proposition}\label{prop:clean-single-phase}
		Under the standing assumptions for one phase, we further assume that
		\[
		\lim_{r\to\infty}\frac1r\sup_{x\in D\cap B_r}u(x)=0.
		\]
		Then $s\mapsto\mathcal L(a(s),P(s))$ is well-defined and locally
		absolutely continuous for all sufficiently large $s$, and
		\[
		\frac{d}{ds}\mathcal L(a(s),P(s))\ge2w(s),
		\qquad \lim_{s\to\infty}\mathcal L(a(s),P(s))=-\infty.
		\]
		The differential inequality holds for almost every sufficiently large $s$.
	\end{proposition}
	\begin{proof}
		Throughout this proof, we write $E_0(a)=\pi a(1-a/2)$.
		
		\emph{Step 1: the height controls the logarithmic correction.}
		Sublinearity gives
		\[
		\sqrt{h(R)}\le\frac1R\sup_{x\in D\cap B_R}u(x)\longrightarrow0.
		\]
		Thus $h,a\to0$. By the divergence theorem in the form
		\eqref{eq:whole-link-flux}, using $\int_{C_R}d\ell\le\pi^2$ and
		$|\delta|\le1$, we have, at every sufficiently large radius,
		\[
		0<P(R)=\int_{C_R}z\delta\,d\ell\le\sqrt{h(R)}\int_{C_R}d\ell
		\le\pi^2\sqrt{h(R)}\longrightarrow0.
		\]
		Both $P$ and $a$ are positive on a tail: the unbounded connected
		phase meets every sufficiently large planar circle, and a fixed
		nonconstant patch supplies positive energy.
		
		Since $h\to0$, we henceforth take the radius sufficiently large that
		$h\le h_0\le1/4$. Then $0<a\le2h\le1/2$, so $1-a\ge1/2$.
		We also need a lower bound for $a$. On a support component attaining
		the height $\sqrt h$, almost every intermediate height has at least
		two regular preimages. We multiply the reciprocal slope bound
		\eqref{eq:convex-arc-speed} by $z^2$ and apply the one-dimensional
		area formula, as in Step~2 of Lemma~\ref{lem:convex-arc-length}:
		\[
		\begin{aligned}
			\pi a=\int_{\{z>0\}} z^2\,d\theta
			&\ge2\sqrt{1-h}\int_0^{\sqrt h}
			\frac{t^3}{(1-t^2)\sqrt{h-t^2}}\,dt\\
			&\ge2\sqrt{1-h}\int_0^{\sqrt h}
			\frac{t^3}{\sqrt{h-t^2}}\,dt
			=\frac43\sqrt{1-h}\,h^{3/2},
		\end{aligned}
		\]
		where we use $t=\sqrt h\sin\phi$ in the last integral.
		Since $a\le1/2$, we obtain
		\begin{equation}\label{eq:clean-log-control}
			\begin{gathered}
				E_0\ge\frac23\sqrt{1-h}\,h^{3/2},\qquad
				P/E_0\le\frac{C_*}{h},\\
				P\left|\log(P/E_0)\right|
				\le C_*\sqrt h\,(1+|\log h|),
			\end{gathered}
		\end{equation}
		where, in the last estimate, we use
		$(P/E_0)\left|\log(P/E_0)\right|\le1$
		and $E_0\le2\pi h$ when $P\le E_0$,
		and $P\le\pi^2\sqrt h$ and $P/E_0\le C_*/h$
		when $P\ge E_0$.
		In particular, an unbounded ratio causes at most a logarithmic loss
		in $h$.
		
		\emph{Step 2: a uniform comparison for the radial square.}
		The last two positive terms in \eqref{eq:clean-reserved} control
		all comparison errors. Lemma~\ref{lem:clean-comparisons} gives
		\begin{equation}\label{eq:clean-reserve-comparisons}
			\begin{aligned}
				0\le\int_{C_R}z^2\,d\ell-E_0
				&\le C_*h(\varepsilon^2\mathcal R+c_*hw^2),\\
				\left|\bigl(2w+(1+\varepsilon)w^2\bigr)
				\left(\int_{\{z>0\}} z^2(1-z^2)\,d\theta-(1-a)E_0\right)\right|
				&\le C_*h(\varepsilon^2\mathcal R+c_*hw^2),\\
				|\mathcal E|
				&\le C_*\sqrt h\,(\varepsilon^2\mathcal R+c_*hw^2),
			\end{aligned}
		\end{equation}
		where we use $\mathcal R+hw^2\le C_*(\varepsilon^2\mathcal R+c_*hw^2)$, $|2w+(1+\varepsilon)w^2|\le C_*|w|$, and
		$|w|\sqrt{h\mathcal R}\le(\mathcal R+hw^2)/2$.
		The factor $w$ in $2w+(1+\varepsilon)w^2$ supplies the second factor of $|w|$
		needed for the last error in \eqref{eq:clean-I}.
		
		For fixed $P>0$, direct differentiation gives
		\[
		\frac{d}{dt}\frac{(P-t)^2}{t+\varepsilon^2P}
		=1-\frac{(1+\varepsilon^2)^2P^2}{(t+\varepsilon^2P)^2},
		\qquad t>0.
		\]
		Its absolute value is bounded by a constant depending only on the
		fixed $\varepsilon$, independently of $P,t$. The added denominator
		$\varepsilon^2P$ is what makes this bound uniform. Since
		$\int_{C_R}z^2\,d\ell\ge E_0$, the mean value theorem yields
		\[
		\begin{aligned}
			\frac{(P-\int_{C_R}z^2\,d\ell)^2}{\int_{C_R}z^2\,d\ell}
			\ge\frac{(P-\int_{C_R}z^2\,d\ell)^2}
			{\int_{C_R}z^2\,d\ell+\varepsilon^2P}\ge\frac{(P-E_0)^2}{E_0+\varepsilon^2P}
			-C_*\left(\int_{C_R}z^2\,d\ell-E_0\right).
		\end{aligned}
		\]
		We apply \eqref{eq:clean-reserve-comparisons} in
		\eqref{eq:clean-reserved}. For almost every sufficiently large radius,
		$C_*h(\varepsilon^2\mathcal R+c_*hw^2)$ is absorbed by $(\varepsilon^2\mathcal R+c_*hw^2)/4$, giving
		\begin{equation}\label{eq:clean-uniform-radial}
			\begin{aligned}
				\frac{dP}{ds}\ge{}\bigl(2w+(1+\varepsilon)w^2\bigr)(1-a)E_0+(1-2\varepsilon^2)\frac{(P-E_0)^2}{E_0+\varepsilon^2P}
				+\frac34(\varepsilon^2\mathcal R+c_*hw^2).
			\end{aligned}
		\end{equation}

		\emph{Step 3: differentiating the corrected energy.}
		We treat $a,P$
		as independent variables and differentiate \eqref{eq:clean-L} directly:
		\[
		\partial_P\mathcal L=\frac1{(1-a)P},\qquad
		\partial_a\mathcal L=\frac{\log(P/E_0)}{(1-a)^2},
		\]
		where, in the second identity, we use the cancellation of
		$-1/[a(1-a/2)]$ with the derivative of $\log[a/(1-a/2)]$.
		Since $1-a\ge1/2$, we may divide the defining identity for
		$\mathcal E$ by $1-a$. The chain rule then gives
		\[
		\frac{d\mathcal L}{ds}=\frac1{(1-a)P}\frac{dP}{ds}
		+\frac{2(P-E_0)\log(P/E_0)}{\pi(1-a)^3}
		+\frac{2\mathcal E\log(P/E_0)}{\pi(1-a)^3}.
		\]
		The middle term is nonnegative. For the last term,
		\eqref{eq:clean-log-control} and
		\eqref{eq:clean-reserve-comparisons}, together with $1-a\ge1/2$, imply
		\[
		\begin{aligned}
			P\left|\frac{2\mathcal E\log(P/E_0)}{\pi(1-a)^3}\right|
			\le C_*h(1+|\log h|)(\varepsilon^2\mathcal R+c_*hw^2)\le\frac14(\varepsilon^2\mathcal R+c_*hw^2)
		\end{aligned}
		\]
		for almost every sufficiently large radius. Combining this with
		\eqref{eq:clean-uniform-radial} gives
		\[
		\frac{d\mathcal L}{ds}\ge2w+
		\frac{E_0}{P}\left[(1+\varepsilon)w^2-2w(P/E_0-1)
		+\frac{(1-2\varepsilon^2)(P/E_0-1)^2}{1+\varepsilon^2P/E_0}\right]
		+\frac{\varepsilon^2\mathcal R+c_*hw^2}{2P}.
		\]
		To check the sign of the bracketed expression, for $-1\le w\le1$
		and $P/E_0>0$, we use the elementary inequality
		\[
		2w(P/E_0-1)(P/E_0)
		\le w^2+3(P/E_0-1)^2
		\]
		together with \eqref{eq:clean-epsilon}, and discard the nonnegative
		term $\varepsilon^2(1+\varepsilon)(P/E_0)w^2$ to obtain
		\[
		\begin{aligned}
			&(1+\varepsilon^2P/E_0)
			\left[(1+\varepsilon)w^2-2w(P/E_0-1)
			+\frac{(1-2\varepsilon^2)(P/E_0-1)^2}{1+\varepsilon^2P/E_0}\right]\\
			&\quad\ge(1+\varepsilon-\varepsilon^2)w^2
			-2w(P/E_0-1)
			+(1-5\varepsilon^2)(P/E_0-1)^2\ge0.
		\end{aligned}
		\]
		This proves
		\begin{equation}\label{eq:clean-L-monotonicity}
			\frac{d\mathcal L}{ds}\ge2w+\frac{\varepsilon^2\mathcal R+c_*hw^2}{2P}\ge2w.
		\end{equation}
		The function $\mathcal L$ is smooth for $P>0$ and $0<a<1$.
		Its composition with the locally absolutely continuous states is
		locally absolutely continuous: on every compact interval of the
		chosen tail, $a,P$ are bounded away from zero and $a$ is bounded
		away from one. Hence the almost-everywhere inequality can be
		integrated between any two values of $s$ in that tail.
		
		\emph{Step 4: the limit of the corrected energy.}
		The correction has an upper bound tending to zero. Indeed,
		$P/E_0\le C_*/h$ and $a\le2h$ give
		\[
		\mathcal L\le\log(P/\pi)-2\log(1-a/2)
		+C_*h(1+|\log h|)\longrightarrow-\infty.
		\]
		If $P/E_0<1$, its logarithmic correction is negative and the same
		upper bound still holds.
	\end{proof}
	
	\begin{proof}[Proof of Theorem~\ref{thm:clean-sublinear}]
		We suppose for contradiction that $D_1\cap D_2=\varnothing$.
		We choose the common center as in Section~1, so that
		$0\notin D_1\cup D_2$. Since each domain is connected and unbounded,
		we can choose a common $R_0>0$ such that $D_i\cap\partial B_R$
		is nonempty for every $R>R_0$ and $i=1,2$. Each of these sets is
		relatively open in $\partial B_R$. Disjointness therefore ensures
		that $\partial B_R\setminus D_i$ contains a nonempty relatively
		open arc supplied by the other phase. Thus both phases satisfy
		the standing assumptions, and their sublinear growth is unchanged
		by the translation of the center.
		
		We apply Proposition~\ref{prop:clean-single-phase} separately to
		$(D_1,u_1)$ and $(D_2,u_2)$, and restore the index $i$ on the
		corresponding quantities. We write
		$\mathcal L_i(s)=\mathcal L(a_i(s),P_i(s))$ for $i=1,2$.
		For almost every sufficiently large $s$, we obtain
		\[
		\frac{d}{ds}(\mathcal L_1+\mathcal L_2)
		\ge2(w_1+w_2)=4-\frac2\pi(\alpha_1+\alpha_2)\ge0,
		\]
		where the last inequality follows from
		$\alpha_1+\alpha_2\le2\pi$. On a common interval of sufficiently
		large $s$, the locally absolutely continuous sum
		$\mathcal L_1+\mathcal L_2$ is therefore nondecreasing and bounded
		below by its value at any fixed initial point of this interval. However, 
		Proposition~\ref{prop:clean-single-phase} also gives
		$\mathcal L_1+\mathcal L_2\to-\infty$, which leads to a contradiction.
	\end{proof}
	
	\begin{proof}[Completion of Theorem~\ref{thm:main}]
		Any three positive phases would contradict
		Theorem~\ref{thm:at-most-two-components}, and any two sublinear positive
		phases would contradict Theorem~\ref{thm:clean-sublinear}.
		The nodal-domain reduction in Corollary~\ref{cor:connected-graph}
		then gives the assertions for graphs of arbitrary sign.
	\end{proof}

	\subsection*{Disclosure of AI assistance}
	This work was developed with substantial assistance from ChatGPT
	(OpenAI). The authors take full responsibility for the content of this article, including its mathematical claims, arguments, and conclusions.

\end{document}